\documentclass[11pt]{amsart}
\usepackage[left=1.4in,right=1.4in]{geometry}
\usepackage[T1]{fontenc}
\usepackage{amsmath,amssymb,amsthm,mathtools,enumitem,microtype,hyperref}
\newcommand{\Prob}{\operatorname{Prob}}
\hypersetup{hidelinks}
\numberwithin{equation}{section}

\newtheorem{theorem}{Theorem}[section]
\newtheorem{proposition}[theorem]{Proposition}
\newtheorem{lemma}[theorem]{Lemma}
\newtheorem{corollary}[theorem]{Corollary}
\theoremstyle{definition}
\newtheorem{definition}[theorem]{Definition}
\newtheorem{example}[theorem]{Example}
\newtheorem*{remark*}{Remark}
\newtheorem{remark}[theorem]{Remark}
\setlist[enumerate]{label=\textup{(\roman*)},leftmargin=*}

\title{Spectral gap, rapid decay, and selflessness}
\date{}
\author[Amrutam]{Tattwamasi Amrutam}
\address{Tattwamasi Amrutam
\newline
Institute of Mathematics of the Polish Academy of Sciences, ul. \'{S}niadeckich 8, 00-656, Warszawa, Poland}
\email{tattwamasiamrutam@gmail.com}
\thanks{T.A.\ is supported by National Science Centre, Poland Sonata, grant number 2025/59/D/ST1/03117.}
\author[Chen]{Enli Chen}
\address{Enli Chen
\newline
TU Delft, EWI/DIAM, P.O.Box 5031, 2600 GA Delft, The Netherlands
}
\email{E.Chen-1@tudelft.nl}
\author[Wasilewski]{Mateusz Wasilewski}
\address{Mateusz Wasilewski
\newline
Institute of Mathematics of the Polish Academy of Sciences, ul. \'{S}niadeckich 8, 00-656, Warszawa, Poland}
\email{mwasilewski@impan.pl}

\begin{document}
\begin{abstract}
Let $\Gamma$ be a nontrivial finitely generated group with rapid decay.
We prove that $(C_r^*(\Gamma),\tau_\Gamma)$ is selfless if and only if
$\Gamma$ has trivial amenable radical, or equivalently, if and only if
$\Gamma$ is $C^*$-simple. In particular, if $\Gamma$ is $C^*$-simple,
then $C_r^*(\Gamma)$ has strict comparison.

We characterize triviality of the amenable radical by a logarithmic
spectral gap for conjugation and by a uniform bound on the probability
that two independent random conjugates of the same nonidentity
element in a growing ball coincide. The logarithmic spectral gap is sharp,
as witnessed by the Leary--Minasyan group.

We also prove that if $A$ is an infinite-dimensional unital
$C^*$-algebra generated by finitely many self-adjoint elements and
$\tau$ is a faithful tracial state on $A$, then a spectral gap for
commutators with the generators, together with rapid decay for the
filtration by polynomial degree, implies that $(A,\tau)$ is selfless.
We apply this criterion to tracial Yang--Baxter deformations of
Gaussian $C^*$-algebras, including mixed $q$-Gaussian $C^*$-algebras,
and to the reduced $C^*$-algebras of several families of compact
quantum groups.
\end{abstract}
\maketitle

\section{Introduction}
Motivated by the work of Dykema and R{\o}rdam on comparison of
projections in reduced free products~\cite{DR98,DR00} and by Popa's
construction of free Haar unitaries in tracial ultrapowers of
$\mathrm{II}_1$ factors~\cite{Pop95}, Robert~\cite{Robert25} introduced
the notion of selflessness for $C^*$-probability spaces. Let
$A\neq\mathbb C$ be a separable unital $C^*$-algebra with a faithful
tracial state $\tau$. In this setting, selflessness asks whether the
diagonal embedding of $A$ into a norm ultrapower of $A$ extends to a
unital trace-preserving embedding of $(A,\tau)*(A,\tau)$, where we
regard $A$ as the first factor of the reduced free product
(Definition~\ref{def:selfless}).

Robert~\cite[Theorem~3.1]{Robert25} proved that if $(A,\tau)$ is
selfless, then $A$ is simple, $\tau$ is its unique tracial state,
and $A$ has stable rank one and strict comparison of positive elements
by $\tau$. More recently, he proved that every infinite-dimensional
simple unital $C^*$-algebra with a unique tracial state and strict
comparison with respect to it is selfless~\cite[Theorem~1.1]{Rob26}.

Let $\Gamma$ be a nontrivial countable discrete group and let
$\tau_\Gamma$ be the canonical trace on $C_r^*(\Gamma)$.
If $(C_r^*(\Gamma),\tau_\Gamma)$ is selfless, then $\Gamma$ is
$C^*$-simple. Whether the converse holds is a well-known open
problem (see~\cite[Problem~XCI]{STW25}). Suppose that $\Gamma$ is
$C^*$-simple. Then $\Gamma$ is infinite and $\tau_\Gamma$ is the unique
tracial state on $C_r^*(\Gamma)$~\cite[Theorem~1.3]{BKKO17}. Thus, by
Robert's results, the question is equivalent to asking whether
$C_r^*(\Gamma)$ has strict comparison.

The idea of combining a quantitative form of group freeness with rapid
decay to obtain norm estimates goes back to the work of Louder and
Magee~\cite[Proposition~1.8 and the proof of Theorem~1.7]{LM25} on
strongly convergent unitary representations of limit groups. Using a
quantitative version of Baumslag's lemma~\cite[Lemma~3.2]{LM25},
they proved, in particular, a relative form of selflessness for
$C_r^*(\mathbb F_2)$ over maximal cyclic subgroups of $\mathbb F_2$.
As Magee pointed out, selflessness of
$(C_r^*(\mathbb F_2),\tau_{\mathbb F_2})$ follows directly from their
argument (see~\cite[Section~3.4]{AGKP25}).

Our starting point was the following question suggested
in~\cite[Section~1.2]{AGKP25}. Suppose that $\Gamma$ is finitely
generated, $C^*$-simple and has rapid decay. Does $C_r^*(\Gamma)$
have strict comparison? We answer this question affirmatively.
Let $\operatorname{Rad}(\Gamma)$ denote the amenable radical of
$\Gamma$, that is, its largest amenable normal subgroup. In this paper, for
a nontrivial finitely generated group $\Gamma$ with rapid decay,
we prove selflessness of $(C_r^*(\Gamma),\tau_\Gamma)$ under the
assumption that $\operatorname{Rad}(\Gamma)=\{e\}$. Our approach to
this question was motivated by the arguments of Alam, Gondek,
Kalantar and Pham~\cite{AGKPh26} and those of Barnett, Gondek and
Kalantar~\cite{BGK26} (also see Barnett~\cite{Barnett26}).

Amrutam, Gao, Kunnawalkam Elayavalli and Patchell proved selflessness
for $C_r^*(\mathbb F_n)$, $n\geq2$, and more generally for the reduced
$C^*$-algebras of finitely generated acylindrically hyperbolic groups
with trivial finite radical and rapid decay~\cite[Theorems~A and~B]{AGKP25}.
Vigdorovich~\cite[Theorem~1.1]{Vigdorovich25} proved the same for
cocompact lattices in $\mathrm{PSL}_3(\mathbb K)$, where $\mathbb K$ is
a local field of characteristic zero. In both arguments, rapid decay
is used to pass from estimates on traces to estimates on norms.

Ozawa~\cite[Theorems~1 and~14 and Proposition~15]{Oza} obtained
selflessness without assuming rapid decay, using topologically free
extreme boundary actions and a Powers-type property $P_{\mathrm{PHP}}$.
In particular, the rapid decay assumption in~\cite[Theorem~B]{AGKP25}
can be dropped. For nontrivial linear groups,
Vigdorovich~\cite[Theorem~1.2]{Vig26} has shown that selflessness of
$C_r^*(\Gamma)$ is equivalent to $\operatorname{Rad}(\Gamma)=\{e\}$.

For results on selflessness of reduced free products,
see~\cite[Proposition~2.2 and Theorem~4.2]{Robert25}
and~\cite{FFKP26a,GJKPR26,GKPT26,HKEPR25,HKER25}.

In this paper, we first consider the problem of selflessness for finitely generated
$C^*$-algebras with a faithful tracial state. Amrutam, Jekel and
Wasilewski~\cite[Theorem~A]{AmrutamJekelWasilewski26} proved that a spectral gap for commutators with the
generators, together with a growth condition weaker than rapid decay,
gives the Dixmier averaging property, and hence simplicity and
uniqueness of the trace. They applied this result to $q$-Gaussian
$C^*$-algebras~\cite[Theorem~C]{AmrutamJekelWasilewski26}.
We show that under the assumption of rapid decay the same spectral
gap gives selflessness.
\begin{theorem}\label{thm:main}
Let $A=C^*(1,x_1,\ldots,x_r)$ be an infinite-dimensional unital
$C^*$-algebra, where $x_1,\ldots,x_r$ are self-adjoint, and let $\tau$
be a faithful tracial state on $A$. Let $\|a\|_2=\tau(a^*a)^{1/2}$ for
$a\in A$, and for $n\geq0$, let $V_n$ be the linear span of the monomials
in $x_1,\ldots,x_r$ of degree at most $n$. Assume that the following hold.
\begin{enumerate}
\item There is $K>0$ such that
$\|a-\tau(a)1\|_2^2\leq K\sum_{j=1}^r\|ax_j-x_ja\|_2^2$ for all
$a\in A$.
\item There are $C>0$ and $s_0\geq0$ such that
$\|a\|\leq C(1+n)^{s_0}\|a\|_2$ for all $n\geq0$ and $a\in V_n$.
\end{enumerate}
Then $(A,\tau)$ is selfless.
\end{theorem}

Condition~\textup{(i)} is the spectral gap for commutators and
condition~\textup{(ii)} is rapid decay for the filtration by polynomial
degree (see~\cite[Section~3]{HKER25}). 

Let $S$ be a finite symmetric generating set of $\Gamma$. For
$C_r^*(\Gamma)$, with the real and imaginary parts of $\lambda_s$,
$s\in S$, as generators, condition~\textup{(i)} is equivalent to a spectral
gap for the conjugation representation on $\ell^2(\Gamma\setminus\{e\})$
(see Corollary~\ref{cor:groups}).
In particular, Theorem~\ref{thm:main} applies to infinite finitely
generated non-inner amenable icc groups with rapid decay.
However, a $C^*$-simple group with rapid decay may be inner amenable,
as is the case for the Leary--Minasyan group in
Example~\ref{ex:leary-minasyan}. Nevertheless, we prove the following.

\begin{theorem}\label{thm:group-collision}
Let $\Gamma$ be a nontrivial finitely generated group
with rapid decay. Then the following are equivalent.
\begin{enumerate}
\item $\operatorname{Rad}(\Gamma)=\{e\}$.
\item $\Gamma$ is $C^*$-simple.
\item $(C_r^*(\Gamma),\tau_\Gamma)$ is selfless.
\end{enumerate}
\end{theorem}

The implication \textup{(i)}$\Rightarrow$\textup{(ii)} was proved by
Barnett, Gondek and Kalantar~\cite{BGK26}. We prove
\textup{(i)}$\Rightarrow$\textup{(iii)} directly. The implications
\textup{(iii)}$\Rightarrow$\textup{(ii)} and
\textup{(ii)}$\Rightarrow$\textup{(i)} follow
from~\cite[Theorem~3.1]{Robert25} and~\cite[Theorem~1.3]{BKKO17},
respectively.

In the proofs of Theorem~\ref{thm:main} and of the implication
\textup{(i)}$\Rightarrow$\textup{(iii)} in Theorem~\ref{thm:group-collision}, we construct a sequence of random self-adjoint
elements in the given $C^*$-algebra which converges strongly in
probability, jointly with the generators, to a semicircular element
free from the algebra. We also obtain quantitative upper bounds for
the norms of polynomials in these elements and the generators
(see Remark~\ref{rem:quantitative-upper-norm-bounds}).
These constructions may be viewed as strong convergence
counterparts to Popa's construction of asymptotically
free sequences in $\mathrm{II}_1$ factors~\cite{Pop95}.

Before proceeding further, we record the following consequences
of Theorem~\ref{thm:main}.

\begin{corollary}\label{cor:intro-examples}
The following $C^*$-probability spaces are selfless.
\begin{enumerate}
\item The mixed $q$-Gaussian $C^*$-algebra with its vacuum trace for every
real symmetric $d\times d$ matrix $Q=(q_{ij})$ with $d\geq2$ and
$\max_{i,j}|q_{ij}|<1$.
\item The reduced $C^*$-algebra of the free orthogonal quantum group
$O_F^+$ with its Haar trace for $F\in U(N)$, $F\overline F=\pm I_N$
and $N\geq3$. In particular, this holds for $O_N^+$.
\item The reduced $C^*$-algebra of the quantum permutation group
$S_N^+$ with its Haar trace for $N\geq8$.
\item The reduced $C^*$-algebra of the free quantum reflection group
$H_N^{s+}$ with its Haar trace for $N\geq5$ and
$s\in\{2,3,\ldots\}\cup\{\infty\}$.
\end{enumerate}
\end{corollary}

In fact,
Corollary~\ref{cor:intro-examples}\textup{(i)} holds more generally
for tracial Yang--Baxter deformations (see
Remark~\ref{rem:yang-baxter}).

We now turn to the second main goal of this paper, namely, to
characterize triviality of the amenable radical in terms of the
conjugation representation. Fix a finite symmetric generating set
$S$ of $\Gamma$ and let $B_R$ be the ball of radius $R$ for the
associated word length. Since a finitely generated group $\Gamma$
with rapid decay and $\operatorname{Rad}(\Gamma)=\{e\}$ may be
inner amenable, it is natural to ask how close a unit vector in
$\ell^2(\Gamma\setminus\{e\})$ supported in $B_R$ can be to being
invariant under conjugation by the elements of $S$, in terms of $R$.

This question is also motivated by the recent works~\cite{AGKPh26,BGK26}.
Alam, Gondek, Kalantar and Pham~\cite[Theorem~B]{AGKPh26}
estimate averages of conjugates of a fixed $g\in\Gamma$ using return
probabilities on the Schreier graph of the centralizer
$C_\Gamma(g)=\{h\in\Gamma:hg=gh\}$ of $g$ in $\Gamma$.
Given a finite subset of $\Gamma\setminus\operatorname{Rad}(\Gamma)$,
Barnett, Gondek and Kalantar~\cite{BGK26} construct exponentially
large subsets of $B_r$ on which $h\mapsto hgh^{-1}$ is injective
for every $g$ in the given set.

In our case the finite set itself grows with $r$. We denote by
$\Prob(\Gamma)$ the set of probability measures on $\Gamma$ and by
$\Prob^{\mathrm{sym}}(\Gamma)$ the subset of symmetric probability
measures. Let $\nu\in\Prob(\Gamma)$ be supported in $B_r$ and choose
$h$ and $k$ independently according to $\nu$. Since
$hgh^{-1}=kgk^{-1}$ if and only if $g\in C_\Gamma(h^{-1}k)$, we ask
how small we can make $\mathbb P(g\in C_\Gamma(h^{-1}k))$ for every
$g\in B_{r^2}\setminus\{e\}$ with the same choice of $\nu$.
The following theorem answers both questions.

\begin{theorem}\label{thm:group-estimates}
Let $\Gamma$ be a nontrivial finitely generated group with rapid decay,
let $S$ be a finite symmetric generating set, and let $|\cdot|$
be the associated word length. Then the following are equivalent.
\begin{enumerate}
\item $\operatorname{Rad}(\Gamma)=\{e\}$.
\item There is $\kappa>0$ such that
\[
\sum_{s\in S}\sum_{g\in\Gamma}
|\xi(s^{-1}gs)-\xi(g)|^2
\geq \frac{\kappa}{(\log(2+R))^2}\|\xi\|_2^2
\]
for every $R\geq1$ and every $\xi\in\ell^2(\Gamma)$ supported in
$\{g\in\Gamma:0<|g|\leq R\}$.
\item There is $\gamma>0$ such that, for every sufficiently large
integer $r$, there is $\nu_r\in\Prob^{\mathrm{sym}}(\Gamma)$
supported on the ball of radius $r$ such that, for $h$ and $k$ chosen
independently according to $\nu_r$,
\[
\mathbb P(hgh^{-1}=kgk^{-1})
\leq \exp\bigl(-(\log r)^{1+\gamma}\bigr)
~(0<|g|\leq r^{1+\gamma}).
\]
\end{enumerate}
Moreover, if these conditions hold, let
\[
\omega_0=\frac12\delta_e+\frac1{2|S|}\sum_{s\in S}\delta_s,
~\nu_r=\omega_0^{*r}.
\]
There is $c>0$ such that, for every integer $r\geq1$ and every
$g\ne e$,
\begin{equation}\label{eq:lazy-collision-bound}
\mathbb P(hgh^{-1}=kgk^{-1})
\leq \exp\left(-\frac{cr}{(\log(2+|g|+2r))^2}\right),
\end{equation}
where $h$ and $k$ are chosen independently according to $\nu_r$.
In particular, for every $\gamma>0$, these same measures satisfy
the estimate in \textup{(iii)} for all sufficiently large $r$,
where the lower bound on $r$ may depend on $\gamma$.

The lower bound in \textup{(ii)} and the exponent
in~\eqref{eq:lazy-collision-bound} are both sharp in general
(see Example~\ref{ex:leary-minasyan}).
\end{theorem}

\subsection*{Proof strategy}
The proofs of Theorems~\ref{thm:main}
and~\ref{thm:group-collision} use the same moment estimates
(Lemmas~\ref{lem:gaussian-wick} and~\ref{lem:odd-variance}).

\subsubsection*{Gaussian randomization and asymptotic freeness}
By~\cite[Theorem~2.6\textup{(iii)}]{Robert25}, to prove
Theorem~\ref{thm:main} it suffices to find self-adjoint $z_n\in A$
such that, for every noncommutative polynomial $Q$, the trace and
the norm of $Q(x_1,\ldots,x_r,z_n)$ converge to those of
$Q(x_1,\ldots,x_r,s)$, where $s$ is a semicircular element free from $A$.

The idea is to use Gaussian randomization to turn
quantitative mixing estimates for unitary averages
into asymptotic freeness.
After rescaling, we may assume that $\|x_j\|\leq1$ for every $j$.
Let $Z_N$ be the self-adjoint Gaussian linear combination of products
of $N$ elements of $\{1,e^{\pm ix_1},\ldots,e^{\pm ix_r}\}$ (see~Equation~\eqref{eq:ZN}). Wick's formula expresses each expected mixed
moment as a sum over pair partitions.
Let $U$ be the product of $N$ unitaries chosen independently
according to the probability measure
$\frac12\delta_1+\frac1{4r}\sum_{j=1}^r
(\delta_{e^{ix_j}}+\delta_{e^{-ix_j}})$. To each pair we associate
an independent copy of $U$, placing it and its adjoint at the two
positions of the pair. Suppose first that the pair
partition is noncrossing. It contains a pair of consecutive indices.
Keeping the other unitaries fixed and using traciality, we apply
Lemma~\ref{lem:two-estimates}\textup{(i)} to replace
$\mathbb E_U\tau(aUbU^*)$ by $\tau(a)\tau(b)$, up to an error
exponentially small in $N$. We repeat this for the remaining pairs.

Suppose now that two pairs cross. Applying the same estimate to
one of them gives, up to an exponentially small error, a product
of two traces, one containing $V$ and the other $V^*$, where $V$
is the unitary associated with the other pair. By traciality,
the average over $V$ is of the form
$\mathbb E_V[\tau(aV)\tau(bV^*)]$, which tends to zero by
Lemma~\ref{lem:two-estimates}\textup{(ii)}.
The first estimate uses the spectral gap on
$L^2(A,\tau)\ominus\mathbb C1$, and the second uses the
resulting spectral gap on the coarse bimodule
$L^2(A,\tau)\otimes L^2(A,\tau)$.
For the latter, we use~\cite[Lemma~2.10]{DabrowskiIoana}.
We thus show that the contribution of each crossing pair partition
tends to zero and that the sum of the contributions of the
noncrossing pair partitions converges to the corresponding mixed
moment of $s$ (Lemma~\ref{lem:gaussian-wick}).
The variance estimate in Lemma~\ref{lem:odd-variance} then gives
convergence in probability of each mixed moment.

Convergence of moments alone does not give convergence of norms.
For a polynomial $Q$ of degree at most $d\geq1$, take $m=\lfloor\sqrt N\rfloor$.
The number of pair partitions of at most $4md$ indices is bounded
by $(4md)^{2md}$. Since $m\log m=o(N)$, the error remains
exponentially small in $N$ after summing over the pair partitions
and the words in $(Q^*Q)^{2m}$. Thus the expected moment of order
$4m$ of $|Q(x_1,\ldots,x_r,Z_N)|$ differs from the corresponding
moment of $|Q(x_1,\ldots,x_r,s)|$ by an exponentially small quantity.

To apply rapid decay, we need a bound on the degree. Following
\cite[Section~2]{AmrutamJekelWasilewski26}, we replace each
$e^{\pm ix_j}$ by its Taylor polynomial of degree $N^2$. The
resulting element $P_N$ belongs to $V_{N^3}$. We show that, with
probability tending to $1$, the change in the moment of order $4m$
is exponentially small in $N$. Since
$|Q(x_1,\ldots,x_r,P_N)|^{2m}\in V_{2mdN^3}$, rapid decay gives us the following estimate
\[
\|Q(x_1,\ldots,x_r,P_N)\|
\leq [C(1+2mdN^3)^{s_0}]^{1/(2m)}
\tau\bigl(|Q(x_1,\ldots,x_r,P_N)|^{4m}\bigr)^{1/(4m)}.
\]
The factor $[C(1+2mdN^3)^{s_0}]^{1/(2m)}$ tends to $1$.
Let $G_N$ be as in Section~\ref{sec:proof-main}. We apply Markov's
inequality to $\mathbf1_{G_N}\|Q(x_1,\ldots,x_r,P_N)\|^{4m}$.
The estimate for the change in the moment on $G_N$, together with
$\mathbb P(G_N^c)\to0$, gives the upper bound on the norms in probability. The lower bound follows from convergence of the
moments of each fixed order and faithfulness of the free product trace.
A diagonal argument gives a single sequence $z_n$
of realizations of the $P_N$ (see Lemma~\ref{lem:probability-selflessness}).

For Theorem~\ref{thm:group-collision}, we take $U=\lambda_h$,
where $h$ is chosen according to $\nu_r$ as in
Theorem~\ref{thm:group-estimates}\textup{(iii)}. The collision
estimate gives both estimates required in Lemma~\ref{lem:gaussian-wick}.
Together with rapid decay, this gives selflessness for any fixed
$\gamma>0$ (Theorem~\ref{thm:collision-criterion}).

It remains to explain how we obtain the collision estimate.
The main step is to prove Theorem~\ref{thm:group-estimates}\textup{(ii)}.

\subsubsection*{A logarithmic spectral gap for conjugation}
The key group-theoretic ingredients are two consequences
of rapid decay: a uniform bound on the number of pairwise
commuting nonamenable subgroups (Lemma~\ref{lem:commuting-nonamenable}), and a logarithmic bound
on the length of strictly increasing chains of amenable
subgroups generated by elements of a ball (Lemma~\ref{lem:short-amenable-cover}). Combined with
triviality of the amenable radical, these bounds allow us
to obtain a logarithmic spectral gap for conjugation
by passing to tensor powers of the conjugation
representation (Lemma~\ref{lem:logarithmic-gap}).

The first bound (Lemma~\ref{lem:commuting-nonamenable})
gives a spectral gap for simultaneous conjugation on the $m$-tuples
generating a nonamenable subgroup, uniformly in $m$
(Lemma~\ref{lem:nonamenable-tuples}). We use the second bound
(Lemma~\ref{lem:short-amenable-cover}) to apply this spectral gap
to tensor powers of vectors supported in $B_R\setminus\{e\}$
(Lemma~\ref{lem:logarithmic-gap}).
Indeed, let $\xi$ be a nonnegative unit vector supported in $B_R\setminus\{e\}$
and choose $g_1,\ldots,g_m$ independently according to the probability
measure $p(g)=|\xi(g)|^2$. Then
\[
\mathbb P\bigl(\langle g_1,\ldots,g_m\rangle
\text{ is nonamenable}\bigr)
=\|\mathbf1_{Y_m}\xi^{\otimes m}\|_2^2,
\]
where $Y_m$ is the set of $m$-tuples generating a nonamenable subgroup.
Suppose that the left-hand side of the inequality in
Theorem~\ref{thm:group-estimates}\textup{(ii)} is at most
$c/(\log(2+R))^2$ for some sufficiently small $c>0$.
Using Lemma~\ref{lem:short-amenable-cover}, we show that the above
probability is at least $1/2$ for some $m=O((\log(2+R))^2)$. To this end, for each amenable subgroup
$H$, we partition $B_R\setminus\{e\}$ as follows. At each step we choose
a shortest word conjugating some remaining element outside $H$ and
remove all remaining elements it conjugates outside $H$. The successive
conjugates of the set removed at each step are pairwise disjoint along
the chosen word, which allows us to sum the squared errors.
Applying Lemma~\ref{lem:nonamenable-tuples} to $\xi^{\otimes m}$
then gives a contradiction. Applying Theorem~\ref{thm:group-estimates}\textup{(ii)}
at each step of the random walk associated with $\omega_0$ gives
Equation~\eqref{eq:lazy-collision-bound} and hence
Theorem~\ref{thm:group-estimates}\textup{(iii)}.

\subsection*{\texorpdfstring{Relation to the existing literature}{Relation to the existing literature}}
When $q_{ij}=q$ for all $i,j$, Corollary~\ref{cor:intro-examples}\textup{(i)}
recovers selflessness of the ordinary $q$-Gaussian $C^*$-algebras.
In fact, Klisse and Pagliero~\cite[Theorem~6.3]{KP26} proved that these
algebras are completely selfless. For each fixed $d\geq2$ and
$\max_{i,j}|q_{ij}|$ sufficiently small, Nelson and
Zeng~\cite[Theorem~1]{NelsonZeng} identified the mixed $q$-Gaussian
$C^*$-algebra with the free semicircular $C^*$-algebra. Thus, in this
case, selflessness follows from~\cite[Theorem~A]{HKER25}.
Corollary~\ref{cor:intro-examples}\textup{(i)} applies to every real
symmetric $d\times d$ matrix $Q=(q_{ij})$ with $d\geq2$ and $\max_{i,j}|q_{ij}|<1$.
Kumar, Lu and Wang~\cite[Theorem~1.1]{KLW26} proved complete selflessness of
$q$-Araki--Woods $C^*$-algebras associated with real Hilbert spaces
of dimension at least two.

In connection with Corollary~\ref{cor:intro-examples}\textup{(ii)},
Hayes, Kunnawalkam Elayavalli, Patchell and Robert~\cite[Theorem~4.2]{HKEPR25}
proved selflessness of the reduced $C^*$-algebras of the free unitary
quantum groups $U_N^+$ for $N\geq2$.
For free wreath products, Lemeux~\cite[Theorem~3.5]{Lemeux2014} proved
simplicity of $C_r(\widehat\Gamma\wr_*S_N^+)$ for $N\geq8$ and every
nontrivial discrete group $\Gamma$. If $\Gamma$ is nontrivial, finitely
generated and has rapid decay, Corollary~\ref{cor:free-wreath} gives
selflessness for every $N\geq5$.

Selflessness was already known for several of the reduced group
$C^*$-algebras in Subsection~\ref{sec:groups}.
For linear groups, Vigdorovich~\cite[Theorem~1.2]{Vig26} proved
Corollary~\ref{cor:linear-groups} without assuming rapid decay.
For finitely generated acylindrically hyperbolic groups with trivial finite
radical, selflessness was proved in~\cite[Theorem~B]{AGKP25} under
the assumption of rapid decay. Ozawa~\cite[Theorem~14 and Proposition~15]{Oza}
removed this assumption. For the finitely presented simple
Burger--Mozes groups and the Amir--Lazarovich examples, see
Rybak~\cite[Corollary~G and Example~3.42]{Rybak26}.
Selflessness of the reduced $C^*$-algebra of the Leary--Minasyan
group in Example~\ref{ex:leary-minasyan} also follows
from the work of Ma, Wang and Yang~\cite[Remark~F]{MWY25a}.

\subsection*{Organization of the paper}

In Section~\ref{sec:prelim}, we recall the definitions of selflessness,
pair partitions and rapid decay. In Section~\ref{sec:moments}, we prove
the moment estimates used in both proofs. We prove
Theorem~\ref{thm:main} in Section~\ref{sec:proof-main}. In
Section~\ref{sec:quantitative-groups}, we prove the collision
criterion (Theorem~\ref{thm:collision-criterion}) and the
characterization of triviality of the amenable radical
(Theorem~\ref{thm:group-estimates}). Together they give
Theorem~\ref{thm:group-collision}.

In Section~\ref{sec:examples}, we prove
Corollary~\ref{cor:intro-examples}. More generally, we treat quantum
automorphism groups of finite-dimensional $C^*$-algebras $B$ with
their canonical traces $\psi$ for $\dim B\geq8$, and free wreath
products $\widehat\Gamma\wr_*\mathbb G_{\mathrm{aut}}(B,\psi)$
for $\dim B\geq5$ when $\Gamma$ is a nontrivial finitely generated
group with rapid decay.

We also apply Theorem~\ref{thm:main} to reduced group $C^*$-algebras
of non-inner amenable groups with rapid decay
(Corollary~\ref{cor:groups}). We conclude with an inner amenable
group to which Theorem~\ref{thm:group-collision} applies.

\section[Preliminaries and notation]{Preliminaries and notation}\label{sec:prelim}
In this section, we collect some preliminary results and fix notation.
\begin{definition}[Probability measures]\label{def:lazy}
Let $G$ be a group. We denote by $\Prob(G)$ the set of discrete
probability measures on $G$, which we identify with the functions
$\nu:G\to[0,1]$ satisfying $\sum_{g\in G}\nu(g)=1$.
A measure $\nu\in\Prob(G)$ is \emph{symmetric} if
$\nu(g^{-1})=\nu(g)$ for every $g\in G$. We denote the set of such
measures by $\Prob^{\mathrm{sym}}(G)$. We say that $\nu\in\Prob(G)$
is \emph{lazy} if $\nu(e)\geq\frac12$.
\end{definition}
We write $\mathbb E$ for expectation with respect to all the random
variables in its argument. If $U$ and $V$ are independent random variables
with probability measures $\mu$ and $\nu$, respectively, then
$\mathbb E_U$ denotes expectation with respect to $U$, keeping $V$ fixed.
Thus, for an integrable function $F$ with respect to $\mu\otimes\nu$,
\[
\begin{aligned}
\mathbb E_U F(U,V)&=\int F(u,V)\,d\mu(u),\\
\mathbb E F(U,V)&=\mathbb E_V\bigl[\mathbb E_U F(U,V)\bigr]
=\int\!\left(\int F(u,v)\,d\mu(u)\right)d\nu(v).
\end{aligned}
\]
We recall Markov's and Chebyshev's inequalities.
Given $t>0$ and a nonnegative integrable random variable $X$,
Markov's inequality tells us that $\mathbb P(X\geq t)\leq\mathbb EX/t$.
Moreover, for a complex-valued random variable $X$ with
$\mathbb E|X|^2<\infty$, Chebyshev's inequality gives
$\mathbb P(|X-\mathbb EX|\geq t)
\leq\mathbb E|X-\mathbb EX|^2/t^2$.

We say that a sequence $(X_n)_{n\geq1}$ of random variables
on a probability space $(\Omega,\mathcal F,\mathbb P)$ converges
\emph{in probability} to a random variable $X$ on
$(\Omega,\mathcal F,\mathbb P)$ if, for every $\varepsilon>0$,
$\mathbb P(|X_n-X|\geq\varepsilon)\to0$ as $n\to\infty$.
\subsection{Selflessness}\label{sec:selfless-prelim}
All free products are reduced free products with respect to the given
states. For a tracial state $\tau$ on a $C^*$-algebra $A$, write
$\|a\|_2=\tau(a^*a)^{1/2}$ for $a\in A$.
\begin{definition}[Norm ultrapower]
Let $A$ be a unital $C^*$-algebra with a tracial state $\tau$ and let
$\omega$ be a free ultrafilter on $\mathbb N$. The \emph{norm ultrapower}
of $A$ is
$A^\omega=\ell^\infty(\mathbb N,A)/\{(a_n):\lim_{n\to\omega}\|a_n\|=0\}$.
Here $\ell^\infty(\mathbb N,A)$ consists of bounded sequences in $A$
and $(a_n)_\omega$ denotes the class of $(a_n)$.
The norm of $(a_n)_\omega$ is given by
$\|(a_n)_\omega\|=\lim_{n\to\omega}\|a_n\|$. The trace is
$\tau_\omega((a_n)_\omega)=\lim_{n\to\omega}\tau(a_n)$ and the diagonal
embedding $\Delta_A(a)=(a)_\omega$ sends $a$ to the class of the constant
sequence with value $a$.
\end{definition}
We use the following equivalent formulation of Robert's definition;
see~\cite[Definition~2.1 and Section~1]{Robert25}.
\begin{definition}[Selflessness]\label{def:selfless}
Let $A\neq\mathbb C$ be a separable unital $C^*$-algebra with a faithful
tracial state $\tau$. The pair $(A,\tau)$ is \emph{selfless} if there
are a free ultrafilter $\omega$ on $\mathbb N$ and a unital
trace-preserving embedding
$\theta:(A,\tau)*(A,\tau)\to(A^\omega,\tau_\omega)$ whose restriction
to the first copy of $A$ is $\Delta_A$.
\end{definition}
Let $A$ and $\tau$ be as in Definition~\ref{def:selfless}.
By~\cite[Theorem~2.6\textup{(iii)}]{Robert25}, to prove selflessness it
is enough to find such an embedding in which the second copy of $(A,\tau)$ is
replaced by a nontrivial $C^*$-probability space with faithful GNS
representation. We use $(C([-2,2]),\nu_{\mathrm{sc}})$, where
$d\nu_{\mathrm{sc}}(t)=(2\pi)^{-1}\sqrt{4-t^2}\,dt$. Let $s(t)=t$ be
the coordinate function in $C([-2,2])$, and let
$\sigma=\tau*\nu_{\mathrm{sc}}$ be the free product trace on
$(A,\tau)*(C([-2,2]),\nu_{\mathrm{sc}})$.
\begin{definition}[Noncommutative $*$-polynomials]
Let $r\geq1$ be an integer. A noncommutative $*$-polynomial in
$r+1$ variables is a finite sum $Q(X_1,\ldots,X_r,Y)=\sum_w c_w w$,
where $c_w\in\mathbb C$ and
$w$ ranges over words in $X_1,\ldots,X_r,Y,X_1^*,\ldots,X_r^*,Y^*$.
The empty word is $1$. Let $A$ be a unital $C^*$-algebra,
$x=(x_1,\ldots,x_r)\in A^r$ and $y\in A$. We write
$Q(x,y)=Q(x_1,\ldots,x_r,y)=\sum_w c_w w(x,y)$, where $w(x,y)$
is obtained by replacing $X_j,Y,X_j^*,Y^*$ by $x_j,y,x_j^*,y^*$,
respectively.
\end{definition}

Let $(\Omega,\mathcal F,\mathbb P)$ be a probability space.
Let $A$ be a unital $C^*$-algebra with a tracial state $\tau$
and let $x=(x_1,\ldots,x_r)\in A^r$. Recall that a random variable
$P:\Omega\to A$ is self-adjoint if $P(\eta)^*=P(\eta)$ for every
$\eta\in\Omega$. For a noncommutative $*$-polynomial $Q(X_1,\ldots,X_r,Y)$,
we write $Q(x,P)$ for the random variable given by
$Q(x,P)(\eta)=Q(x,P(\eta))$ for every $\eta\in\Omega$. Thus
\[
\tau(Q(x,P))(\eta)=\tau(Q(x,P(\eta)))~
\text{and}~
\|Q(x,P)\|(\eta)=\|Q(x,P(\eta))\|.
\]

We finish this subsection with the following elementary lemma which will be used in the proofs of
Theorems~\ref{thm:main} and~\ref{thm:collision-criterion}.
\begin{lemma}\label{lem:probability-selflessness}
Let $A\neq\mathbb C$ be a unital $C^*$-algebra generated by
$x=(x_1,\ldots,x_r)$ and let $\tau$ be a faithful tracial state
on $A$. Let $(\Omega,\mathcal F,\mathbb P)$ be a probability
space and let $P_N:\Omega\to A$, $N\geq1$, be self-adjoint
$A$-valued random variables. Suppose that, for every noncommutative $*$-polynomial
$Q(X_1,\ldots,X_r,Y)$ and every $\varepsilon>0$,
\[
\begin{aligned}
\mathbb P\bigl(\{\eta\in\Omega:
|\tau(Q(x,P_N(\eta)))-\sigma(Q(x,s))|\geq\varepsilon\}\bigr)&\longrightarrow0,\\
\mathbb P\bigl(\{\eta\in\Omega:
\bigl|\|Q(x,P_N(\eta))\|-\|Q(x,s)\|\bigr|\geq\varepsilon\}\bigr)&\longrightarrow0
\end{aligned}
\]
as $N\to\infty$. Then $(A,\tau)$ is selfless.
\end{lemma}
\begin{proof}
We claim that there exists a sequence $(z_n)_{n\geq1}$ of
self-adjoint elements of $A$ such that
\begin{equation}\label{eq:polynomial-realizations}
\lim_{n\to\infty}\tau(Q(x,z_n))=\sigma(Q(x,s)),~
\lim_{n\to\infty}\|Q(x,z_n)\|=\|Q(x,s)\|
\end{equation}
for every noncommutative $*$-polynomial $Q$ with coefficients
in $\mathbb Q+i\mathbb Q$.

Assuming the claim, let us finish the proof. Taking $Q=Y$,
we obtain $\|z_n\|\to\|s\|=2$. In particular,
$\sup_n\|z_n\|<\infty$. Thus, by density of $\mathbb Q+i\mathbb Q$
in $\mathbb C$ and uniform boundedness of $(z_n)$,
Equation~\eqref{eq:polynomial-realizations} holds for every
noncommutative $*$-polynomial $Q$ with complex coefficients.

Fix a free ultrafilter $\omega$ on $\mathbb N$. We claim that
the map
$\theta:Q(x,s)\longmapsto(Q(x,z_n))_\omega$
is well defined. Indeed, if $Q(x,s)=Q'(x,s)$, then applying
Equation~\eqref{eq:polynomial-realizations} to $Q-Q'$, we obtain
\[
\lim_{n\to\infty}\|Q(x,z_n)-Q'(x,z_n)\|
=\|Q(x,s)-Q'(x,s)\|=0.
\]
Since evaluation of $*$-polynomials at $(x,z_n)$ is a unital
$*$-homomorphism for every $n\geq1$, so is $\theta$.
Moreover, by Equation~\eqref{eq:polynomial-realizations},
\[
\begin{aligned}
\|\theta(Q(x,s))\|
&=\lim_{n\to\omega}\|Q(x,z_n)\|=\|Q(x,s)\|,\\
\tau_\omega(\theta(Q(x,s)))
&=\lim_{n\to\omega}\tau(Q(x,z_n))=\sigma(Q(x,s)).
\end{aligned}
\]
Since $x_1,\ldots,x_r$ generate $A$ and $s$ generates $C([-2,2])$,
$\theta$ extends by continuity to a unital trace-preserving embedding
\[
\theta:(A,\tau)*(C([-2,2]),\nu_{\mathrm{sc}})
\longrightarrow(A^\omega,\tau_\omega).
\]
Since $\theta(x_j)=(x_j)_\omega$ for every $1\leq j\leq r$,
we have $\theta|_A=\Delta_A$. Thus $(A,\tau)$ is selfless
by~\cite[Theorem~2.6\textup{(iii)}]{Robert25}.

We now prove the claim. Enumerate the noncommutative
$*$-polynomials in $r+1$ variables with coefficients in
$\mathbb Q+i\mathbb Q$ as $Q_1,Q_2,\ldots$.
Fix $n\geq1$. For $N\geq1$, let
\[
\begin{aligned}
E_{n,N}&=\bigcup_{j=1}^n
\bigl\{\eta\in\Omega:
|\tau(Q_j(x,P_N(\eta)))-\sigma(Q_j(x,s))|\geq 1/n\bigr\},\\
F_{n,N}&=\bigcup_{j=1}^n
\bigl\{\eta\in\Omega:
\bigl|\|Q_j(x,P_N(\eta))\|-\|Q_j(x,s)\|\bigr|\geq 1/n\bigr\}.
\end{aligned}
\]
By hypothesis,
\[
\begin{aligned}
\mathbb P(E_{n,N}\cup F_{n,N})
&\leq\sum_{j=1}^n
\mathbb P\bigl(|\tau(Q_j(x,P_N))-\sigma(Q_j(x,s))|\geq 1/n\bigr)\\
&\phantom{\leq}{}+\sum_{j=1}^n
\mathbb P\bigl(\bigl|\|Q_j(x,P_N)\|-\|Q_j(x,s)\|\bigr|
\geq 1/n\bigr)\longrightarrow0
\end{aligned}
\]
as $N\to\infty$. Let $N_0=0$. For each $n\geq1$, choose
$N_n>N_{n-1}$ such that $\mathbb P(E_{n,N_n}\cup F_{n,N_n})<1$.
Choose $\eta_n\in\Omega\setminus(E_{n,N_n}\cup F_{n,N_n})$
and let $z_n=P_{N_n}(\eta_n)$. Then $z_n=z_n^*\in A$ and,
for every $1\leq j\leq n$,
\[
\begin{aligned}
|\tau(Q_j(x,z_n))-\sigma(Q_j(x,s))|&<\tfrac1n,\\
\bigl|\|Q_j(x,z_n)\|-\|Q_j(x,s)\|\bigr|&<\tfrac1n.
\end{aligned}
\]
Since these inequalities hold for every $n\geq j$,
Equation~\eqref{eq:polynomial-realizations} follows.
\end{proof}
\subsection{Pair partitions}\label{sec:pairs}
\begin{definition}[Pair partitions]\label{def:pair-partitions}
Let $n\geq1$. A \emph{pair partition} of $\{1,\ldots,n\}$ is a partition of
$\{1,\ldots,n\}$ into sets with exactly two elements. Let
$\mathcal P_2(n)$ be the set of pair partitions of $\{1,\ldots,n\}$. A pair
partition $\pi$ is \emph{noncrossing} if there are no
$\{i,k\},\{i',k'\}\in\pi$ with $i<i'<k<k'$.
\end{definition}
For $m\geq1$, we have $|\mathcal P_2(2m)|=(2m-1)!!$, where
$(2m-1)!!=1\cdot3\cdots(2m-1)$. For odd $n$, we have
$\mathcal P_2(n)=\varnothing$.
\subsection{Groups}\label{sec:groups-prelim}
Let $\Gamma$ be a finitely generated group. Word lengths on $\Gamma$ are
taken with respect to finite symmetric generating sets of $\Gamma$, and any two
word lengths $|\cdot|$ and $|\cdot|'$ satisfy $|\cdot|\leq c|\cdot|'$
for some $c\geq1$. Given a word length
$|\cdot|$, let $B_n=\{g\in\Gamma:|g|\leq n\}$ for $n\geq0$. For
$g\in\Gamma$, let $C_\Gamma(g)=\{h\in\Gamma:hg=gh\}$, and let
$\lambda_g\delta_h=\delta_{gh}$ on $\ell^2(\Gamma)$. Let
$C_r^*(\Gamma)=C^*(\lambda_g:g\in\Gamma)$ and let
$\tau_\Gamma(a)=\langle a\delta_e,\delta_e\rangle$ be its canonical
trace. For a finitely supported $f:\Gamma\to\mathbb C$, let
$\lambda(f)=\sum_{g\in\Gamma}f(g)\lambda_g$. Since
$\lambda(f)\delta_e=\sum_{g\in\Gamma}f(g)\delta_g$, we have
$\|\lambda(f)\|_2=\|\lambda(f)\delta_e\|_{\ell^2(\Gamma)}=\|f\|_{\ell^2(\Gamma)}$.
\begin{definition}[Rapid decay]\label{def:rd}
The group $\Gamma$ has \emph{rapid decay with respect to} a word length
$|\cdot|$ if there are $C>0$ and $s_0\geq0$ such that
$\|\lambda(f)\|\leq C(1+n)^{s_0}\|f\|_2$ for all $n\geq0$ and all $f$
with $\operatorname{supp}(f)\subseteq B_n$.
\end{definition}
If $|\cdot|\leq c|\cdot|'$, then every ball of radius $n$ for
$|\cdot|'$ lies in $B_{cn}$, and
$C(1+cn)^{s_0}\leq Cc^{s_0}(1+n)^{s_0}$. Hence rapid decay does not
depend on the word length, and we say that $\Gamma$ has rapid
decay.

Let $G$ be a discrete group and let $g_1,g_2,\ldots$ be independent
random variables with law $\nu\in\Prob(G)$. Recall that the random walk
$X_0=e$, $X_k=g_1\cdots g_k$ for $k\geq1$, is lazy if
$\mathbb P(X_{k+1}=X_k)=\nu(e)\geq\frac12$ for every $k\geq0$.
If $\nu\in\Prob^{\mathrm{sym}}(G)$ is lazy
and $\pi$ is a unitary representation of $G$, then $\pi(\nu)=\sum_{g\in G}\nu(g)\pi(g)$ is self-adjoint and
$\pi(\nu)\geq\nu(e)1-(1-\nu(e))1\geq0$. Since
$\|\pi(\nu)\|\leq\sum_{g\in G}\nu(g)=1$, we have $0\leq\pi(\nu)\leq1$.
For the left regular representation, write
$\lambda_G(\nu)=\sum_{g\in G}\nu(g)\lambda_g$.
For $k\geq1$ and $g\in G$, we have
$\nu^{*k}(g)=\mathbb P(X_k=g)=\mathbb P(g_1\cdots g_k=g)$. Let
$\nu^{*0}=\delta_e$.

\subsection[Logarithmic estimates]{Logarithmic estimates}\label{sec:logarithmic-estimates}
We shall need the following logarithmic estimates, which are again elementary and well-known. We add them here for the sake of completeness.
Fix $d,L\geq1$, $C>0$ and $s_0\geq0$. Observe that for very large $m$,
\begin{equation}\label{eq:coefficient-growth}
\log\bigl(L^{4m}(4md)^{2md}(2md+1)\bigr)
=O(m\log m).
\end{equation}

\begin{lemma}\label{lem:logarithmic-N}
Let $m=\lfloor\sqrt N\rfloor$, let $J$ be a nonempty finite set and
fix $0<\alpha,\beta<1$. For all sufficiently large $N$, we have
\begin{enumerate}
\item $\displaystyle\frac{\sqrt2\,Ne^{2N}|J|^{N/2}}{(N^2+1)!}
\leq e^{-N^2\log N}$,
\item $L^{4m}(4md)^{2md}(2md\,\alpha^N+\beta^N)
\leq\max\{\alpha,\beta\}^{N/2}$,
\item $4md\,L^{4m}e^{-N^2\log N}e^{4md(3+\log|J|)N}
\leq e^{-\frac12 N^2\log N}$.
\end{enumerate}
Moreover, $[C(1+2mdN^3)^{s_0}]^{1/(2m)}\to1$ as $N\to\infty$.
\end{lemma}
\begin{proof}
Since $\log(n!)\geq\int_1^n\log t\,dt=n\log n-n+1$, we have
\[
\begin{aligned}
\log\frac{\sqrt2\,Ne^{2N}|J|^{N/2}}{(N^2+1)!}
&\leq\tfrac12\log2+\log N+(2+\tfrac12\log|J|)N
-N^2(2\log N-1)\\
&\leq-N^2\log N
\end{aligned}
\]
for all sufficiently large $N$. This proves \textup{(i)}.
Since $m\log m=O(\sqrt N\log N)=o(N)$, Equation~\eqref{eq:coefficient-growth}
gives, for all sufficiently large $N$,
\[
\begin{aligned}
L^{4m}(4md)^{2md}(2md\,\alpha^N+\beta^N)
&\leq L^{4m}(4md)^{2md}(2md+1)\max\{\alpha,\beta\}^N\\
&\leq\max\{\alpha,\beta\}^{-N/2}\max\{\alpha,\beta\}^N
=\max\{\alpha,\beta\}^{N/2}.
\end{aligned}
\]
For \textup{(iii)}, we have
$\log(4md)+4m\log L+4md(3+\log|J|)N=O(N^{3/2})=o(N^2\log N)$.
Finally,
\[
[C(1+2mdN^3)^{s_0}]^{1/(2m)}
=\exp\left(\frac{\log C+s_0\log(1+2mdN^3)}{2m}\right)\longrightarrow1.
\]
\end{proof}
\begin{lemma}\label{lem:logarithmic-r}
Fix $\gamma>0$ and let $m=\lfloor(\log r)^{1+\gamma/2}\rfloor$.
For all sufficiently large $r$, we have
\begin{enumerate}
\item $4md\leq r$ and $8md\leq r^\gamma$,
\item $L^{4m}(4md)^{2md}(2md+1)e^{-\frac12(\log r)^{1+\gamma}}
\leq e^{-\frac14(\log r)^{1+\gamma}}$.
\end{enumerate}
Moreover, $[C(1+2mdr)^{s_0}]^{1/(2m)}\to1$ and
$e^{-(\log r)^{1+\gamma}/(16m)}\to0$ as $r\to\infty$.
\end{lemma}
\begin{proof}
Since $(\log r)^{1+\gamma/2}/r^c\to0$ for every $c>0$, \textup{(i)} follows.
Since $m\sim(\log r)^{1+\gamma/2}$ and
$\log m\leq(1+\gamma/2)\log\log r$, we have
\begin{equation}\label{eq:collision-growth}
\frac m{\log r}\to\infty,~
\frac{m\log m}{(\log r)^{1+\gamma}}
\leq\Bigl(1+\frac\gamma2\Bigr)\frac{\log\log r}{(\log r)^{\gamma/2}}\to0
~(r\to\infty).
\end{equation}
Thus, by Equation~\eqref{eq:coefficient-growth},
$\log\bigl(L^{4m}(4md)^{2md}(2md+1)\bigr)=o((\log r)^{1+\gamma})$,
which gives \textup{(ii)}.
Since $1+2mdr\leq r^{1+\gamma}$ for all sufficiently large $r$ by
\textup{(i)}, Equation~\eqref{eq:collision-growth} gives
\[
\frac{\log C+s_0\log(1+2mdr)}{2m}\longrightarrow0~
\text{and}~
\frac{(\log r)^{1+\gamma}}{16m}\longrightarrow\infty.
\]
\end{proof}

\section{Moment estimates}\label{sec:moments}
Throughout this section, $A\neq\mathbb C$ is a separable unital
$C^*$-algebra with a faithful tracial state $\tau$, and $s$ and $\sigma$ are
as in Subsection~\ref{sec:selfless-prelim}.

In this section, we construct a random self-adjoint element
$Z_N\in A$ and compare its expected mixed moments with those of $s$
(Lemma~\ref{lem:gaussian-wick}).

Our approach is similar to that of Bandeira, Boedihardjo and van
Handel~\cite[Section~7.1]{BBvH23}. As in their proof, we use Wick's
formula and consider separately the contributions of crossing and
noncrossing pair partitions.

Let $\mu=\sum_{j\in J}p_j\delta_{v_j}\in\Prob^{\mathrm{sym}}(\mathcal U(A))$,
where $J$ is a finite index set, $v_j$ belongs to the unitary group
$\mathcal U(A)$, $p_j\geq0$ and $\sum_{j\in J}p_j=1$.
For $a\in A$, let
\begin{equation}\label{eq:unitary-averages}
\Phi(a)=\int uau^*\,d\mu(u)~\text{and}~
R=\int u\otimes(u^*)^{\mathrm{op}}\,d\mu(u)\in A\otimes_{\min}A^{\mathrm{op}},
\end{equation}
where $A^{\mathrm{op}}$ is the opposite algebra, with
$x^{\mathrm{op}}y^{\mathrm{op}}=(yx)^{\mathrm{op}}$.

For $N\geq1$ and $\eta=(j_1,\ldots,j_N)\in J^N$, let
$p_\eta=p_{j_1}\cdots p_{j_N}$ and $U_\eta=v_{j_1}\cdots v_{j_N}$. Let
$(\gamma_\eta)_{\eta\in J^N}$ be independent complex Gaussian random
variables with density $\pi^{-1}e^{-|z|^2}$, and let
\begin{equation}\label{eq:ZN}
Z_N=\frac1{\sqrt2}\sum_{\eta\in J^N}\sqrt{p_\eta}
\bigl(\gamma_\eta U_\eta+\overline{\gamma_\eta}U_\eta^*\bigr).
\end{equation}
Let $U$ be a random unitary chosen according to
$\mu^{*N}=\sum_{\eta\in J^N}p_\eta\delta_{U_\eta}$.

We first claim that
$\mathbb E(Z_N\otimes Z_N)=\mathbb E_U(U\otimes U^*)$.
Indeed, for $\eta,\eta'\in J^N$, we have
$\mathbb E(\gamma_\eta\gamma_{\eta'})
=\mathbb E(\overline{\gamma_\eta}\,\overline{\gamma_{\eta'}})=0$ and
$\mathbb E(\gamma_\eta\overline{\gamma_{\eta'}})
=\mathbb E(\overline{\gamma_\eta}\gamma_{\eta'})=\delta_{\eta,\eta'}$.
It follows from~Equation~\eqref{eq:ZN} that
\begin{align*}
\mathbb E(Z_N\otimes Z_N)
&=\frac12\sum_{\eta\in J^N}p_\eta
\bigl(U_\eta\otimes U_\eta^*+U_\eta^*\otimes U_\eta\bigr)
=\frac12\bigl(\mathbb E_U(U\otimes U^*)
+\mathbb E_U(U^*\otimes U)\bigr).
\end{align*}
Since $\mu$ is symmetric and
$(v_{j_1}\cdots v_{j_N})^*=v_{j_N}^*\cdots v_{j_1}^*$,
reversing the order of the factors and taking adjoints gives
$\mu^{*N}(u^*)=\mu^{*N}(u)$ for every $u\in\mathcal U(A)$.
Consequently, $\mathbb E_U(U^*\otimes U)=\mathbb E_U(U\otimes U^*)$,
proving the claim.

We now use Wick's formula to compute the higher moments of
$Z_N$ (cf.~\cite[Corollary~7.4]{BBvH23}). Let $n\geq1$ and
$\pi\in\mathcal P_2(n)$. Let $(U_{\{i,j\}})_{\{i,j\}\in\pi}$
be independent copies of $U$. For each $\{i,j\}\in\pi$ with $i<j$,
let $Y_i=U_{\{i,j\}}$ and $Y_j=U_{\{i,j\}}^*$.

Let $f_1,\ldots,f_n$ be linear functionals on the linear span of
$\{U_\eta,U_\eta^*:\eta\in J^N\}$. By Wick's formula~\cite[Theorem~22.3 and
Remark~22.5\textup{(2)}]{NS06}, the preceding claim and independence, we have
\[
\begin{aligned}
\mathbb E\prod_{j=1}^n f_j(Z_N)
&=\sum_{\pi\in\mathcal P_2(n)}
  \prod_{\substack{\{i,j\}\in\pi\\ i<j}}
  \mathbb E[f_i(Z_N)f_j(Z_N)]\\
&=\sum_{\pi\in\mathcal P_2(n)}
  \prod_{\substack{\{i,j\}\in\pi\\ i<j}}
  \mathbb E_U[f_i(U)f_j(U^*)]\\
&=\sum_{\pi\in\mathcal P_2(n)}
  \mathbb E\prod_{j=1}^n f_j(Y_j).
\end{aligned}
\]
Since the above span is finite dimensional, we obtain
\begin{equation}\label{eq:wick-tensor}
\mathbb E(Z_N\otimes\cdots\otimes Z_N)
=\sum_{\pi\in\mathcal P_2(n)}\mathbb E(Y_1\otimes\cdots\otimes Y_n)
\end{equation}
in the algebraic tensor product of $n$ copies of $A$, where the $Y_i$
depend on $\pi$. If $n$ is odd, then $\mathcal P_2(n)=\varnothing$, and
both sides of Equation~\eqref{eq:wick-tensor} vanish.

\begin{lemma}\label{lem:two-estimates}
Let $N\geq1$ and $\alpha,\beta\geq0$.
\begin{enumerate}
\item If $\|\Phi(a)-\tau(a)1\|_2\leq\alpha\|a-\tau(a)1\|_2$ for all
$a\in A$, then
$\bigl|\mathbb E_U\tau(aUbU^*)-\tau(a)\tau(b)\bigr|
\leq\alpha^N\|a\|_2\|b\|_2$ for all $a,b\in A$.
\item If $\|R\|_{A\otimes_{\min}A^{\mathrm{op}}}\leq\beta$, then
$\bigl|\mathbb E_U[\tau(aU)\tau(bU^*)]\bigr|
\leq\beta^N\|a\|\|b\|$ for all $a,b\in A$.
\end{enumerate}
\end{lemma}
\begin{proof}
For $a,b\in A$, we have
\begin{align*}
\Phi^N(b)
&=\sum_{\eta\in J^N}p_\eta U_\eta bU_\eta^*
=\mathbb E_U(UbU^*),\\
\mathbb E_U\tau(aUbU^*)
&=\sum_{\eta\in J^N}p_\eta\tau(aU_\eta bU_\eta^*)
=\tau\bigl(a\Phi^N(b)\bigr).
\end{align*}
Since $\tau\circ\Phi=\tau$ and $\Phi(1)=1$, the assumption in
\textup{(i)}, applied to $\Phi^k(b)$ for $0\leq k<N$, gives
$\|\Phi^N(b)-\tau(b)1\|_2 = \|\Phi^{N}(b-\tau(b)1)\|_2\leq\alpha^N\|b-\tau(b)1\|_2\leq\alpha^N\|b\|_2$.
Thus
\begin{align*}
\bigl|\mathbb E_U\tau(aUbU^*)-\tau(a)\tau(b)\bigr|
&=\bigl|\tau\bigl(a(\Phi^N(b)-\tau(b)1)\bigr)\bigr|\\
&\leq \|a\|_2\|\Phi^N(b)-\tau(b)1\|_2
\leq\alpha^N\|a\|_2\|b\|_2.
\end{align*}
For \textup{(ii)}, let $\tau^{\mathrm{op}}(a^{\mathrm{op}})=\tau(a)$.
Since $(v_{j_1}^*)^{\mathrm{op}}\cdots(v_{j_N}^*)^{\mathrm{op}}
=(v_{j_N}^*\cdots v_{j_1}^*)^{\mathrm{op}}=(U_\eta^*)^{\mathrm{op}}$
for $\eta=(j_1,\ldots,j_N)$, we have
\[
R^N=\Bigl(\sum_{j\in J}p_jv_j\otimes(v_j^*)^{\mathrm{op}}\Bigr)^N
=\sum_{\eta\in J^N}p_\eta U_\eta\otimes(U_\eta^*)^{\mathrm{op}}.
\]
Hence
\begin{align*}
\bigl|\mathbb E_U[\tau(aU)\tau(bU^*)]\bigr|
&=\Bigl|\sum_{\eta\in J^N}p_\eta\tau(aU_\eta)\tau(U_\eta^*b)\Bigr|\\
&=\bigl|(\tau\otimes\tau^{\mathrm{op}})
\bigl((a\otimes b^{\mathrm{op}})R^N\bigr)\bigr|\leq\|a\|\|b\|\|R\|^N\leq\beta^N\|a\|\|b\|.
\end{align*}
\end{proof}

We now compare the expected mixed moments of $Z_N$ with those of $s$.
\begin{lemma}\label{lem:gaussian-wick}
Let $N,m\geq1$, let $a_0,\ldots,a_{2m}\in A$, and let $\mathcal W$ be the
set of products of at most $4m$ elements of
$\{a_0,\ldots,a_{2m}\}\cup\{U_\eta,U_\eta^*:\eta\in J^N\}$. Let
$\alpha,\beta\geq0$, and assume that the following hold.
\begin{enumerate}
\item $|\mathbb E_U\tau(aUbU^*)-\tau(a)\tau(b)|\leq\alpha\|a\|\|b\|$ for
all $a\in A$ and $b\in\mathcal W$.
\item $|\mathbb E_U[\tau(aU)\tau(bU^*)]|\leq\beta\|a\|\|b\|$ for all
$a,b\in A$.
\end{enumerate}
Then
\begin{equation}\label{eq:wick-moment}
\bigl|\mathbb E\tau(a_0Z_Na_1\cdots Z_Na_{2m})
-\sigma(a_0sa_1\cdots sa_{2m})\bigr|
\leq(2m-1)!!\,(m\alpha+\beta)\prod_{j=0}^{2m}\|a_j\|.
\end{equation}
\end{lemma}
\begin{proof}
Applying the linear map
$b_1\otimes\cdots\otimes b_{2m}\mapsto\tau(a_0b_1a_1\cdots b_{2m}a_{2m})$
to Equation~\eqref{eq:wick-tensor} with $n=2m$, we obtain
\begin{equation}\label{eq:wick-expansion}
\mathbb E\tau(a_0Z_Na_1\cdots Z_Na_{2m})
=\sum_{\pi\in\mathcal P_2(2m)}
\mathbb E\tau(a_0Y_1a_1\cdots Y_{2m}a_{2m}).
\end{equation}
For $x,y\in A$ and $b\in\mathcal W$, we have
\begin{equation}\label{eq:unitary-trace-estimate}
\begin{aligned}
\bigl|\mathbb E_U\tau(xUbU^*y)-\tau(b)\tau(xy)\bigr|
&=\bigl|\mathbb E_U\tau(yxUbU^*)-\tau(yx)\tau(b)\bigr|\\&\overset{\text{(i)}}{\leq}
\alpha\|yx\|\|b\|\leq\alpha\|x\|\|b\|\|y\|.
\end{aligned}
\end{equation}

\medskip\noindent\emph{Case 1: $\pi$ is noncrossing.} Take
$\{i,i+1\}\in\pi$. Such a pair exists because any point between the
endpoints of a shortest pair would have to belong to a shorter pair.
We claim that, in computing the expected trace, we may replace
$a_{i-1}Y_i a_iY_i^*a_{i+1}$ by $\tau(a_i)a_{i-1}a_{i+1}$ up to an
error of at most $\alpha\prod_{j=0}^{2m}\|a_j\|$.
Products indexed by $j$ are
ordered by increasing $j$ and are $1$ when the index set is empty. Let
\[
x=a_0\Bigl(\prod_{j=1}^{i-1}Y_ja_j\Bigr),~
y=a_{i+1}\Bigl(\prod_{j=i+2}^{2m}Y_ja_j\Bigr).
\]
Then $Y_{i+1}=Y_i^*$ and $x,y$ depend only on the other pairs.
Averaging first over $Y_i$ and then over the remaining unitaries, we obtain
\begin{align*}
\bigl|\mathbb E\tau(a_0Y_1a_1\cdots Y_{2m}a_{2m})
-\tau(a_i)\mathbb E\tau(xy)\bigr|
&\leq\mathbb E\bigl|\mathbb E_{Y_i}\tau(xY_ia_iY_i^*y)-\tau(a_i)\tau(xy)\bigr|\\
&\mathrel{\overset{\mathclap{\text{Equation~\eqref{eq:unitary-trace-estimate}}}}{\leq\vphantom{\Big|}}}
\alpha\mathbb E\bigl[\|x\|\|a_i\|\|y\|\bigr]
\leq\alpha\prod_{j=0}^{2m}\|a_j\|.
\end{align*}
Deleting $\{i,i+1\}$ gives a noncrossing pairing $\pi'$ for $xy$,
with $a_{i-1},a_i,a_{i+1}$ replaced by $a_{i-1}a_{i+1}$.
Let $c_\pi$ be the product of $m+1$ traces obtained by repeating this
procedure and taking the trace of the final coefficient. Thus
$c_\pi=\tau(a_i)c_{\pi'}$, where $c_{\pi'}$ is computed for $xy$.
Adding and subtracting $\tau(a_i)\mathbb E\tau(xy)$, we obtain
\begin{align*}
\bigl|\mathbb E\tau(a_0Y_1a_1\cdots Y_{2m}a_{2m})-c_\pi\bigr|
&\leq\bigl|\mathbb E\tau(a_0Y_1a_1\cdots Y_{2m}a_{2m})
-\tau(a_i)\mathbb E\tau(xy)\bigr|\\
&\phantom{\leq}{}+|\tau(a_i)|\,\bigl|\mathbb E\tau(xy)-c_{\pi'}\bigr|\\
&\leq\alpha\prod_{j=0}^{2m}\|a_j\|
+|\tau(a_i)|\,\bigl|\mathbb E\tau(xy)-c_{\pi'}\bigr|.
\end{align*}
Each remaining coefficient is a product of at most $2m$ of the
original coefficients and hence belongs to $\mathcal W$. Since
$|\tau(a_i)|\,\|a_{i-1}a_{i+1}\|\leq\|a_{i-1}\|\|a_i\|\|a_{i+1}\|$,
iteration gives
\[
\bigl|\mathbb E\tau(a_0Y_1a_1\cdots Y_{2m}a_{2m})-c_\pi\bigr|
\leq\sum_{l=1}^m\alpha\prod_{j=0}^{2m}\|a_j\|
=m\alpha\prod_{j=0}^{2m}\|a_j\|.
\]
Observe that
$\tau(a_0Y_1a_1\cdots Y_{2m}a_{2m})
=\tau(Y_1a_1\cdots Y_{2m}a_{2m}a_0)$.
Since $s$ is semicircular and free from $A$,
by~\cite[Example~14.6\textup{(2)}, Equation~(14.5)]{NS06},
\[
\sigma(a_0sa_1\cdots sa_{2m})
=\sigma(sa_1\cdots sa_{2m}a_0)
=\sum_{\substack{\pi\in\mathcal P_2(2m)\\\pi\text{ noncrossing}}}c_\pi.
\]
Indeed, by~\cite[Equation~(22.10) and the paragraph following it]{NS06},
the blocks of the Kreweras complement of $\pi$ are the cycles of
$\pi(1\,2\,\cdots\,2m)$. For $\{i,i+1\}\in\pi$, this permutation
fixes $i$ and sends $i-1$ to $i+1$ modulo $2m$. Thus the product of
traces over these blocks is $\tau(a_i)c_{\pi'}=c_\pi$ by induction.

\medskip\noindent\emph{Case 2: $\pi$ is crossing.} Take
$\{i,k\},\{i',k'\}\in\pi$ with $i<i'<k<k'$. Let
\[
b=a_i\Bigl(\prod_{j=i+1}^{k-1}Y_ja_j\Bigr),~
c=a_k\Bigl(\prod_{j=k+1}^{2m}Y_ja_j\Bigr)
a_0\Bigl(\prod_{j=1}^{i-1}Y_ja_j\Bigr).
\]
Then $\tau(a_0Y_1a_1\cdots Y_{2m}a_{2m})=\tau(cY_ibY_i^*)$.
Since $b$ contains $k-i$ coefficients and $k-i-1$ unitaries,
$2(k-i)-1\leq4m-3$ gives $b\in\mathcal W$.
Fix all copies other than $Y_i=U_{\{i,k\}}$.
By Equation~\eqref{eq:unitary-trace-estimate} with $x=c$ and $y=1$,
\[
\bigl|\mathbb E_{Y_i}\tau(cY_ibY_i^*)-\tau(b)\tau(c)\bigr|
\leq\alpha\|c\|\|b\|\leq\alpha\prod_{j=0}^{2m}\|a_j\|.
\]
Since $i<i'<k<k'$, $Y_{i'}$ occurs in $b$ and $Y_{k'}=Y_{i'}^*$ in $c$.
Thus $\tau(b)=\tau(xY_{i'})$ and $\tau(c)=\tau(yY_{i'}^*)$,
where $x,y$ do not depend on $Y_{i'}$ and
$\|x\|\|y\|\leq\prod_{j=0}^{2m}\|a_j\|$. Hence
\begin{align*}
\bigl|\mathbb E\tau(a_0Y_1a_1\cdots Y_{2m}a_{2m})\bigr|
&\leq\mathbb E\bigl|\mathbb E_{Y_i}\tau(cY_ibY_i^*)-\tau(b)\tau(c)\bigr|
+\bigl|\mathbb E[\tau(b)\tau(c)]\bigr|\\
&\leq\alpha\prod_{j=0}^{2m}\|a_j\|
+\mathbb E\bigl|\mathbb E_{Y_{i'}}[\tau(xY_{i'})\tau(yY_{i'}^*)]\bigr|\\
&\overset{\text{(ii)}}{\leq}
\alpha\prod_{j=0}^{2m}\|a_j\|+\beta\mathbb E[\|x\|\|y\|]
\leq(\alpha+\beta)\prod_{j=0}^{2m}\|a_j\|.
\end{align*}
There is no term for $\pi$ in the expansion of $\sigma(a_0sa_1\cdots sa_{2m})$.

\medskip
Since $|\mathcal P_2(2m)|=(2m-1)!!$ and $\alpha+\beta\leq m\alpha+\beta$,
summing over $\pi$ in Equation~\eqref{eq:wick-expansion} gives
Equation~\eqref{eq:wick-moment}.
\end{proof}

The estimate for a product of two traces also gives a bound on the variance.
\begin{lemma}\label{lem:odd-variance}
Let $N,k\geq1$ and $a_0,\ldots,a_k\in A$. If $k$ is odd, then
$\mathbb E\tau(a_0Z_Na_1\cdots Z_Na_k)=\sigma(a_0sa_1\cdots sa_k)=0$. If
$\beta\geq0$ and $|\mathbb E_U[\tau(aU)\tau(bU^*)]|\leq\beta\|a\|\|b\|$ for
all $a,b\in A$, then
\begin{equation}\label{eq:wick-variance}
\mathbb E\bigl|\tau(a_0Z_Na_1\cdots Z_Na_k)
-\mathbb E\tau(a_0Z_Na_1\cdots Z_Na_k)\bigr|^2
\leq(2k-1)!!\,\beta\prod_{j=0}^k\|a_j\|^2.
\end{equation}
\end{lemma}
\begin{proof}
Let $k$ be odd. Then $\mathbb E\tau(a_0Z_Na_1\cdots Z_Na_k)=0$ by
Equation~\eqref{eq:wick-tensor}. Since $\mathcal P_2(k)=\varnothing$, the sum
in~\cite[Example~14.6\textup{(2)}, Equation~(14.5)]{NS06} is empty.
Thus $\sigma(a_0sa_1\cdots sa_k)=\sigma(sa_1\cdots sa_ka_0)=0$.

For the variance estimate let $k\geq1$ and
$W=\tau(a_0Z_Na_1\cdots Z_Na_k)$. Then
$\overline W=\tau(a_k^*Z_N\cdots Z_Na_0^*)$ and
$\mathbb E|W-\mathbb EW|^2
=\mathbb E(W\overline W)-\mathbb EW\,\mathbb E\overline W$.
Applying the linear map
\[
b_1\otimes\cdots\otimes b_{2k}\mapsto
\tau(a_0b_1a_1\cdots b_ka_k)\,\tau(a_k^*b_{k+1}a_{k-1}^*\cdots b_{2k}a_0^*)
\]
to Equation~\eqref{eq:wick-tensor} with $n=2k$, we write $\mathbb E(W\overline W)$
as a sum over $\pi\in\mathcal P_2(2k)$.
Suppose that no pair joins the first $k$ positions to the last $k$.
Then $\pi=\pi_1\cup\pi_2$, where $\pi_1$ and $\pi_2$ are pair partitions
of $\{1,\ldots,k\}$ and $\{k+1,\ldots,2k\}$, respectively.
The two traces depend on disjoint families of independent copies of $U$.
Thus the contribution of these pairings is
\begin{align*}
&\sum_{\pi_1,\pi_2}\mathbb E\bigl[
\tau(a_0Y_1a_1\cdots Y_ka_k)\,
\tau(a_k^*Y_{k+1}a_{k-1}^*\cdots Y_{2k}a_0^*)\bigr]\\
&=\Bigl(\sum_{\pi_1}\mathbb E\tau(a_0Y_1a_1\cdots Y_ka_k)\Bigr)
\Bigl(\sum_{\pi_2}\mathbb E\tau(a_k^*Y_{k+1}a_{k-1}^*\cdots Y_{2k}a_0^*)\Bigr)
\overset{\text{Equation~\eqref{eq:wick-tensor}}}{=}
\mathbb EW\,\mathbb E\overline W.
\end{align*}
This cancels the second term in the expression for
$\mathbb E|W-\mathbb EW|^2$. If $k$ is odd, both sums are empty and $\mathbb EW=0$. For every other pairing, choose a pair
$\{i,j\}$ with $i\leq k<j$ and fix the copies of $U$ for all other pairs.
The two traces are $\tau(aY_i)$ and $\tau(bY_i^*)$,
where $a,b$ do not depend on $Y_i$. Each $a_l$ occurs once in $a$
and each $a_l^*$ once in $b$. Thus
\begin{align*}
\bigl|\mathbb E[\tau(aY_i)\tau(bY_i^*)]\bigr|
&\leq\mathbb E\bigl|\mathbb E_{Y_i}[\tau(aY_i)\tau(bY_i^*)]\bigr|
\leq\beta\mathbb E[\|a\|\|b\|]\leq\beta\prod_{l=0}^k\|a_l\|^2.
\end{align*} Since
$|\mathcal P_2(2k)|=(2k-1)!!$, this proves Equation~\eqref{eq:wick-variance}.
\end{proof}

We now use the spectral gap for commutators to choose $\mu$ so that
the hypotheses of Lemma~\ref{lem:two-estimates} hold for some
$0<\alpha,\beta<1$.
Identify $A$ with its faithful GNS representation for $\tau$ and
let $M=A''$. We denote the faithful normal extension of $\tau$ to $M$
by $\tau$. On $L^2(M)$ and on the coarse $M$-bimodule
$L^2(M)\otimes L^2(M)$, let $L_a$ and $R_b$ denote left multiplication
by $a$ and right multiplication by $b$, respectively. On the latter,
\[
L_aR_b(\xi\otimes\zeta)=(a\xi)\otimes(\zeta b)
~(a,b\in M,~\xi,\zeta\in L^2(M)).
\]
The representation of $A\otimes_{\min}A^{\mathrm{op}}$ given by
$a\otimes b^{\mathrm{op}}\mapsto L_aR_b$ on the coarse bimodule is
faithful, since the representations of both tensor factors are faithful.
By Equation~\eqref{eq:unitary-averages}, $\Phi$ extends to $L^2(M)$ and,
for $\xi\in L^2(M)$ and $\zeta\in L^2(M)\otimes L^2(M)$, we have
\[
\Phi\xi=\sum_{j\in J}p_jv_j\xi v_j^*~\text{and}~
R\zeta=\sum_{j\in J}p_jv_j\zeta v_j^*.
\]
For the next proposition, let $x_1,\ldots,x_r\in A$ be self-adjoint
contractions and take
$
J=\{0,1,\ldots,r,1^*,\ldots,r^*\},~v_0=1,~p_0=\tfrac12$, 
$u_j=e^{ix_j}$, $v_j=u_j$, $v_{j^*}=u_j^*$, and 
$p_j=p_{j^*}=\tfrac1{4r}$ for each $1\leq j\leq r$.
\begin{proposition}\label{prop:unitary-gap}
Suppose that $A$ is infinite dimensional and that
\[
\|a-\tau(a)1\|_2^2\leq K\sum_{j=1}^r\|ax_j-x_ja\|_2^2
~(a\in A)
\]
for some $K>0$.
Then there exist $0<\alpha,\beta<1$ such that
\[
\|\Phi(a)-\tau(a)1\|_2\leq\alpha\|a-\tau(a)1\|_2~(a\in A)
~\text{and}~
\|R\|_{A\otimes_{\min}A^{\mathrm{op}}}\leq\beta.
\]
\end{proposition}
\begin{proof}
Since $A$ is dense in $L^2(M)$ and $\|L_{x_j}\|,\|R_{x_j}\|\leq1$,
the hypothesis gives us
\begin{equation}\label{eq:gap-L2}
\|\xi-\langle\xi,1\rangle1\|^2\leq K\sum_{j=1}^r\|\xi x_j-x_j\xi\|^2
~(\xi\in L^2(M)).
\end{equation}
If $a\in M$ is central, then Equation~\eqref{eq:gap-L2} with $\xi=a$ gives
$a=\tau(a)1$. Thus $M$ is a factor. It is infinite dimensional since
$A\subseteq M$ is. Hence $M$ is a $\mathrm{II}_1$ factor.

Let $K_1=\max\{K,1\}$. By Equation~\eqref{eq:gap-L2},
$\|\xi\|\leq\sqrt{K_1}\sum_{j=1}^r\|x_j\xi-\xi x_j\|$ for $\xi\perp1$.
Thus $\{x_1,\ldots,x_r\}$ is a non-Gamma set for $M$
in the sense of~\cite[Definition~2.8]{DabrowskiIoana}.
Since $x_j=x_j^*$ for every $j$,
\cite[Definition~2.4 and Lemma~2.10]{DabrowskiIoana}
gives $c>0$ such that, for $\zeta\in L^2(M)\otimes L^2(M)$,
\[
 \|\zeta\|\leq c\sum_{j=1}^r\|x_j\zeta-\zeta x_j\|
 \leq c\sqrt r\Bigl(\sum_{j=1}^r\|x_j\zeta-\zeta x_j\|^2\Bigr)^{1/2}.
\]
Taking $K_2=\max\{rc^2,1\}$, we obtain
\begin{align}
\|\xi\|^2&\leq K_1\sum_{j=1}^r\|x_j\xi-\xi x_j\|^2
&&(\xi\in L^2(M)\ominus\mathbb C1),\label{eq:gap1}\\
\|\zeta\|^2&\leq K_2\sum_{j=1}^r\|x_j\zeta-\zeta x_j\|^2
&&(\zeta\in L^2(M)\otimes L^2(M)).\label{eq:gap2}
\end{align}
On $L^2(M)$ and on $L^2(M)\otimes L^2(M)$, $L_{x_j}$ and $R_{x_j}$
are commuting self-adjoint contractions. In particular,
$L_{x_j}-R_{x_j}$ has spectrum
in $[-2,2]$ and $e^{i(L_{x_j}-R_{x_j})}=L_{u_j}R_{u_j^*}$.
Since
$|e^{it}-1|^2\geq(\sin1)^2t^2$ for $|t|\leq2$, on either space we have
\[
\begin{aligned}
\|u_j\xi-\xi u_j\|^2
&=\|u_j\xi u_j^*-\xi\|^2
=\|(e^{i(L_{x_j}-R_{x_j})}-1)\xi\|^2\\
&\geq (\sin1)^2\|(L_{x_j}-R_{x_j})\xi\|^2
=(\sin1)^2\|x_j\xi-\xi x_j\|^2.
\end{aligned}
\]
For $\xi\in L^2(M)\ominus\mathbb C1$, by our choice of $J$, we see that
\[
\begin{aligned}
0\leq\langle\Phi\xi,\xi\rangle
&=\frac1{4r}\sum_{j=1}^r\|u_j\xi+\xi u_j\|^2
=\|\xi\|^2-\frac1{4r}\sum_{j=1}^r\|u_j\xi-\xi u_j\|^2\\
&\leq\|\xi\|^2-\frac{(\sin1)^2}{4r}
\sum_{j=1}^r\|x_j\xi-\xi x_j\|^2
\overset{\text{Equation~\eqref{eq:gap1}}}{\leq}
\Bigl(1-\frac{(\sin1)^2}{4rK_1}\Bigr)\|\xi\|^2.
\end{aligned}
\]
Similarly, for $\zeta\in L^2(M)\otimes L^2(M)$,
\[
\begin{aligned}
0\leq\langle R\zeta,\zeta\rangle
&=\frac1{4r}\sum_{j=1}^r\|u_j\zeta+\zeta u_j\|^2
=\|\zeta\|^2-\frac1{4r}\sum_{j=1}^r\|u_j\zeta-\zeta u_j\|^2\\
&\leq\|\zeta\|^2-\frac{(\sin1)^2}{4r}
\sum_{j=1}^r\|x_j\zeta-\zeta x_j\|^2
\overset{\text{Equation~\eqref{eq:gap2}}}{\leq}
\Bigl(1-\frac{(\sin1)^2}{4rK_2}\Bigr)\|\zeta\|^2.
\end{aligned}
\]
Since $\mu$ is symmetric, $\Phi$ and $R$ are self-adjoint. Also,
$\langle\Phi\xi,1\rangle=\langle\xi,\Phi1\rangle=\langle\xi,1\rangle$,
so $\Phi$ leaves $L^2(M)\ominus\mathbb C1$ invariant. Hence, by positivity,
\[
\begin{aligned}
\bigl\|\Phi|_{L^2(M)\ominus\mathbb C1}\bigr\|
&\leq 1-\frac{(\sin1)^2}{4rK_1}=:\alpha<1,\\
\|R\|&\leq 1-\frac{(\sin1)^2}{4rK_2}=:\beta<1.
\end{aligned}
\]
Since $\Phi(a)-\tau(a)1=\Phi(a-\tau(a)1)$ for $a\in A$, the two
inequalities follow.
\end{proof}

\section{Proof of Theorem~\ref{thm:main}}\label{sec:proof-main}
Throughout this section, $A$, $\tau$, $x_1,\ldots,x_r$, $K$, $C$ and
$s_0$ are as in Theorem~\ref{thm:main}, $s$ and $\sigma$ are as in
Subsection~\ref{sec:selfless-prelim}, and we let $x=(x_1,\ldots,x_r)$. We
find self-adjoint $z_n\in A$ such that, for every noncommutative
polynomial $Q$ in $r+1$ variables,
\begin{equation}\label{eq:goal}
\|Q(x,z_n)\|\to\|Q(x,s)\|,~\tau(Q(x,z_n))\to\sigma(Q(x,s)).
\end{equation}
By the proof of Lemma~\ref{lem:probability-selflessness},
it suffices to construct self-adjoint $A$-valued random variables
$P_N$ for which both limits in Equation~\eqref{eq:goal} hold
in probability with $P_N$ in place of $z_n$.
In the proof of Theorem~\ref{thm:main}, we approximate $Z_N$ by a
polynomial $P_N$ in the generators and use rapid decay to estimate
the norms of polynomials in $P_N$ and the generators. We take
$
J=\{0,1,\ldots,r,1^*,\ldots,r^*\},~v_0=1,~p_0=\tfrac12$, 
$u_j=e^{ix_j}$, $v_j=u_j$, $v_{j^*}=u_j^*$, and 
$p_j=p_{j^*}=\tfrac1{4r}$ for each $1\leq j\leq r$.
\begin{proof}[Proof of Theorem~\ref{thm:main}]
We first verify the hypotheses of Lemma~\ref{lem:two-estimates} with $\alpha,\beta<1$.
Replacing each $x_j$ by $cx_j$ for a constant $c>0$ replaces $K$ by
$K/c^2$ and changes neither $A$ nor $V_n$. Hence we may assume that
$\|x_j\|\leq1$ for all $j$. With the choice of $J$ above, assumption~\textup{(i)} and
Proposition~\ref{prop:unitary-gap} give the hypotheses of
Lemma~\ref{lem:two-estimates}\textup{(i)} and~\textup{(ii)}
for some $0<\alpha,\beta<1$.

Let $Z_N$ be as in Equation~\eqref{eq:ZN}. To apply the assumption \textup{(ii)} from Theorem~\ref{thm:main}, we
approximate $Z_N$ by an element of $V_{N^3}$. Let $t_{0,N}=1$, and for
$1\leq j\leq r$ let $t_{j,N}=\sum_{h=0}^{N^2}(ix_j)^h/h!$ and
$t_{j^*,N}=t_{j,N}^*$.
For $\eta=(j_1,\ldots,j_N)\in J^N$, let
$T_\eta=t_{j_1,N}\cdots t_{j_N,N}$, and let
\[
P_N=\frac1{\sqrt2}\sum_{\eta\in J^N}\sqrt{p_\eta}
\bigl(\gamma_\eta T_\eta+\overline{\gamma_\eta}T_\eta^*\bigr).
\]
Then $P_N=P_N^*\in V_{N^3}$ for every realization.
Since $\|x_j\|\leq1$,
\[
\|t_{j,N}-u_j\|\leq\sum_{h>N^2}\frac1{h!}
=\sum_{k\geq0}\frac1{(N^2+1+k)!}
\leq\frac1{(N^2+1)!}\sum_{k\geq0}\frac1{k!}
=\frac e{(N^2+1)!}.
\]
Also, $\|t_{j,N}\|\leq\sum_{h=0}^{N^2}1/h!\leq e$.
Since $t_{j^*,N}=t_{j,N}^*$ and $t_{0,N}=1$, we obtain
$\|t_{j,N}-v_j\|\leq e/(N^2+1)!$ and $\|t_{j,N}\|\leq e$
for every $j\in J$. For $\eta=(j_1,\ldots,j_N)\in J^N$, we have
\[
T_\eta-U_\eta=\sum_{k=1}^N
v_{j_1}\cdots v_{j_{k-1}}(t_{j_k,N}-v_{j_k})t_{j_{k+1},N}\cdots t_{j_N,N}.
\]
Since each $v_j$ is unitary,
\[
\|T_\eta-U_\eta\|
\leq\sum_{k=1}^N\|t_{j_k,N}-v_{j_k}\|e^{N-k}
\leq\frac1{(N^2+1)!}\sum_{k=1}^Ne^{N-k+1}
\leq\frac{Ne^N}{(N^2+1)!}.
\]

Let $G_N=\{\omega:\max_{\eta\in J^N}|\gamma_\eta(\omega)|\leq e^N\}$.
Since $\mathbb P(|\gamma_\eta|>t)=2\int_t^\infty u e^{-u^2}\,du=e^{-t^2}$
for $t\geq0$, we have
\[
\mathbb P(G_N^c)
\leq\sum_{\eta\in J^N}\mathbb P(|\gamma_\eta|>e^N)
=|J|^N\exp(-e^{2N})\longrightarrow0.
\]
By Cauchy--Schwarz,
$\sum_{\eta\in J^N}\sqrt{p_\eta}
\leq|J|^{N/2}(\sum_{\eta\in J^N}p_\eta)^{1/2}=|J|^{N/2}$.
Let $\omega\in G_N$. Then
\begin{align*}
\|Z_N(\omega)\|&\leq\sqrt2\sum_{\eta\in J^N}
\sqrt{p_\eta}\,|\gamma_\eta(\omega)|
\leq\sqrt2\,e^N|J|^{N/2}, \text{ and }\\
\|P_N(\omega)-Z_N(\omega)\|
&\leq\sqrt2\sum_{\eta\in J^N}\sqrt{p_\eta}\,
|\gamma_\eta(\omega)|\,\|T_\eta-U_\eta\|\leq\sqrt2\,e^N|J|^{N/2}\frac{Ne^N}{(N^2+1)!}.
\end{align*}
By Lemma~\ref{lem:logarithmic-N}\textup{(i)},
$\|P_N(\omega)-Z_N(\omega)\|\leq e^{-N^2\log N}$
for all sufficiently large $N$.
Moreover,
\[
\|P_N(\omega)\|
\leq\|Z_N(\omega)\|+\|P_N(\omega)-Z_N(\omega)\|
\leq\sqrt2\,e^N|J|^{N/2}+e^{-N^2\log N}
\leq e^{(3+\log|J|)N}.
\]
Thus, on $G_N$, for all sufficiently large $N$,
\begin{equation}\label{eq:taylor-control}
\|P_N-Z_N\|\leq e^{-N^2\log N},~\text{ and }
\max\{1,\|Z_N\|,\|P_N\|\}\leq e^{(3+\log|J|)N}.
\end{equation}
Let $Q=\sum_{|w|\leq d}c_w w$ be a noncommutative polynomial in $r+1$
variables, where $d\geq1$ is an integer and $|w|$ denotes the length of $w$.
Let $L\geq1$ be such that $\sum_{|w|\leq d}|c_w|\leq L$.
We claim that, for every $\varepsilon>0$,
\[
\mathbb P\bigl(\|Q(x,P_N)\|>\|Q(x,s)\|+2\varepsilon\bigr)
\longrightarrow0.
\]
To this end, we first estimate the expected higher moments of $Q(x,Z_N)$.
Since $Q^*=\sum_{|u|\leq d}\overline{c_u}u^*$, we have
\[
Q^*Q=\sum_{|u|,|v|\leq d}\overline{c_u}c_v\,u^*v,~
\sum_{|u|,|v|\leq d}|\overline{c_u}c_v|
=\Bigl(\sum_{|w|\leq d}|c_w|\Bigr)^2\leq L^2.
\]
Let $m\geq1$ be an integer. Since $|u^*v|=|u|+|v|\leq2d$, we may write
$(Q^*Q)^{2m}=\sum_{|w|\leq4md}b_w w$, where
\[
\sum_{|w|\leq4md}|b_w|
\leq\Bigl(\sum_{|u|,|v|\leq d}|\overline{c_u}c_v|\Bigr)^{2m}
\leq(L^2)^{2m}=L^{4m}.
\]
For $y=y^*$ and every integer $p\geq1$, $(Q^*Q)^p(x,y)=|Q(x,y)|^{2p}$. By
Lemma~\ref{lem:two-estimates} and $\|a\|_2\leq\|a\|$, the assumptions of
Lemma~\ref{lem:gaussian-wick} hold with $\alpha^N$ and $\beta^N$ in place
of $\alpha$ and $\beta$.
Let $w=a_0ya_1\cdots ya_k$ be one of these words, where
$a_0,\ldots,a_k$ are possibly empty words in $x_1,\ldots,x_r$.
Since $\|x_j\|\leq1$ for every $j$, we have $\prod_{j=0}^k\|a_j\|\leq1$.
If $k\geq2$ is even, then
\[
\begin{aligned}
\bigl|\mathbb E\tau(w(x,Z_N))-\sigma(w(x,s))\bigr|
&\mathrel{\overset{\mathclap{\text{Lemma~\ref{lem:gaussian-wick}}}}{\leq\vphantom{\Big|}}}
(k-1)!!\,\bigl(\tfrac k2\alpha^N+\beta^N\bigr)
\mathrel{\overset{\mathclap{k\leq4md}}{\leq\vphantom{\Big|}}}(4md)^{2md}(2md\,\alpha^N+\beta^N),
\end{aligned}
\]
since $(k-1)!!$ is a product of $k/2\leq2md$ factors, each at most $4md$. If $k=0$, then
$\mathbb E\tau(w(x,Z_N))=\tau(w(x))=\sigma(w(x,s))$. If $k$ is odd, both
moments vanish by Lemma~\ref{lem:odd-variance}.
Thus
\begin{equation}\label{eq:high-moment-error}
\begin{aligned}
\bigl|\mathbb E\tau(|Q(x,Z_N)|^{4m})-\sigma(|Q(x,s)|^{4m})\bigr|
&=\Bigl|\sum_{|w|\leq4md} b_w\bigl(\mathbb E\tau(w(x,Z_N))-\sigma(w(x,s))\bigr)\Bigr|\\
&\leq\sum_{|w|\leq4md}|b_w|\,\bigl|\mathbb E\tau(w(x,Z_N))-\sigma(w(x,s))\bigr|\\
&\leq L^{4m}(4md)^{2md}(2md\,\alpha^N+\beta^N).
\end{aligned}
\end{equation}
From now on, let $m=\lfloor\sqrt N\rfloor$.
Since $\sigma(|Q(x,s)|^{4m})\leq\|Q(x,s)\|^{4m}$,
Equation~\eqref{eq:high-moment-error} and
Lemma~\ref{lem:logarithmic-N}\textup{(ii)} give, for all sufficiently large $N$,
\begin{equation}\label{eq:expected-high-moment}
\mathbb E\tau(|Q(x,Z_N)|^{4m})
\leq\|Q(x,s)\|^{4m}+\max\{\alpha,\beta\}^{N/2}.
\end{equation}
Let $w=a_0ya_1\cdots ya_k$ be a word in $x_1,\ldots,x_r,y$ with $k$
occurrences of $y$, where $a_0,\ldots,a_k$ are words in
$x_1,\ldots,x_r$. Then
\[
w(x,P_N)-w(x,Z_N)
=\sum_{i=1}^k a_0\Bigl(\prod_{j=1}^{i-1}P_Na_j\Bigr)
(P_N-Z_N)a_i\Bigl(\prod_{j=i+1}^k Z_Na_j\Bigr),
\]
where the products are ordered by increasing $j$ and an empty product
is $1$. Since $\|x_j\|\leq1$, we have
$\|a_j\|\leq1$, and so

\begin{equation}\label{eq:word-replacement}
\|w(x,P_N)-w(x,Z_N)\|\leq k\|P_N-Z_N\|\max\{1,\|Z_N\|,\|P_N\|\}^k.
\end{equation}
On $G_N$,
Equation~\eqref{eq:taylor-control} gives, for
all sufficiently large $N$,
\begin{equation}\label{eq:replacement}
\begin{aligned}[b]
&\bigl|\tau(|Q(x,P_N)|^{4m})-\tau(|Q(x,Z_N)|^{4m})\bigr|=\Bigl|\sum_{|w|\leq4md}b_w\,\tau\bigl(w(x,P_N)-w(x,Z_N)\bigr)\Bigr|\\
&\leq\sum_{|w|\leq4md}|b_w|\,\|w(x,P_N)-w(x,Z_N)\|\\
&\mathrel{\overset{\mathclap{\text{Equation~\eqref{eq:word-replacement}}}}{\leq\vphantom{\Big|}}}
4md\,L^{4m}\|P_N-Z_N\|\max\{1,\|Z_N\|,\|P_N\|\}^{4md}\\
&\leq4md\,L^{4m}e^{-N^2\log N}e^{4md(3+\log|J|)N}
\leq e^{-\frac12N^2\log N}.
\end{aligned}
\end{equation}
Here we have used Lemma~\ref{lem:logarithmic-N}\textup{(iii)}
in the last inequality.
Since $V_pV_q\subseteq V_{p+q}$, $V_p^*=V_p$,
$x_j\in V_1$ and $P_N\in V_{N^3}$, we have $Q(x,P_N)\in V_{dN^3}$,
$Q(x,P_N)^*Q(x,P_N)\in V_{2dN^3}$ and
$|Q(x,P_N)|^{2m}=(Q^*Q)^m(x,P_N)\in V_{2mdN^3}$.
Applying Theorem~\ref{thm:main}\textup{(ii)} to $|Q(x,P_N)|^{2m}$, we obtain
\begin{equation}\label{eq:rd-high-moment}
\|Q(x,P_N)\|^{2m}=\bigl\||Q(x,P_N)|^{2m}\bigr\|
\leq C(1+2mdN^3)^{s_0}\,\tau(|Q(x,P_N)|^{4m})^{1/2}.
\end{equation}

Let $\varepsilon>0$. By Lemma~\ref{lem:logarithmic-N},
$[C(1+2mdN^3)^{s_0}]^{1/(2m)}\to1$.
Consequently, we have
\begin{equation}\label{eq:norm-probability}
\begin{aligned}
&\mathbb P\bigl(\|Q(x,P_N)\|>\|Q(x,s)\|+2\varepsilon\bigr)\\
&\leq\mathbb P(G_N^c)
+\mathbb P\bigl(G_N\cap\{\|Q(x,P_N)\|>\|Q(x,s)\|+2\varepsilon\}\bigr)\\
&=\mathbb P(G_N^c)
+\mathbb P\bigl(\mathbf1_{G_N}\|Q(x,P_N)\|^{4m}>
(\|Q(x,s)\|+2\varepsilon)^{4m}\bigr)\\
&\overset{\text{Markov}}{\leq}\mathbb P(G_N^c)
+\frac{\mathbb E[\mathbf1_{G_N}\|Q(x,P_N)\|^{4m}]}
{(\|Q(x,s)\|+2\varepsilon)^{4m}}.
\end{aligned}
\end{equation}
Moreover, for all sufficiently large $N$,
\[
\begin{aligned}
&\mathbb E[\mathbf1_{G_N}\|Q(x,P_N)\|^{4m}]\\
&\mathrel{\overset{\mathclap{\text{Equation~\eqref{eq:rd-high-moment}}}}{\leq\vphantom{\Big|}}}
 C^2(1+2mdN^3)^{2s_0}
 \mathbb E[\mathbf1_{G_N}\tau(|Q(x,P_N)|^{4m})]\\
&\mathrel{\overset{\mathclap{\text{Equation~\eqref{eq:replacement}}}}{\leq\vphantom{\Big|}}}
 C^2(1+2mdN^3)^{2s_0}
 \bigl(\mathbb E\tau(|Q(x,Z_N)|^{4m})+e^{-\frac12N^2\log N}\bigr)\\
&\mathrel{\overset{\mathclap{\text{Equation~\eqref{eq:expected-high-moment}}}}{\leq\vphantom{\Big|}}}
 C^2(1+2mdN^3)^{2s_0}
 \bigl(\|Q(x,s)\|^{4m}+\max\{\alpha,\beta\}^{N/2}
 +e^{-\frac12N^2\log N}\bigr).
\end{aligned}
\]
Since $m=\lfloor\sqrt N\rfloor$, the $4m$-th root of the resulting
upper bound for the fraction in Equation~\eqref{eq:norm-probability}
converges to $\|Q(x,s)\|/(\|Q(x,s)\|+2\varepsilon)<1$.
Therefore, for all sufficiently large $N$,
\[
\left(
\frac{\mathbb E[\mathbf1_{G_N}\|Q(x,P_N)\|^{4m}]}
{(\|Q(x,s)\|+2\varepsilon)^{4m}}
\right)^{1/(4m)}
\leq
\frac{\|Q(x,s)\|+\varepsilon}{\|Q(x,s)\|+2\varepsilon}<1.
\]
Thus, by Equation~\eqref{eq:norm-probability},
\[
\begin{aligned}
&\mathbb P\bigl(\|Q(x,P_N)\|>\|Q(x,s)\|+2\varepsilon\bigr)\leq\mathbb P(G_N^c)
+\left(\frac{\|Q(x,s)\|+\varepsilon}
{\|Q(x,s)\|+2\varepsilon}\right)^{4m}
\longrightarrow0,
\end{aligned}
\]
since $\mathbb P(G_N^c)\to0$ and $m\to\infty$.
This proves the claim.

Let $w$ be a word in $x_1,\ldots,x_r,y$ with $k\geq1$ occurrences of
$y$.
We next claim that $\tau(w(x,P_N))\to\sigma(w(x,s))$ in probability.
By Lemmas~\ref{lem:gaussian-wick}
and~\ref{lem:odd-variance}, $\mathbb E\tau(w(x,Z_N))\to\sigma(w(x,s))$.
Moreover, by Equation~\eqref{eq:wick-variance},
\[
\mathbb E\bigl|\tau(w(x,Z_N))-\mathbb E\tau(w(x,Z_N))\bigr|^2
\leq(2k-1)!!\,\beta^N\longrightarrow0.
\] On $G_N$,
Equations~\eqref{eq:taylor-control} and~\eqref{eq:word-replacement} give
\[
|\tau(w(x,P_N))-\tau(w(x,Z_N))|
\leq ke^{-N^2\log N}e^{k(3+\log|J|)N}\longrightarrow0.
\]
Let $\varepsilon>0$. On $G_N$, for all sufficiently large $N$,
\[
\begin{aligned}
|\tau(w(x,P_N))-\sigma(w(x,s))|
&\leq|\tau(w(x,P_N))-\tau(w(x,Z_N))|\\
&\phantom{\leq}{}+|\tau(w(x,Z_N))-\mathbb E\tau(w(x,Z_N))|\\
&\phantom{\leq}{}+|\mathbb E\tau(w(x,Z_N))-\sigma(w(x,s))|\\
&\leq\tfrac{\varepsilon}{2}+|\tau(w(x,Z_N))-\mathbb E\tau(w(x,Z_N))|.
\end{aligned}
\]
Thus
\[
\begin{aligned}
\mathbb P\bigl(|\tau(w(x,P_N))-\sigma(w(x,s))|>\varepsilon\bigr)
&\leq\mathbb P(G_N^c)
+\mathbb P\bigl(|\tau(w(x,Z_N))-\mathbb E\tau(w(x,Z_N))|>\varepsilon/2\bigr)\\
&\leq \mathbb P(G_N^c)+\frac4{\varepsilon^2}(2k-1)!!\,\beta^N\longrightarrow0.
\end{aligned}
\]
Hence
\begin{equation}\label{eq:moment-probability}
\tau(w(x,P_N))\to\sigma(w(x,s))\quad\text{in probability}.
\end{equation}
This also holds if $w$ contains no $y$, since then both sides are
equal to $\tau(w(x))$.
\par We now show that $\|Q(x,P_N)\|\to\|Q(x,s)\|$ in probability.

Let $0<t<\|Q(x,s)\|$ and let $\nu$ be the spectral measure of $|Q(x,s)|$
with respect to $\sigma$. Since $\sigma$ is faithful,
$\operatorname{supp}(\nu)=\operatorname{spec}(|Q(x,s)|)$.
Hence $\nu((t,\|Q(x,s)\|])>0$. For every integer $p\geq1$,
\[
t\,\nu((t,\|Q(x,s)\|])^{1/(2p)}
\leq\left(\int u^{2p}\,d\nu(u)\right)^{1/(2p)}
=\sigma(|Q(x,s)|^{2p})^{1/(2p)}
\leq\|Q(x,s)\|.
\]
Letting $p\to\infty$ and then $t\uparrow\|Q(x,s)\|$, we obtain
$\lim_{p\to\infty}\sigma(|Q(x,s)|^{2p})^{1/(2p)}=\|Q(x,s)\|$.
Thus, for fixed $0<t<\|Q(x,s)\|$, choose $p\geq1$ such that
$t^{2p}<\sigma(|Q(x,s)|^{2p})$.
Applying~Equation~\eqref{eq:moment-probability} to the finitely many words
of $(Q^*Q)^p$, we obtain
\[
\mathbb P\bigl(\|Q(x,P_N)\|\leq t\bigr)
\leq\mathbb P\bigl(\tau(|Q(x,P_N)|^{2p})\leq t^{2p}\bigr)
\longrightarrow0.
\]
Together with~Equation~\eqref{eq:norm-probability}, this proves the claim.
If $Q(x,s)=0$, Equation~\eqref{eq:norm-probability} alone suffices.

Thus we have shown that, for every word $w$, every polynomial $Q$
and every $\varepsilon>0$,
\begin{equation}\label{eq:trace-norm-limits}
\begin{aligned}
\mathbb P\bigl(|\tau(w(x,P_N))-\sigma(w(x,s))|\geq\varepsilon\bigr)
&\longrightarrow0,\\
\mathbb P\bigl(\bigl|\|Q(x,P_N)\|-\|Q(x,s)\|\bigr|\geq\varepsilon\bigr)
&\longrightarrow0
\end{aligned}
\end{equation}
as $N\to\infty$. 
The conclusion now follows from
Lemma~\ref{lem:probability-selflessness}.
\end{proof}
\section{Proofs of Theorems~\ref{thm:group-collision}
and~\ref{thm:group-estimates}}\label{sec:quantitative-groups}
We prove Theorem~\ref{thm:group-estimates}
and the implication
\textup{(i)}$\Rightarrow$\textup{(iii)} in
Theorem~\ref{thm:group-collision}.
The implications
\textup{(iii)}$\Rightarrow$\textup{(ii)} and
\textup{(ii)}$\Rightarrow$\textup{(i)}
in Theorem~\ref{thm:group-collision} follow
from~\cite[Theorem~3.1]{Robert25}
and~\cite[Theorem~1.3]{BKKO17}, respectively.

We begin by proving that rapid decay and a collision
estimate give selflessness.

\begin{theorem}\label{thm:collision-criterion}
Let $\Gamma$ be a nontrivial finitely generated group with word length
$|\cdot|$ and fix $\gamma>0$. Assume that the following hold.
\begin{enumerate}
\item $\Gamma$ has rapid decay with respect to $|\cdot|$.
\item For every sufficiently large $r\in\mathbb N$ there is $\nu_r\in\Prob^{\mathrm{sym}}(\Gamma)$
with $\operatorname{supp}(\nu_r)\subseteq B_r$ and
\[
\sum_{h,k\in\Gamma}\nu_r(h)\nu_r(k)\mathbf1_{C_\Gamma(g)}(h^{-1}k)
\leq\exp\bigl(-(\log r)^{1+\gamma}\bigr)
~(g\in B_{r^{1+\gamma}}\setminus\{e\}).
\]
\end{enumerate}
Then $(C_r^*(\Gamma),\tau_\Gamma)$ is selfless.
\end{theorem}
Since $hgh^{-1}=kgk^{-1}$ if and only if $h^{-1}k\in C_\Gamma(g)$, the
left-hand side of the inequality in~\textup{(ii)} is the probability that
$hgh^{-1}=kgk^{-1}$ when $h$ and $k$ are chosen independently
according to $\nu_r$. We call this inequality a \emph{collision
estimate}.
\begin{proof}[Proof of Theorem~\ref{thm:collision-criterion}]
Let $\nu_r$ be as in~\textup{(ii)}. Throughout the proof, $r$
is large enough for $\nu_r$ to be defined. By~\textup{(i)} and
Definition~\ref{def:rd}, there are $C\geq1$ and $s_0\geq0$ such that
$\|\lambda(f)\|\leq C(1+n)^{s_0}\|f\|_2$ for all $n\geq0$ and all $f$ with
$\operatorname{supp}(f)\subseteq B_n$. For $n\geq0$, let
$V_n=\operatorname{span}\{\lambda_g:g\in B_n\}$. Every $a\in V_n$ is
$\lambda(f)$ for such an $f$, and $\|\lambda(f)\|_2=\|f\|_2$, so
$\|a\|\leq C(1+n)^{s_0}\|a\|_2$ for $a\in V_n$.

We first derive from the collision estimate in \textup{(ii)}
the two estimates needed to apply
Lemma~\ref{lem:gaussian-wick}.
Let $g\in B_{r^{1+\gamma}}\setminus\{e\}$. For $u,v\in\Gamma$, we have
$\tau_\Gamma(\lambda_v^*\lambda_u)=\delta_{u,v}$. Therefore,
\begin{equation}\label{eq:collision-two-norm}
\Bigl\|\sum_{h\in\Gamma}\nu_r(h)\lambda_{hgh^{-1}}\Bigr\|_2^2
=\sum_{h,k\in\Gamma}\nu_r(h)\nu_r(k)\mathbf1_{C_\Gamma(g)}(h^{-1}k)
\mathrel{\overset{\text{(ii)}}{\leq}} e^{-(\log r)^{1+\gamma}}.
\end{equation}
Fix $g\in\Gamma$ with $|g|=1$. Restricting the sum in
Equation~\eqref{eq:collision-two-norm} to $k=h$ and using
$\mathbf1_{C_\Gamma(g)}(e)=1$, we obtain, for every $h\in\Gamma$,
\begin{equation}\label{eq:collision-norm}
\nu_r(h)^2\leq\sum_{u\in\Gamma}\nu_r(u)^2
\leq e^{-(\log r)^{1+\gamma}}.
\end{equation}

Apply the construction of Section~\ref{sec:moments} with
$(A,\tau)=(C_r^*(\Gamma),\tau_\Gamma)$, $N=1$ and
$\mu=\sum_{h\in B_r}\nu_r(h)\delta_{\lambda_h}$.
Since $\nu_r(h^{-1})=\nu_r(h)$ and $\lambda_h^*=\lambda_{h^{-1}}$,
we have $\mu\in\Prob^{\mathrm{sym}}(\mathcal U(C_r^*(\Gamma)))$.
Thus $U=\lambda_h$, where $h$ has law $\nu_r$.

Let $a,b\in C_r^*(\Gamma)$. Note that
\[
\sum_{h\in\Gamma}|\tau_\Gamma(a\lambda_h)|^2=\|a\|_2^2
~\text{and}~
\sum_{h\in\Gamma}|\tau_\Gamma(b\lambda_h^*)|^2=\|b\|_2^2.
\]
By~Equation~\eqref{eq:collision-norm}, $\nu_r(h)\leq e^{-\frac12(\log r)^{1+\gamma}}$
for every $h\in\Gamma$. Thus, by the triangle inequality and the
Cauchy--Schwarz inequality, we obtain
\begin{equation}\label{eq:collision-two-traces}
\begin{aligned}
\bigl|\mathbb E_U[\tau_\Gamma(aU)\tau_\Gamma(bU^*)]\bigr|
&{}={}\Bigl|\sum_{h\in\Gamma}\nu_r(h)\tau_\Gamma(a\lambda_h)
\tau_\Gamma(b\lambda_h^*)\Bigr|\\
&\leq e^{-\frac12(\log r)^{1+\gamma}}\|a\|_2\|b\|_2
\leq e^{-\frac12(\log r)^{1+\gamma}}\|a\|\|b\|.
\end{aligned}
\end{equation}
Let $a\in C_r^*(\Gamma)$ and $g\in B_{r^{1+\gamma}}\setminus\{e\}$. Then
\[
\begin{aligned}
\bigl|\mathbb E_U\tau_\Gamma(aU\lambda_g U^*)\bigr|
&=\Bigl|\tau_\Gamma\Bigl(a\sum_{h\in\Gamma}\nu_r(h)\lambda_{hgh^{-1}}\Bigr)\Bigr|
\leq\|a\|_2\Bigl\|\sum_{h\in\Gamma}\nu_r(h)\lambda_{hgh^{-1}}\Bigr\|_2\\
&\mathrel{\overset{\mathclap{\text{Equation~\eqref{eq:collision-two-norm}}}}{\leq\vphantom{\Big|}}}
 e^{-\frac12(\log r)^{1+\gamma}}\|a\|_2.
\end{aligned}
\]
Since $\tau_\Gamma(\lambda_g)=0$ for $g\neq e$ and $\|a\|_2\leq\|a\|$, we obtain that
\begin{equation}\label{eq:collision-conjugation}
\bigl|\mathbb E_U\tau_\Gamma(aU\lambda_g U^*)-\tau_\Gamma(a)\tau_\Gamma(\lambda_g)\bigr|
\leq e^{-\frac12(\log r)^{1+\gamma}}\|a\|~(g\in B_{r^{1+\gamma}}).
\end{equation}
For $g=e$, the left-hand side of Equation~\eqref{eq:collision-conjugation} is zero.
Let $Z_r$ be the element defined in Equation~\eqref{eq:ZN}, i.e.,
\[
Z_r=\frac1{\sqrt2}\sum_{h\in B_r}\sqrt{\nu_r(h)}
\bigl(\gamma_h\lambda_h+\overline{\gamma_h}\lambda_h^*\bigr),
\]
where the $\gamma_h$ are defined on $(\Omega,\mathcal F,\mathbb P)$.
For every $\eta\in\Omega$,
$Z_r(\eta)=Z_r(\eta)^*\in V_r$. Let $\lambda=(\lambda_u)_{u\in B_1}$.
We claim that, for every polynomial $Q$ and every word $w$ in the
variables $\lambda_u$ ($u\in B_1$) and $y$, and every $\varepsilon>0$,
\[
\begin{gathered}
\mathbb P\bigl(\|Q(\lambda,Z_r)\|>\|Q(\lambda,s)\|+\varepsilon\bigr)
\longrightarrow0,\\
\tau_\Gamma(w(\lambda,Z_r))\longrightarrow\sigma(w(\lambda,s))
~\text{in probability}.
\end{gathered}
\]

Fix a noncommutative polynomial
$Q(\lambda,y)=\sum_{|w|\leq d}c_w w(\lambda,y)$, where $d\geq1$ is
an integer and $|w|$ denotes the length of $w$. Let $L\geq1$ be such that
$\sum_{|w|\leq d}|c_w|\leq L$ and let $m=\lfloor(\log r)^{1+\gamma/2}\rfloor$.
By Lemma~\ref{lem:logarithmic-r}\textup{(i)}, $4md\leq r$ and
$8md\leq r^\gamma$ for all sufficiently large $r$.
For $w=v_1\cdots v_l$, where $v_j\in\{\lambda_u:u\in B_1\}\cup\{y\}$,
write $w^*=v_l^*\cdots v_1^*$ with $\lambda_u^*=\lambda_{u^{-1}}$
and $y^*=y$. Since $B_1^{-1}=B_1$, $w^*$ is a word in the same
variables and $|w^*|=|w|$. Thus, for $y=y^*$,
\[
Q^*(\lambda,y)=\sum_{|w|\leq d}\overline{c_w}\,w^*(\lambda,y)
=\Bigl(\sum_{|w|\leq d}c_w w(\lambda,y)\Bigr)^*=Q(\lambda,y)^*.
\]
For every integer $p\geq1$, we have
$\deg((Q^*Q)^p)\leq2pd$ and $(Q^*Q)^p(\lambda,y)=|Q(\lambda,y)|^{2p}$.
As in Section~\ref{sec:proof-main}, write
$(Q^*Q)^{2m}=\sum_{|w|\leq4md}b_w w$, where
$\sum_{|w|\leq4md}|b_w|\leq(L^2)^{2m}=L^{4m}$.

Let $w=a_0ya_1\cdots ya_k$ with $|w|\leq4md$, where each $a_j$
is a possibly empty word in the $\lambda_u$, $u\in B_1$. Then
$k\leq4md$ and $a_j=\lambda_{g_j}$ with $|g_j|\leq |w|\leq4md\leq r$.
Suppose that $k\geq2$ is even. Since
$\{a_0,\ldots,a_k\}\cup\{\lambda_h,\lambda_h^*:h\in B_r\}
\subseteq\{\lambda_h:h\in B_r\}$, every product of at most $2k$ such
elements is of the form $\lambda_{h_1\cdots h_l}$, where $l\leq2k$ and
\[
|h_1\cdots h_l|\leq\sum_{j=1}^l|h_j|\leq2kr
\leq8mdr\leq r^{1+\gamma}.
\]
Thus Equation~\eqref{eq:collision-conjugation} gives
\textup{(i)} of Lemma~\ref{lem:gaussian-wick} with $k/2$ in place of
$m$ and $\alpha=e^{-\frac12(\log r)^{1+\gamma}}$.
Equation~\eqref{eq:collision-two-traces} gives \textup{(ii)} with
$\beta=\alpha$. Since $\|a_j\|=1$ for every $j$, we obtain
\[
\begin{aligned}
\bigl|\mathbb E\tau_\Gamma(w(\lambda,Z_r))-\sigma(w(\lambda,s))\bigr|
&\mathrel{\overset{\mathclap{\text{Lemma~\ref{lem:gaussian-wick}}}}{\leq\vphantom{\Big|}}}
(k-1)!!\,\bigl(\tfrac k2+1\bigr)e^{-\frac12(\log r)^{1+\gamma}}\\
&\mathrel{\overset{\mathclap{k\leq4md}}{\leq\vphantom{\Big|}}}
(4md)^{2md}(2md+1)e^{-\frac12(\log r)^{1+\gamma}}.
\end{aligned}
\]
If $k$ is odd, both moments vanish by Lemma~\ref{lem:odd-variance}.
If $k=0$, both equal $\tau_\Gamma(a_0)$. Hence
\begin{equation}\label{eq:collision-high-moment}
\begin{aligned}
\bigl|\mathbb E\tau_\Gamma(|Q(\lambda,Z_r)|^{4m})
-\sigma(|Q(\lambda,s)|^{4m})\bigr|
&\leq\sum_{|w|\leq4md}|b_w|\,
\bigl|\mathbb E\tau_\Gamma(w(\lambda,Z_r))-\sigma(w(\lambda,s))\bigr|\\
&\leq L^{4m}(4md)^{2md}(2md+1)e^{-\frac12(\log r)^{1+\gamma}}.
\end{aligned}
\end{equation}
Since $\sigma(|Q(\lambda,s)|^{4m})\leq\|Q(\lambda,s)\|^{4m}$,
Equation~\eqref{eq:collision-high-moment} and
Lemma~\ref{lem:logarithmic-r}\textup{(ii)} give, for all sufficiently large $r$,
\begin{equation}\label{eq:collision-expected-moment}
\mathbb E\tau_\Gamma(|Q(\lambda,Z_r)|^{4m})
\leq\|Q(\lambda,s)\|^{4m}+e^{-\frac14(\log r)^{1+\gamma}}.
\end{equation}
For $p,q\geq0$, we have $V_pV_q\subseteq V_{p+q}$, since
$\lambda_g\lambda_{g'}=\lambda_{gg'}$ and $|gg'|\leq|g|+|g'|$. Since
$\lambda_u\in V_1\subseteq V_r$ for $u\in B_1$ and $Z_r\in V_r$, we have
\[
Q(\lambda,Z_r)\in V_{dr},~
Q(\lambda,Z_r)^*Q(\lambda,Z_r)\in V_{2dr},~
|Q(\lambda,Z_r)|^{2m}\in V_{2mdr},
\]
where we used $V_{dr}^*=V_{dr}$. Thus rapid decay gives
\begin{equation}\label{eq:collision-rd}
\|Q(\lambda,Z_r)\|^{2m}=\bigl\||Q(\lambda,Z_r)|^{2m}\bigr\|
\leq C(1+2mdr)^{s_0}\,\tau_\Gamma(|Q(\lambda,Z_r)|^{4m})^{1/2}.
\end{equation}

Let $\varepsilon>0$.
For all sufficiently large $r$, we have
\[
\begin{aligned}
\mathbb P\bigl(\|Q(\lambda,Z_r)\|>\|Q(\lambda,s)\|+\varepsilon\bigr)
&\mathrel{\overset{\mathclap{\text{Markov}}}{\leq\vphantom{\Bigg|}}}
\frac{\mathbb E\|Q(\lambda,Z_r)\|^{4m}}{(\|Q(\lambda,s)\|+\varepsilon)^{4m}}\\
&\mathrel{\overset{\mathclap{\text{Equation~\eqref{eq:collision-rd}}}}{\leq\vphantom{\Bigg|}}}
\frac{C^2(1+2mdr)^{2s_0}\mathbb E\tau_\Gamma(|Q(\lambda,Z_r)|^{4m})}
{(\|Q(\lambda,s)\|+\varepsilon)^{4m}}\\
&\mathrel{\overset{\mathclap{\text{Equation~\eqref{eq:collision-expected-moment}}}}{\leq\vphantom{\Bigg|}}}
\frac{C^2(1+2mdr)^{2s_0}
\bigl(\|Q(\lambda,s)\|^{4m}+e^{-\frac14(\log r)^{1+\gamma}}\bigr)}
{(\|Q(\lambda,s)\|+\varepsilon)^{4m}}.
\end{aligned}
\]
By Lemma~\ref{lem:logarithmic-r},
$[C(1+2mdr)^{s_0}]^{1/(2m)}\to1$ and
$e^{-(\log r)^{1+\gamma}/(16m)}\to0$. Thus
\[
\left(\frac{C^2(1+2mdr)^{2s_0}
\bigl(\|Q(\lambda,s)\|^{4m}+e^{-\frac14(\log r)^{1+\gamma}}\bigr)}
{(\|Q(\lambda,s)\|+\varepsilon)^{4m}}\right)^{1/(4m)}
\longrightarrow\frac{\|Q(\lambda,s)\|}{\|Q(\lambda,s)\|+\varepsilon}<1.
\]
Therefore, for all sufficiently large $r$,
\[
\mathbb P\bigl(\|Q(\lambda,Z_r)\|>\|Q(\lambda,s)\|+\varepsilon\bigr)
\leq\left(\frac{\|Q(\lambda,s)\|+\varepsilon/2}
{\|Q(\lambda,s)\|+\varepsilon}\right)^{4m}\longrightarrow0,
\]
since $m\to\infty$.

{Fix $w=a_0ya_1\cdots ya_k$ with $k\geq1$, where each $a_j$
is a word in the $\lambda_u$, $u\in B_1$. For all sufficiently large $r$,
we have $|w|\leq4md$. Thus, if $k$ is even, Lemma~\ref{lem:gaussian-wick} gives
\[
\bigl|\mathbb E\tau_\Gamma(w(\lambda,Z_r))-\sigma(w(\lambda,s))\bigr|
\leq(k-1)!!\bigl(\tfrac k2+1\bigr)
e^{-\frac12(\log r)^{1+\gamma}}\longrightarrow0.
\]
If $k$ is odd, both moments of $w$ vanish
by Lemma~\ref{lem:odd-variance}. By Equation~\eqref{eq:collision-two-traces} and
Lemma~\ref{lem:odd-variance},
\[
\mathbb E\bigl|\tau_\Gamma(w(\lambda,Z_r))
-\mathbb E\tau_\Gamma(w(\lambda,Z_r))\bigr|^2
\leq(2k-1)!!\,e^{-\frac12(\log r)^{1+\gamma}}\longrightarrow0.
\]
Since $\mathbb E\tau_\Gamma(w(\lambda,Z_r))\to\sigma(w(\lambda,s))$,
it follows from Chebyshev's inequality that
$\tau_\Gamma(w(\lambda,Z_r))\to\sigma(w(\lambda,s))$
in probability.}
If $w$ contains no $y$, then
$\tau_\Gamma(w(\lambda))=\sigma(w(\lambda))$. Thus, we have shown that, for every
polynomial $Q(\lambda,y)$, every word $w$ and every $\varepsilon>0$,
\begin{equation}\label{eq:collision-limits}
\begin{gathered}
\mathbb P\bigl(\|Q(\lambda,Z_r)\|>\|Q(\lambda,s)\|+\varepsilon\bigr)\to0,\\
\tau_\Gamma(w(\lambda,Z_r))\to\sigma(w(\lambda,s))\quad\text{in probability}.
\end{gathered}
\end{equation}
Since $\lambda_u^*=\lambda_{u^{-1}}$ for every $u\in B_1$ and
$B_1=B_1^{-1}$, the family $(\lambda_u)_{u\in B_1}$ is closed
under adjoints. Moreover, $Z_r$ and $s$ are self-adjoint.
Thus, by Equation~\eqref{eq:collision-limits}, for every
noncommutative $*$-polynomial $Q$,
\[
\tau_\Gamma(Q(\lambda,Z_r))\longrightarrow\sigma(Q(\lambda,s))
\quad\text{in probability}.
\]
Applying this to $(Q^*Q)^p$ for integers $p\geq1$ and arguing
as in the proof of Theorem~\ref{thm:main} following
Equation~\eqref{eq:moment-probability}, we obtain
\[
\|Q(\lambda,Z_r)\|\longrightarrow\|Q(\lambda,s)\|
\quad\text{in probability}.
\]
Since $(\lambda_u)_{u\in B_1}$ generates $C_r^*(\Gamma)$,
the conclusion follows from
Lemma~\ref{lem:probability-selflessness}.
\end{proof}

To prove \textup{(i)}$\Rightarrow$\textup{(iii)} in
Theorem~\ref{thm:group-collision}, we prove a logarithmic spectral gap
(Lemma~\ref{lem:logarithmic-gap}) and use it to show that
$\nu_r=\omega_0^{*r}$ satisfies the collision estimate in
Theorem~\ref{thm:collision-criterion}\textup{(ii)}.
Until the end of the proof of Theorem~\ref{thm:group-collision},
let $\Gamma$ be a nontrivial
finitely generated group with rapid decay and
$\operatorname{Rad}(\Gamma)=\{e\}$. Fix a finite symmetric generating
set $S$ with associated word length $|\cdot|$.

The first lemma bounds the number of pairwise commuting nonamenable
subgroups of a group with rapid decay.
\begin{lemma}\label{lem:commuting-nonamenable}
Let $\Gamma$ be a finitely generated group with rapid decay. Then there exists $M\in\mathbb N$ such that if $H_1,\ldots,H_m\leq\Gamma$ are nonamenable and $[H_i,H_j]=\{e\}$ for $i\neq j$, then $m\leq M$.
\end{lemma}
\begin{proof}
Since $\Gamma$ has rapid decay, let $C>0$ and $s_0\geq 0$ be as in Definition~\ref{def:rd}. Since a directed union of amenable groups is amenable, we can find finitely generated nonamenable subgroups $K_i\leq H_i$ with finite symmetric generating sets $S_i$. Replacing $H_i$ by $K_i$ if necessary, we may assume that $H_i=\langle S_i\rangle$. Let $x_i=\sum_{s\in S_i}\lambda_s$ for each $1\leq i\leq m$.
For each $n\in\mathbb N$, let
\[
E_n=\operatorname{span}\{x_1^{k_1}\cdots x_m^{k_m}:0\leq k_i\leq n\}.
\]
\emph{Claim.} $\dim(E_n)=(n+1)^m$.

Assuming the claim, let us finish the proof. Let $d_1,\ldots,d_{(n+1)^m}$ be an orthonormal basis for $E_n$ with respect to $\tau_\Gamma$. Since $x_1,\ldots,x_m$ are commuting self-adjoint elements, we have $E_n\subseteq C^*(1,x_1,\ldots,x_m)\cong C(X)$ for some compact Hausdorff space $X$.
Fix $x\in X$ and let $a=\sum_{j=1}^{(n+1)^m}\overline{d_j(x)}d_j$.
By orthonormality, $\|a\|_2^2=\sum_{j=1}^{(n+1)^m}|d_j(x)|^2=a(x)$.

Let $c=\max\{|s|:s\in S_i,~1\leq i\leq m\}$. Since
$\operatorname{supp}(x_1^{k_1}\cdots x_m^{k_m})
\subseteq B_{c(k_1+\cdots+k_m)}\subseteq B_{mcn}$ for $0\leq k_i\leq n$,
we have
\[
\|a\|_2^2=a(x)\leq\|a\|
\overset{\text{Definition~\ref{def:rd}}}{\leq} C(1+mcn)^{s_0}\|a\|_2.
\]
Hence
$\sum_{j=1}^{(n+1)^m}|d_j(x)|^2=\|a\|_2^2\leq C^2(1+mcn)^{2s_0}$.
Thus $\sum_{j=1}^{(n+1)^m}d_j^*d_j\leq C^2(1+mcn)^{2s_0}1$. Applying $\tau_\Gamma$ on both sides, we obtain
\[
(n+1)^m=\sum_{j=1}^{(n+1)^m}\|d_j\|_2^2
\leq C^2(1+mcn)^{2s_0}.
\]
Letting $n\to\infty$, we obtain $m\leq 2s_0$.

It remains to prove the claim. Since $H_i$ is nonamenable, $H_i/Z(H_i)$ is infinite for each $1\leq i\leq m$. Indeed, otherwise $H_i$ would be an extension of a finite group by an abelian group and hence amenable. Since $[H_i,H_j]=\{e\}$ for $i\neq j$, we have a surjective group homomorphism
\[
H_1\cdots H_m\longrightarrow\prod_{i=1}^m H_i/Z(H_i),~
h_1\cdots h_m\longmapsto(h_1Z(H_1),\ldots,h_mZ(H_m)).
\]
To see that this map is well-defined, suppose that $h_1\cdots h_m=e$, where $h_i\in H_i$. Then $h_i=(\prod_{j\neq i}h_j)^{-1}$ commutes with every element of $H_i$ and hence $h_i\in Z(H_i)$ for each $i$. Extending this map linearly, we obtain an algebra homomorphism
\[
\mathbb C[H_1\cdots H_m]\longrightarrow
\bigotimes_{i=1}^m\mathbb C[H_i/Z(H_i)]
\]
which sends $x_1^{k_1}\cdots x_m^{k_m}$ to
\[
\bigotimes_{i=1}^m
\left(\sum_{s\in S_i}\lambda_{sZ(H_i)}\right)^{k_i}.
\]
For each $1\leq i\leq m$, the elements
\[
1,~\sum_{s\in S_i}\lambda_{sZ(H_i)},~\ldots,~
\left(\sum_{s\in S_i}\lambda_{sZ(H_i)}\right)^n
\]
are linearly independent. Indeed, since $H_i/Z(H_i)$ is infinite, for each $1\leq k\leq n$ there exists an element of word length exactly $k$ with respect to the image of $S_i$ in $H_i/Z(H_i)$. The coefficient of this element in the $k$-th power is strictly positive, whereas its coefficient in every lower power is zero. Thus the $(n+1)^m$ elementary tensors above are linearly independent. Consequently, the elements $x_1^{k_1}\cdots x_m^{k_m}$, $0\leq k_i\leq n$, are linearly independent, proving the claim.
\end{proof}
The groups constructed by Chifan, Drimbe and
Ioana~\cite[Theorems~A and~C]{CDI26} admit direct product decompositions
into arbitrarily many infinite property~\textup{(T)} groups.
Since each of these factors is nonamenable, Lemma~\ref{lem:commuting-nonamenable}
shows that these groups do not have rapid decay.

The next lemma gives a spectral gap, uniform in $m$, for the action of
$\Gamma$ by conjugation on $m$-tuples that generate a nonamenable
subgroup. For $m\geq1$, consider the action of $\Gamma$ on $\Gamma^m$
by simultaneous conjugation. For $g\in\Gamma$ and
$y=(g_1,\ldots,g_m)\in\Gamma^m$, write
$gyg^{-1}=(gg_1g^{-1},\ldots,gg_mg^{-1})$ and
$H_y=\langle g_1,\ldots,g_m\rangle$. Then $H_{gyg^{-1}}=gH_yg^{-1}$.

\begin{lemma}\label{lem:nonamenable-tuples}
Let $\Gamma$ be a nonamenable finitely generated group with rapid decay,
and let $S$ be a finite symmetric generating set of $\Gamma$. For $m\geq1$,
let $\pi_m$ be the associated permutation representation on
$\ell^2(\Gamma^m)$ and let
$Y_m=\{y\in\Gamma^m:H_y\text{ is nonamenable}\}$.
There is $c>0$ such that, for every $m\geq1$ and
$\eta\in\ell^2(\Gamma^m)$,
\[
c\|\mathbf1_{Y_m}\eta\|_2^2
\leq\sum_{s\in S}\|\pi_m(s)\eta-\eta\|_2^2.
\]
\end{lemma}
\begin{proof}
Let $q$ be the largest integer for which there exist finitely generated
nonamenable subgroups $K_1,\ldots,K_q\leq\Gamma$ with
$[K_i,K_j]=\{e\}$ for $i\neq j$. Such a $q$ exists by
Lemma~\ref{lem:commuting-nonamenable}, and $q\geq1$ since $\Gamma$
itself is finitely generated and nonamenable. Fix such a family.
For $H\leq\Gamma$, let
$C_{K_i}(H)=\{k\in K_i:kh=hk\text{ for every }h\in H\}$.

We claim that if $H\leq\Gamma$ is nonamenable, then $C_{K_i}(H)$
is amenable for some $1\leq i\leq q$. Suppose otherwise. Since a
directed union of amenable groups is amenable, choose finitely generated
nonamenable subgroups $L_0\leq H$ and $L_i\leq C_{K_i}(H)$ for
$1\leq i\leq q$. Then
\[
\begin{aligned}
[L_0,L_i]&\subseteq[H,C_{K_i}(H)]=\{e\}~(1\leq i\leq q),\\
[L_i,L_j]&\subseteq[K_i,K_j]=\{e\}~(1\leq i<j\leq q).
\end{aligned}
\]
Thus $L_0,\ldots,L_q$ contradict the maximality of $q$.

For $1\leq i\leq q$, let $Y_m^i=\{y\in Y_m:C_{K_i}(H_y)
\text{ is amenable}\}$. By the claim, $Y_m=\bigcup_{i=1}^qY_m^i$.
Since $C_{K_i}(H_{kyk^{-1}})=kC_{K_i}(H_y)k^{-1}$ for $k\in K_i$,
$Y_m^i$ is $K_i$-invariant and
$\mathbf1_{Y_m^i}\pi_m(k)=\pi_m(k)\mathbf1_{Y_m^i}$.
Let $D_i\subseteq Y_m^i$ contain exactly one representative of each
$K_i$-orbit. For $y\in D_i$, we have
$\{k\in K_i:kyk^{-1}=y\}=C_{K_i}(H_y)$. Hence the map
$\delta_{kC_{K_i}(H_y)}\mapsto\delta_{kyk^{-1}}$ gives a unitary
equivalence between the quasi-regular representation on
$\ell^2(K_i/C_{K_i}(H_y))$ and the permutation representation on the
orbit of $y$ (see~\cite[Example~1.F.5]{BdH20}). Thus
\[
\left.\pi_m\right|_{K_i}\text{ on }\ell^2(Y_m^i)
~\simeq~\bigoplus_{y\in D_i}\lambda_{K_i/C_{K_i}(H_y)}.
\]
Since $C_{K_i}(H_y)$ is amenable for each $y\in D_i$,
$\lambda_{K_i/C_{K_i}(H_y)}\prec\lambda_{K_i}$
by~\cite[Corollary~2.3]{BK20}.

Fix a finite symmetric generating set $S_i$ of $K_i$. Since $K_i$ is
nonamenable, Kesten's theorem~\cite{Kesten59} gives
$\rho_i=\bigl\|\frac1{|S_i|}\sum_{t\in S_i}\lambda_{K_i}(t)\bigr\|<1$.
Applying~\cite[Proposition~6.E.4]{BdH20} to $\mathbf1_{S_i}$ on each
summand, we obtain, for $\zeta'\in\ell^2(Y_m^i)$,
\[
\Bigl\|\sum_{t\in S_i}\pi_m(t)\zeta'\Bigr\|_2
\leq\Bigl\|\sum_{t\in S_i}\lambda_{K_i}(t)\Bigr\|\|\zeta'\|_2
=|S_i|\rho_i\|\zeta'\|_2.
\]
Thus
\begin{equation}\label{eq:orbit-gap}
\begin{aligned}
\sum_{t\in S_i}\|\pi_m(t)\zeta'-\zeta'\|_2^2
&=2|S_i|\|\zeta'\|_2^2
-2\operatorname{Re}\Bigl\langle\sum_{t\in S_i}\pi_m(t)\zeta',\zeta'\Bigr\rangle\\
&\geq 2|S_i|(1-\rho_i)\|\zeta'\|_2^2.
\end{aligned}
\end{equation}

Let $\eta\in\ell^2(\Gamma^m)$ and let $t=s_1\cdots s_l$, where
$s_j\in S$ and $l=|t|$. Then
\[
\begin{aligned}
\|\pi_m(t)\eta-\eta\|_2
&=\Bigl\|\sum_{j=1}^l\pi_m(s_1\cdots s_{j-1})(\pi_m(s_j)\eta-\eta)\Bigr\|_2\\
&\leq\sum_{j=1}^l\|\pi_m(s_j)\eta-\eta\|_2
\leq |t|\Bigl(\sum_{s\in S}\|\pi_m(s)\eta-\eta\|_2^2\Bigr)^{1/2}.
\end{aligned}
\]
Since $Y_m=\bigcup_{i=1}^qY_m^i$ and $\mathbf1_{Y_m^i}$ commutes with
$\pi_m(t)$ for $t\in S_i$, applying Equation~\eqref{eq:orbit-gap}
to $\zeta'=\mathbf1_{Y_m^i}\eta$ gives
\[
\begin{aligned}
\|\mathbf1_{Y_m}\eta\|_2^2
&\leq\sum_{i=1}^q\|\mathbf1_{Y_m^i}\eta\|_2^2\\
&\leq\sum_{i=1}^q
\frac{\sum_{t\in S_i}\|\mathbf1_{Y_m^i}(\pi_m(t)\eta-\eta)\|_2^2}
{2|S_i|(1-\rho_i)}\\
&\leq\Bigl(\sum_{i=1}^q\frac{\sum_{t\in S_i}|t|^2}{2|S_i|(1-\rho_i)}\Bigr)
\sum_{s\in S}\|\pi_m(s)\eta-\eta\|_2^2.
\end{aligned}
\]
The reciprocal of the first factor gives $c>0$ independent of $m$.
\end{proof}

The next lemma gives two bounds, logarithmic in $R$, on the amenable
subgroups of $\Gamma$. We use both in the proof of
Lemma~\ref{lem:logarithmic-gap}.

\begin{lemma}\label{lem:short-amenable-cover}
Let $\Gamma$ be a finitely generated group with rapid decay and
$\operatorname{Rad}(\Gamma)=\{e\}$, and let $|\cdot|$ be a word length on $\Gamma$.
There is $A\geq1$ such that the following hold for every $R\geq1$.
\begin{enumerate}
\item If $H_0<H_1<\cdots<H_k$ are amenable subgroups of $\Gamma$,
each generated by elements of $B_R$, then $k\leq A\log(2+R)$.
\item For every amenable $H\leq\Gamma$, there are
$w_1,\ldots,w_k\in\Gamma$ with $k\leq A\log(2+R)$ and
$|w_j|\leq A\log(2+R)$ for all $j$, such that
$B_R\cap\bigcap_{j=1}^k w_j^{-1}Hw_j=\{e\}$.
\end{enumerate}
\end{lemma}
\begin{proof}
Let $C\geq1$ and $s_0\geq0$ be such that
$\|\lambda(f)\|\leq C(1+n)^{s_0}\|f\|_2$ for every $n\geq0$ and every
$f:\Gamma\to\mathbb C$ with $\operatorname{supp}(f)\subseteq B_n$.
For an amenable subgroup $H$ and $n\geq0$, let
$x=\sum_{h\in H\cap B_n}\lambda_h$. The restriction of $\lambda_\Gamma$ to
$H$ is a multiple of $\lambda_H$, and the trivial representation of $H$ is
weakly contained in $\lambda_H$ since $H$ is amenable. Hence
\[
|H\cap B_n|\leq\|x\|
\leq C(1+n)^{s_0}\|x\|_2
=C(1+n)^{s_0}|H\cap B_n|^{1/2}.
\]
Thus $|H\cap B_n|\leq C^2(1+n)^{2s_0}$.

Suppose that $H_0<\cdots<H_k$ is a chain as in \textup{(i)}. For each
$j\geq1$, choose $h_j\in (H_j\cap B_R)\setminus H_{j-1}$; it exists since
$H_j$ is generated by elements of $B_R$ and $H_j\neq H_{j-1}$. The products
$h_1^{\varepsilon_1}\cdots h_k^{\varepsilon_k}$, with
$\varepsilon_j\in\{0,1\}$, are distinct. Indeed, suppose that two such
products are equal, and let $j$ be the largest index at which the
exponents differ. Cancelling the factors with indices larger than $j$
gives $h_j\in H_{j-1}$, a contradiction. All these products lie in
$H_k\cap B_{kR}$. Hence
$2^k\leq C^2(1+kR)^{2s_0}$, so
\[
k\log 2\leq 2\log C+2s_0\log(1+k)+2s_0\log(1+R).
\]
Since $2s_0\log(1+k)\leq k(\log 2)/2$ for all sufficiently large $k$
and $\log(2+R)\geq1$, there exists $A_1\geq1$, depending only on
$C$ and $s_0$, such that $k\leq A_1\log(2+R)$. This proves \textup{(i)}
for every $A\geq A_1$.

To prove \textup{(ii)}, we first claim that there exists $A_2>0$
such that, for every $R\geq1$, every $g\in B_R\setminus\{e\}$ and
every amenable subgroup $H\leq\Gamma$, there exists $w\in\Gamma$
such that $|w|\leq A_2\log(2+R)$ and $wgw^{-1}\notin H$.
Fix $g\in B_R\setminus\{e\}$ and, for $j\geq0$, let
$L_j=\langle tgt^{-1}:t\in B_j\rangle$. Each $L_j$ is generated by
elements of $B_{R+2j}$, and $L_j\leq L_{j+1}$. If $L_j=L_{j+1}$, then
$sL_js^{-1}\subseteq L_{j+1}=L_j$ for every $s\in B_1$. Since $B_1$ is
symmetric, this also holds for $s^{-1}$ in place of $s$, so
$s^{-1}L_js\subseteq L_j$, that is, $L_j\subseteq sL_js^{-1}$. Hence
$sL_js^{-1}=L_j$ for every $s\in B_1$. Since $B_1$ generates $\Gamma$,
$L_j$ is normal in $\Gamma$. Since $g\in L_j$ and $\operatorname{Rad}(\Gamma)=\{e\}$, it follows that $L_j\neq L_{j+1}$ whenever $L_j$ is amenable. If
$L_j$ is amenable, then $L_0<\cdots<L_j$ is a strictly increasing chain of
amenable subgroups generated by elements of $B_{R+2j}$, so \textup{(i)} gives
$j\leq A_1\log(2+R+2j)\leq A_1\log(2+R)+A_1\log(1+2j)$.
Choose $A_2>2A_1+1$ such that $A_1\log(1+2j)\leq j/2$
for $j\geq A_2-1$. If $j=\lfloor A_2\log(2+R)\rfloor$, then
$j\geq A_2-1$ and $j>2A_1\log(2+R)$. Thus $L_j$ is nonamenable.
Since $H$ is amenable, $L_j\nleq H$. Thus there exists $w\in B_j$
such that $wgw^{-1}\notin H$, proving the claim.

Let $w_1=e$. Suppose that $w_1,\ldots,w_k$ have been chosen, and let $D_k$
be the subgroup generated by $B_R\cap\bigcap_{i=1}^kw_i^{-1}Hw_i$. If this
set is $\{e\}$, we stop. Otherwise, choose $g\neq e$ in it,
and apply the preceding claim to obtain $w_{k+1}$ with
$|w_{k+1}|\leq A_2\log(2+R)$ and $w_{k+1}gw_{k+1}^{-1}\notin H$. Then
$D_{k+1}\leq D_k\cap w_{k+1}^{-1}Hw_{k+1}<D_k$, since
$g\in D_k\setminus w_{k+1}^{-1}Hw_{k+1}$. Thus $D_1>D_2>\cdots$ is a strictly decreasing chain of
subgroups of $H$, hence of amenable subgroups, each generated by elements
of $B_R$. By \textup{(i)}, the process stops after at most
$A_1\log(2+R)+1$ steps. This proves \textup{(ii)} with
$A=\max\{A_1+1,A_2\}$, and \textup{(i)} holds for this $A$ as well.
\end{proof}

Combining Lemmas~\ref{lem:nonamenable-tuples} and~\ref{lem:short-amenable-cover},
we obtain the following logarithmic spectral gap for conjugation.
\begin{lemma}\label{lem:logarithmic-gap}
Let $\Gamma$ be a nontrivial finitely generated group with rapid
decay and $\operatorname{Rad}(\Gamma)=\{e\}$, let $S$ be a finite symmetric generating
set of $\Gamma$ with word length $|\cdot|$, and let $\pi_1$ be the
representation of $\Gamma$ on $\ell^2(\Gamma)$ by conjugation.
There is $\kappa>0$ such that, for every $R\geq1$ and every
$\xi\in\ell^2(\Gamma)$ supported in $B_R\setminus\{e\}$,
\[
\sum_{s\in S}\|\pi_1(s)\xi-\xi\|_2^2
\geq \frac{\kappa}{(\log(2+R))^2}\|\xi\|_2^2.
\]
\end{lemma}
\begin{proof}
Since $\Gamma$ is nontrivial and $\operatorname{Rad}(\Gamma)=\{e\}$,
$\Gamma$ is nonamenable. Let $c>0$, $\pi_m$ and $Y_m$ be as in
Lemma~\ref{lem:nonamenable-tuples},  and let $A_0\geq1$ be as in
Lemma~\ref{lem:short-amenable-cover}. Put $A=A_0+1$.
The case $\xi=0$ is immediate, so
by homogeneity we may assume that $\|\xi\|_2=1$. Since
$\bigl||a|-|b|\bigr|\leq|a-b|$ for $a,b\in\mathbb C$, replacing $\xi$ by
$|\xi|$ does not increase $\|\pi_1(s)\xi-\xi\|_2$ for $s\in S$. We may
therefore take $\xi\geq0$.
Let $p(g)=|\xi(g)|^2$, $p(X)=\sum_{g\in X}p(g)$ for $X\subseteq\Gamma$,
$\ell=\log(2+R)$ and $E=\sum_{s\in S}\|\pi_1(s)\xi-\xi\|_2^2$. If
$E>(4A^2\ell^2)^{-1}$, then $E\geq\kappa/\ell^2$ for every
$\kappa\leq1/(4A^2)$. Suppose that $E\leq(4A^2\ell^2)^{-1}$.

To apply Lemma~\ref{lem:nonamenable-tuples} to $\xi^{\otimes m}$,
we shall show that
$\|\mathbf1_{Y_m}\xi^{\otimes m}\|_2^2\geq\frac12$
for some $m=O(\ell^2)$.
We first show that $p(\Gamma\setminus H)\geq(4A\ell)^{-1}$ for every
amenable $H\leq\Gamma$. Fix such an $H$.
Let $X_0=B_R$, $w_1=e$ and $X_1=B_R\cap H$. For $j\geq2$, as long as
$X_{j-1}\neq\{e\}$, choose $w_j\in\Gamma$ of minimal word length such that
$X_{j-1}\not\subseteq w_j^{-1}Hw_j$, and let
$X_j=X_{j-1}\cap w_j^{-1}Hw_j$.

By Lemma~\ref{lem:short-amenable-cover}\textup{(ii)}, every nonidentity
element of $B_R$ can be conjugated outside $H$ by a word of length at
most $A_0\ell$. Thus $w_j$ exists and $|w_j|\leq A_0\ell$.
Moreover, for $j\geq2$,
\[
\langle X_j\rangle\leq
\langle X_{j-1}\rangle\cap w_j^{-1}Hw_j<\langle X_{j-1}\rangle.
\]
Here the last inclusion is strict by the choice of $w_j$. The groups
$\langle X_j\rangle$, $j\geq1$, are subgroups of $H$ generated by
elements of $B_R$. Thus applying
Lemma~\ref{lem:short-amenable-cover}\textup{(i)} to the chain in reverse
order shows that the process stops with $X_k=\{e\}$ and
$k-1\leq A_0\ell$. Hence $k\leq A\ell$.

Let $F_j=X_{j-1}\setminus X_j$ for $1\leq j\leq k$. Since these sets
are pairwise disjoint and their union is $B_R\setminus\{e\}$, we have
$p(F_j)\geq(A\ell)^{-1}$ for some $j$. If $j=1$, the desired estimate
follows from $F_1\subseteq\Gamma\setminus H$. Otherwise, write
$w_j=s_d\cdots s_1$, where $s_1,\ldots,s_d\in S$ and $d=|w_j|$.
Let $D_0=F_j$ and $D_i=s_iD_{i-1}s_i^{-1}$ for $1\leq i\leq d$.
For every $g\in D_i$, $0\leq i\leq d$, we have
\[
\min\{|w|:w\in\Gamma,~wgw^{-1}\notin H\}=d-i.
\]
Indeed, $s_d\cdots s_{i+1}$ conjugates $g$ outside $H$. If a shorter
word $u$ did so, then $us_i\cdots s_1$ would conjugate an element of
$F_j\subseteq X_{j-1}$ outside $H$, contradicting the minimality of $w_j$.
Thus $D_0,\ldots,D_d$ are pairwise disjoint and
$D_d\subseteq\Gamma\setminus H$.

Since $(\pi_1(s_i^{-1})\xi)(g)=\xi(s_i g s_i^{-1})$, the reverse triangle
inequality gives
\[
\bigl|\sqrt{p(D_i)}-\sqrt{p(D_{i-1})}\bigr|
\leq\|\mathbf1_{D_{i-1}}(\pi_1(s_i^{-1})\xi-\xi)\|_2.
\]
Squaring and summing over $i$, and using the disjointness
of the $D_i$ and the symmetry of $S$, we obtain
\[
\sum_{i=1}^d\bigl|\sqrt{p(D_i)}-\sqrt{p(D_{i-1})}\bigr|^2
\leq\sum_{s\in S}\|\pi_1(s)\xi-\xi\|_2^2=E.
\]
Hence, by the Cauchy--Schwarz inequality,
\[
\frac1{\sqrt{A\ell}}\leq\sqrt{p(F_j)}
\leq\sqrt{p(\Gamma\setminus H)}+\sqrt{dE}
\leq\sqrt{p(\Gamma\setminus H)}+\frac1{2\sqrt{A\ell}}.
\]
Thus $p(\Gamma\setminus H)\geq(4A\ell)^{-1}$.

Let $m=\lceil 8A\ell(A\ell+1)\rceil$.
Choose $g_1,\ldots,g_m$ independently according to $p$,
and let $H_j=\langle g_1,\ldots,g_j\rangle$, with $H_0=\{e\}$.
Since
\[
\|\mathbf1_{Y_m}\xi^{\otimes m}\|_2^2
=\sum_{(g_1,\ldots,g_m)\in Y_m}p(g_1)\cdots p(g_m)
=\mathbb P(H_m\text{ is nonamenable}),
\]
it suffices to show that $\mathbb P(H_m\text{ is amenable})\leq\frac12$.
Let
\[
X=\sum_{j=1}^m\mathbf1_{\{H_{j-1}\text{ is amenable}\}}
\mathbf1_{\{g_j\notin H_{j-1}\}}.
\]
Observe that $g_j\notin H_{j-1}$ if and only if $H_{j-1}<H_j$. The indices $j$ with $H_{j-1}<H_j$ and $H_j$ amenable
give a strictly increasing chain of amenable subgroups generated by
elements of $B_R$, so there are at most $A\ell$ of them by
Lemma~\ref{lem:short-amenable-cover}\textup{(i)}. There is at most one $j$
such that $H_{j-1}$ is amenable and $H_j$ is nonamenable. Hence
$X\leq A\ell+1$. Since $g_j$ is independent of $g_1,\ldots,g_{j-1}$
and $H_{j-1}\leq H_m$, we obtain
\[
\begin{aligned}
A\ell+1\geq\mathbb E X
&=\sum_{j=1}^m\mathbb E\bigl[\mathbf1_{\{H_{j-1}\text{ is amenable}\}}
\,p(\Gamma\setminus H_{j-1})\bigr]\\
&\geq\frac1{4A\ell}\sum_{j=1}^m\mathbb P(H_{j-1}\text{ is amenable})\\
&\geq\frac m{4A\ell}\,\mathbb P(H_m\text{ is amenable}).
\end{aligned}
\]
Thus $\mathbb P(H_m\text{ is amenable})\leq 4A\ell(A\ell+1)/m\leq\frac12$,
proving the claim.
For $s\in S$, we have $\pi_m(s)\xi^{\otimes m}=(\pi_1(s)\xi)^{\otimes m}$.
Since $\xi\geq0$ and $\|\xi\|_2=1$, we have
$0\leq\langle\pi_1(s)\xi,\xi\rangle\leq1$. Thus
\[
\begin{aligned}
\|\pi_m(s)\xi^{\otimes m}-\xi^{\otimes m}\|_2^2
&=2\bigl(1-\langle\pi_1(s)\xi,\xi\rangle^m\bigr)\\
&\leq2m\bigl(1-\langle\pi_1(s)\xi,\xi\rangle\bigr)\\
&=m\|\pi_1(s)\xi-\xi\|_2^2,
\end{aligned}
\]
where we used $1-x^m\leq m(1-x)$ for $0\leq x\leq1$. Consequently,
\[
\frac c2\leq c\|\mathbf1_{Y_m}\xi^{\otimes m}\|_2^2
\overset{\text{Lemma~\ref{lem:nonamenable-tuples}}}{\leq}
\sum_{s\in S}\|\pi_m(s)\xi^{\otimes m}-\xi^{\otimes m}\|_2^2\leq mE.
\]
Since $\ell\geq1$ gives $m\leq(8A(A+1)+1)\ell^2$, it follows that
$E\geq c/(2m)\geq\kappa/\ell^2$ for
$\kappa=\min\{1/(4A^2),c/[2(8A(A+1)+1)]\}$.
\end{proof}

\begin{proof}[Proof of Theorem~\ref{thm:group-collision}]
Assume \textup{(i)}. Let $r\geq1$ be an integer and let
\[
\omega_0=\frac12\delta_e+\frac1{2|S|}\sum_{s\in S}\delta_s,~
\nu_r=\omega_0^{*r},~
P=\sum_{h\in\Gamma}\omega_0(h)\pi_1(h),
\]
where $\pi_1$ is the conjugation representation on $\ell^2(\Gamma)$.
Then $\nu_r\in\Prob^{\mathrm{sym}}(\Gamma)$ and
$\operatorname{supp}(\nu_r)\subseteq B_r$.
Fix $g\in\Gamma\setminus\{e\}$. For $0\leq i\leq r$, we have
$P^i\delta_g=\sum_{h\in\Gamma}\omega_0^{*i}(h)\delta_{hgh^{-1}}$.
Thus, for $h$ and $k$ chosen independently according to $\nu_r$,
\[
\mathbb P(hgh^{-1}=kgk^{-1})
=\sum_{u\in\Gamma}\mathbb P(hgh^{-1}=u)^2
=\|P^r\delta_g\|_2^2.
\]
Let $R=|g|+2r$. Since $\operatorname{supp}(\omega_0^{*i})\subseteq B_i$
and $|hgh^{-1}|\leq |g|+2|h|$, we have
$\operatorname{supp}(P^i\delta_g)\subseteq B_R\setminus\{e\}$ for $0\leq i\leq r$.
Since $\omega_0$ is symmetric and lazy, $0\leq P\leq 1$
(Subsection~\ref{sec:groups-prelim}). Hence $P^2\leq P$ and, for every
$\eta\in\ell^2(\Gamma)$,

\begin{equation}\label{eq:walk-displacement}
\begin{aligned}
\|P\eta\|_2^2=\langle P^2\eta,\eta\rangle
\leq\langle P\eta,\eta\rangle
&=\frac12\|\eta\|_2^2+\frac1{2|S|}\sum_{s\in S}
\operatorname{Re}\langle\pi_1(s)\eta,\eta\rangle\\
&=\|\eta\|_2^2-\frac1{4|S|}
\sum_{s\in S}\|\pi_1(s)\eta-\eta\|_2^2.
\end{aligned}
\end{equation}
For $0\leq i<r$, applying Equation~\eqref{eq:walk-displacement}
and Lemma~\ref{lem:logarithmic-gap} to $P^i\delta_g$ gives
\[
\begin{aligned}
\|P^{i+1}\delta_g\|_2^2
&\leq\Bigl(1-\frac{\kappa}{4|S|(\log(2+R))^2}\Bigr)\|P^i\delta_g\|_2^2\\
&\leq\exp\Bigl(-\frac{\kappa}{4|S|(\log(2+R))^2}\Bigr)\|P^i\delta_g\|_2^2.
\end{aligned}
\]
Iterating this estimate and using $\|\delta_g\|_2=1$, we obtain
\begin{equation}\label{eq:lazy-collision-calculation}
\sum_{h,k\in\Gamma}\nu_r(h)\nu_r(k)
\mathbf1_{C_\Gamma(g)}(h^{-1}k)
=\|P^r\delta_g\|_2^2
\leq\exp\left(-\frac{\kappa r}
{4|S|(\log(2+|g|+2r))^2}\right).
\end{equation}
If $0<|g|\leq r^2$ and $r\geq3$, then $2+|g|+2r\leq r^3$, so the
right-hand side is at most  $\exp(-\kappa r/[36|S|(\log r)^2])$. Since
$\kappa r\geq36|S|(\log r)^4$  for all sufficiently large $r$, the
collision probability is at most $e^{-(\log r)^2}$ uniformly for
$g\in B_{r^2}\setminus\{e\}$. This is
Theorem~\ref{thm:collision-criterion}\textup{(ii)} with $\gamma=1$. Since
rapid decay does not depend on the word length
(Subsection~\ref{sec:groups-prelim}), $\Gamma$ has rapid decay with
respect to $|\cdot|$, which is
Theorem~\ref{thm:collision-criterion}\textup{(i)}. Since $\Gamma$ is
nontrivial, Theorem~\ref{thm:collision-criterion} shows that
$(C_r^*(\Gamma),\tau_\Gamma)$ is selfless. This proves
\textup{(i)}$\Rightarrow$\textup{(iii)}. Together with the implications
\textup{(iii)}$\Rightarrow$\textup{(ii)}$\Rightarrow$\textup{(i)} proved at
the beginning of this section, this proves
Theorem~\ref{thm:group-collision}.
\end{proof}
\begin{proof}[Proof of Theorem~\ref{thm:group-estimates}]
The implication \textup{(i)}$\Rightarrow$\textup{(ii)} is
Lemma~\ref{lem:logarithmic-gap}.

Assume \textup{(ii)}, and let $\kappa>0$ be as in that condition.
The calculation leading to~Equation~\eqref{eq:lazy-collision-calculation}
uses only this spectral gap estimate. With $\omega_0$ as in the
statement and $\nu_r=\omega_0^{*r}$, it gives
Equation~\eqref{eq:lazy-collision-bound} with $c=\kappa/(4|S|)$.
Fix $\gamma>0$. If $r\geq4$ and $0<|g|\leq r^{1+\gamma}$, then
$2+|g|+2r\leq r^{2+\gamma}$. Hence
\[
\mathbb P(hgh^{-1}=kgk^{-1})
\leq\exp\left(-\frac{cr}{(2+\gamma)^2(\log r)^2}\right).
\]
Since $r/(\log r)^{3+\gamma}\to\infty$, the right-hand side is at
most $\exp\bigl(-(\log r)^{1+\gamma}\bigr)$ for all sufficiently
large $r$. Thus the measures $\nu_r=\omega_0^{*r}$ satisfy the estimate
in \textup{(iii)} for every $\gamma>0$ and all sufficiently large $r$.

It remains to show that \textup{(iii)} implies \textup{(i)}.
Suppose that $\Gamma$ has a nontrivial amenable normal subgroup $H$,
and fix $g\in H\setminus\{e\}$. Let $\gamma$ and $\nu_r$ be as
in \textup{(iii)}.
Choose $h$ and $k$ independently according to $\nu_r$.
Since $H$ is normal and $\operatorname{supp}(\nu_r)\subseteq B_r$,
we have $hgh^{-1}\in H\cap B_{2r+|g|}$ almost surely.
The estimate $|H\cap B_n|\leq C^2(1+n)^{2s_0}$ at the beginning of the proof
of Lemma~\ref{lem:short-amenable-cover} uses only rapid decay of $\Gamma$
and amenability of $H$. For all sufficiently large $r$, we have
$0<|g|\leq r^{1+\gamma}$. Hence, by \textup{(iii)} and the Cauchy--Schwarz
inequality,
\[
\begin{aligned}
e^{-(\log r)^{1+\gamma}}
&\geq\mathbb P(hgh^{-1}=kgk^{-1})
=\sum_{u\in H\cap B_{2r+|g|}}\mathbb P(hgh^{-1}=u)^2\\
&\geq\frac1{|H\cap B_{2r+|g|}|}
\geq\frac1{C^2(1+2r+|g|)^{2s_0}}.
\end{aligned}
\]
Hence $(\log r)^{1+\gamma}\leq2\log C+2s_0\log(1+2r+|g|)=O(\log r)$,
a contradiction since $\gamma>0$. Thus $\operatorname{Rad}(\Gamma)=\{e\}$.

Both sharpness assertions are proved in
Example~\ref{ex:leary-minasyan}.
\end{proof}
\begin{remark}[Quantitative upper norm bounds]\label{rem:quantitative-upper-norm-bounds}
For the first estimate, let $A$, $\tau$ and $x$ be as in the proof of
Theorem~\ref{thm:main}. For the second, let $\Gamma$ be as in
Theorem~\ref{thm:group-collision} and assume that
$\operatorname{Rad}(\Gamma)=\{e\}$.
For every fixed polynomial $Q$ and every $p>0$,
\[
\begin{aligned}
\|Q(x,P_N)\| &\leq \|Q(x,s)\|
   +O((\log N)^2/N),\\
\|Q(\lambda,Z_r)\| &\leq \|Q(\lambda,s)\|
   +O((\log r)^4/r),
\end{aligned}
\]
with probability at least $1-N^{-p}$ and $1-r^{-p}$,
respectively, where $\nu_r=\omega_0^{*r}$ in the
second case.

Indeed, let $t=N$ and $H_t=N$ in the first case, and let $t=r$
and $H_t=r/(\log r)^2$ in the second. Let $d$ and $L$ be as in the two proofs.
In the first case, let $c=-\frac12\log\max\{\alpha,\beta\}$, where
$\alpha,\beta$ are as in Section~\ref{sec:proof-main}. In the second,
let $c=\kappa/(144|S|)$. Choose $0<a<c/(4d)$ and let
$m=\lfloor aH_t/\log t\rfloor$.
In the group case, $8md\leq r$ for all sufficiently large $r$.
Hence $2kr\leq8mdr\leq r^2$ for $k\leq4md$.
By~Equation~\eqref{eq:lazy-collision-calculation}, the collision probability
is at most $e^{-\kappa H_r/(36|S|)}=e^{-4cH_r}$ for
$g\in B_{r^2}\setminus\{e\}$. Thus the proofs of~Equations~\eqref{eq:collision-two-traces}
and~\eqref{eq:collision-conjugation} give both estimates in
Lemma~\ref{lem:gaussian-wick} with $\alpha=\beta=e^{-2cH_r}$.
In both cases, since $m\leq aH_t/\log t$ and $H_t\leq t$ for
all sufficiently large $t$, we have
\[
\begin{aligned}
\log\bigl(L^{4m}(4md)^{2md}(2md+1)\bigr)
&=4m\log L+2md\log(4md)+\log(2md+1)\\
&\leq(2da+o(1))H_t\leq cH_t
\end{aligned}
\]
for all sufficiently large $t$. Thus~Equation~\eqref{eq:high-moment-error}
and the corresponding estimate in the proof
of~Equation~\eqref{eq:collision-high-moment} give
\[
\begin{aligned}
\mathbb E\tau(|Q(x,Z_N)|^{4m})
&\leq\|Q(x,s)\|^{4m}+e^{-cN},\\
\mathbb E\tau_\Gamma(|Q(\lambda,Z_r)|^{4m})
&\leq\|Q(\lambda,s)\|^{4m}+e^{-cH_r}.
\end{aligned}
\]
By Markov's inequality, with probability at least $1-N^{-p-1}$,
\[
\tau(|Q(x,Z_N)|^{4m})
\leq N^{p+1}\bigl(\|Q(x,s)\|^{4m}+e^{-cN}\bigr).
\]
Since $mN=O(N^2/\log N)$, Equation~\eqref{eq:replacement} still holds on $G_N$.
As $\mathbb P(G_N^c)\leq N^{-p-1}$ for all sufficiently large $N$,
we obtain, with probability at least $1-N^{-p}$,
\[
\begin{aligned}
\tau(|Q(x,P_N)|^{4m})
&\leq N^{p+1}\bigl(\|Q(x,s)\|^{4m}+e^{-cN}\bigr)
  +e^{-\frac12N^2\log N}\\
&\leq 2N^{p+1}\bigl(\|Q(x,s)\|^{4m}+e^{-cN}\bigr).
\end{aligned}
\]
Hence, by~Equation~\eqref{eq:rd-high-moment},
\[
\|Q(x,P_N)\|
\leq\bigl[2N^{p+1}C^2(1+2mdN^3)^{2s_0}\bigr]^{1/(4m)}
\bigl(\|Q(x,s)\|+e^{-cN/(4m)}\bigr).
\]
Similarly, Markov's inequality and~Equation~\eqref{eq:collision-rd} give,
with probability at least $1-r^{-p}$,
\[
\|Q(\lambda,Z_r)\|
\leq\bigl[r^p C^2(1+2mdr)^{2s_0}\bigr]^{1/(4m)}
\bigl(\|Q(\lambda,s)\|+e^{-cH_r/(4m)}\bigr).
\]
In both cases the first factor is $e^{O((\log t)/m)}=1+O((\log t)/m)$
and $e^{-cH_t/(4m)}\leq t^{-c/(4a)}\leq t^{-1}$.
The two estimates now follow from
$(\log t)/m=O((\log t)^2/H_t)$.
\end{remark}
\section{Examples}\label{sec:examples}
We now apply Theorems~\ref{thm:main} and~\ref{thm:group-collision}
to mixed $q$-Gaussian algebras, free orthogonal quantum groups
of Kac type, trace-preserving quantum automorphism groups,
free wreath products and reduced group $C^*$-algebras.
\subsection{Mixed \texorpdfstring{$q$}{q}-Gaussian algebras}\label{sec:mixed-q}
\begin{definition}[Mixed $q$-Gaussian algebras]
Let $d\geq2$ and let $Q=(q_{ij})_{i,j=1}^d$ be a real symmetric matrix
with $\max_{i,j}|q_{ij}|<1$. Let $\tau_Q$ be the linear functional on the noncommutative
polynomials in self-adjoint variables $s_1,\ldots,s_d$ such that
$\tau_Q(1)=1$ and, for $n\geq1$ and $i_1,\ldots,i_n\in\{1,\ldots,d\}$,
\[
\tau_Q(s_{i_1}\cdots s_{i_n})=
\sum_{\pi\in\mathcal P_2(n)}
\left(\prod_{\{k,l\}\in\pi}\delta_{i_k,i_l}\right)
\left(\prod_{\substack{\{k,l\},\{k',l'\}\in\pi\\k<k'<l<l'}}
q_{i_k,i_{k'}}\right),
\]
where $\mathcal P_2(n)$ is as in Definition~\ref{def:pair-partitions} and an empty
sum is zero. The functional $\tau_Q$ is a tracial state by the Fock
construction and the vacuum trace formula~\cite[Theorems~2.3, 3.1 and 4.4(2)]{BS94}.
We use the same symbols $s_1,\ldots,s_d$ for the bounded self-adjoint generators in
its GNS representation. The mixed $q$-Gaussian $C^*$-probability space
is $(A_Q,\tau_Q)$, where $A_Q=C^*(1,s_1,\ldots,s_d)$ and $\tau_Q$ is its
faithful vacuum trace~\cite[Theorem~4.3]{BS94}.
\end{definition}
\begin{corollary}\label{cor:mixed-q}
Let $d\geq2$, and let $Q=(q_{ij})_{i,j=1}^d$ be a real symmetric matrix
with $\max_{i,j}|q_{ij}|<1$. Then the pair $(A_Q,\tau_Q)$ is
selfless.
\end{corollary}
\begin{proof}
The tuple $(s_1,\ldots,s_d)$ has Lipschitz conjugate variables by \cite[Theorem 1.1, Remark 5.4]{MiyagawaSpeicher2023} (see also \cite[Corollary~3.10]{Kum23} for the case of $q$-Araki-Woods factors), so
Theorem~\ref{thm:main}\textup{(i)} holds by~\cite[Theorem~3.8]{AmrutamJekelWasilewski26}.
Rapid decay follows from~\cite[Theorem~29]{Kro05}; see also
\cite[Remark~1.4]{AmrutamJekelWasilewski26}. This gives
Theorem~\ref{thm:main}\textup{(ii)}.
In the mixed $q$-Fock representation~\cite[Theorems~2.3 and 3.1]{BS94},
creation raises tensor degree by one and annihilation lowers it by one.
Thus the degree-$n$ component of $s_1^n\Omega$ is $e_1^{\otimes n}\ne0$,
where $\Omega$ is the vacuum vector and $e_1=s_1\Omega$. Every $s_1^j\Omega$
with $j<n$ has degree at most $j$. Hence the vectors $s_1^n\Omega$,
$n\geq0$, are linearly independent and $A_Q$ is infinite dimensional.
Apply Theorem~\ref{thm:main}.
\end{proof}
For constant $q_{ij}=q$, selflessness is already known in the stronger
form of complete selflessness, by~\cite[Theorem~6.3]{KP26}.
For each fixed $d\geq2$ and
$\max_{i,j}|q_{ij}|$ sufficiently small, Nelson and Zeng
identify the mixed $q$-Gaussian $C^*$-algebra with the free
semicircular $C^*$-algebra~\cite[Theorem~1]{NelsonZeng}, whose
selflessness follows from~\cite[Theorem~A]{HKER25}.
Complete selflessness is also known for $q$-Araki--Woods
$C^*$-algebras associated with real Hilbert spaces of dimension
at least two~\cite[Theorem~1.1]{KLW26}.

\begin{remark}[Tracial Yang--Baxter deformations]\label{rem:yang-baxter}
The argument also applies to more general tracial Yang--Baxter deformed Gaussian $C^*$-algebras.
Let $H_{\mathbb R}$ be a real Hilbert space of dimension
$2\leq d<\infty$, and let $H_{\mathbb C}$ be its complexification.
Let $T=T^*\in B(H_{\mathbb C}\otimes H_{\mathbb C})$ satisfy
$\|T\|<1$ and the Yang--Baxter equation:
\[
 (T\otimes1)(1\otimes T)(T\otimes1)
 =(1\otimes T)(T\otimes1)(1\otimes T).
\]
For an orthonormal basis $e_1,\ldots,e_d$ of $H_{\mathbb R}$,
let $s_j=a_T^*(e_j)+a_T(e_j)$ be the field operators on the
$T$-deformed Fock space, and let $A_T=C^*(1,s_1,\ldots,s_d)$.
If the vacuum state $\tau_T$ is tracial, then $(A_T,\tau_T)$
is selfless.

Indeed, the vacuum trace is faithful since the vacuum vector
is cyclic. In the tracial setting, $T$ is crossing symmetric
by~\cite[Theorem~3.12]{CorreaLechner23}. By~\cite[Theorem~4.3 and Section~5.2]{Yang24},
the generators have conjugate variables given by
noncommutative power series with infinite radius of convergence.
Since the power series can be differentiated termwise,
with the resulting series converging in norm, the conjugate variables are Lipschitz.
Thus Theorem~\ref{thm:main}\textup{(i)} holds
by~\cite[Theorem~3.8]{AmrutamJekelWasilewski26}.
Every polynomial $a$ of degree at most $n$ can be written
as an orthogonal sum $a=\sum_{k=0}^n a_k$,
where $a_k$ is a Wick word of length $k$.
By~\cite[Lemma~2]{Nou04} and Cauchy--Schwarz,
\[
 \|a\|\leq C\sum_{k=0}^n(k+1)\|a_k\|_2
 \leq C(n+1)^{3/2}\|a\|_2.
\]
This gives Theorem~\ref{thm:main}\textup{(ii)}. As in the proof of Corollary~\ref{cor:mixed-q},
the algebra $A_T$ is infinite dimensional.
The conclusion follows from Theorem~\ref{thm:main}.

Taking the Yang--Baxter operator to be
$T(e_i\otimes e_j)=q_{ij}e_j\otimes e_i$,
with $Q$ as in Corollary~\ref{cor:mixed-q},
recovers the mixed $q$-Gaussian case.
\end{remark}

\subsection{Free orthogonal quantum groups of Kac type}
\label{sec:orthogonal}

In this and the following two subsections, we use the following
elementary observation. Theorem~\ref{thm:main} also applies to a finite family
of generators that are not self-adjoint, provided that $V_n$
is the span of their $*$-monomials of degree at most $n$.
Indeed, replacing each generator $b$ by
$\operatorname{Re}b$ and $\operatorname{Im}b$ preserves this filtration,
and
\[
 \|[a,b]\|_2^2
 \leq2\bigl(\|[a,\operatorname{Re}b]\|_2^2
           +\|[a,\operatorname{Im}b]\|_2^2\bigr).
\]

\begin{definition}[Free orthogonal quantum groups of Kac type]
Let $N\geq3$, and let $F\in U(N)$ satisfy
$F\overline F\in\{I_N,-I_N\}$.
Let $C(O_F^+)$ be the universal unital $C^*$-algebra generated
by the entries of a matrix $u=(u_{ij})_{i,j=1}^N$ satisfying
\[
u^*u=uu^*=I_N,
~
u=F\overline uF^{-1},
~
\overline u=(u_{ij}^*)_{i,j=1}^N.
\]
Its comultiplication is determined by
\(
\Delta(u_{ij})=\sum_{k=1}^N u_{ik}\otimes u_{kj}
\).
Its Haar state $h$ is characterized by
\(
(h\otimes\mathrm{id})\Delta(a)
=h(a)1
=(\mathrm{id}\otimes h)\Delta(a)\),
\(a\in C(O_F^+)
\).
The reduced algebra $C_r(O_F^+)$ is the image of $C(O_F^+)$
in the GNS representation of $h$. We retain the notation
$u_{ij}$ and $h$ for their reduced images. The reduced Haar
state is faithful, and it is tracial because $F$ is unitary;
see~\cite[Section~7]{VV07}.
For $F=I_N$, we recover the free orthogonal quantum group
$O_N^+$.
\end{definition}

Multiplying $F$ by a nonzero scalar does not change $O_F^+$.
Under the usual normalization $F\overline F=\pm I_N$, the
Kac condition is equivalent to $F$ being unitary;
see~\cite[Section~7 and Remark~7.6]{VV07}.
Thus the above definition covers all free orthogonal quantum
groups of Kac type with fundamental dimension at least three.

\begin{corollary}\label{cor:orthogonal}
Let $N\geq3$, and let $F\in U(N)$ satisfy
$F\overline F\in\{I_N,-I_N\}$.
Then $(C_r(O_F^+),h)$ is selfless.
\end{corollary}

\begin{proof}
Let $A=C_r(O_F^+)$. Since $F$ is unitary, the matrix $Q$
in~\cite[Proposition~7.5]{VV07} is $I_N$. Its hypothesis
therefore reads $1\leq N/\sqrt5$, which holds for $N\geq3$.
For $s=0$, that proposition and the formula following
\cite[Definition~7.3]{VV07} give a constant $c>0$ such that
\[
 c^2\|\xi\|_2^2
 \leq\|T\xi\|^2
 =\frac1N\sum_{i,j=1}^N\|[\xi,u_{ij}]\|_2^2
 ~(\xi\in L^2(A,h)\ominus\mathbb C1).
\]
Taking $\xi=a-h(a)1$ gives
$\|a-h(a)1\|_2^2\leq (Nc^2)^{-1}\sum_{i,j=1}^N\|[a,u_{ij}]\|_2^2$
for every $a\in A$.

By~\cite[Theorem~1.32]{VV07}, the irreducible
corepresentations are $U^k$, $k\geq0$, with $U^0=1$, $U^1=u$, and
\[
 U^1\otimes U^k\cong U^{k-1}\oplus U^{k+1}
 ~(k\geq1).
\]
Let $W_k$ be the coefficient space of $U^k$ and let $V_n$
be the span of the $*$-monomials of degree at most $n$
in the coefficients of $u$.
Since $\overline u=F^{-1}uF$, we have $W_1^*=W_1$.
For $k\geq1$, $(U^1\otimes U^k)_{(i,p),(j,q)}=u_{ij}U^k_{pq}$,
so $W_1W_k\subseteq W_{k-1}+W_{k+1}$.
We have $V_0=W_0=\mathbb C1$ and $W_1W_0=W_1$.
Suppose that $V_n\subseteq\bigoplus_{k=0}^n W_k$. Then
\[
 V_{n+1}=V_n+\operatorname{span}(W_1V_n)
 \subseteq\sum_{k=0}^n\bigl(W_k+\operatorname{span}(W_1W_k)\bigr)
 \subseteq\bigoplus_{k=0}^{n+1} W_k.
\]
By~\cite[Theorem~4.9]{Ver07}, this representation-length
filtration has rapid decay; see also
\cite[Remark~7.6]{VV07} for the ball form of the estimate.
Consequently, there exist $C>0$ and $s_0\geq0$ such that
\[
 \|a\|\leq C(1+n)^{s_0}\|a\|_2
 ~(n\geq0,\ a\in V_n),
\]
which gives Theorem~\ref{thm:main}\textup{(ii)}.
The infinitely many nonzero orthogonal coefficient spaces $W_k$
show that $A$ is infinite dimensional.
Apply Theorem~\ref{thm:main}, using the observation above.
\end{proof}
Selflessness is also known for the reduced $C^*$-algebras of the free
unitary quantum groups $U_N^+$, $N\geq2$~\cite[Theorem~4.2]{HKEPR25}.

\subsection{Quantum automorphism groups}

\begin{definition}[Quantum automorphism groups]
Let $B$ be a finite-dimensional $C^*$-algebra equipped
with a faithful state $\psi$. We regard $B$ as a Hilbert
space with inner product $\langle x,y\rangle=\psi(y^*x)$,
and denote by $m:B\otimes B\to B$ and $\eta:\mathbb C\to B$
the multiplication and unit maps, respectively.
The quantum automorphism group $\mathbb G_{\mathrm{aut}}(B,\psi)$
is the universal compact quantum group whose fundamental
unitary corepresentation $u$ on $B$ satisfies
\[
m\in\operatorname{Hom}(u\otimes u,u),
~
\eta\in\operatorname{Hom}(1,u),
\]
where $\operatorname{Hom}(v,w)$ denotes the space of
intertwiners between $v$ and $w$;
see~\cite[Definition~3.2 and Remark~3.3]{Brannan2013}.
Equivalently, it is the universal compact quantum group
acting on $B$ and preserving $\psi$.
\end{definition}

If $B=\bigoplus_{\alpha=1}^k M_{n_\alpha}(\mathbb C)$,
its canonical trace is given by
\[
\psi((b_\alpha)_\alpha)
=
\frac{1}{\dim B}
\sum_{\alpha=1}^k n_\alpha\operatorname{Tr}(b_\alpha),
\]
where $\operatorname{Tr}$ denotes the unnormalized matrix trace.
This is the normalized operator trace of the left
multiplication representation of $B$ on itself.
Recall that $\psi$ is called a $\delta$-form if
$mm^*=\delta^2\operatorname{id}_B$.
For the canonical trace, we have $\delta^2=\dim B$.
\begin{corollary}\label{cor:quantum-aut}
Let $B$ be a finite-dimensional $C^*$-algebra with
$\dim B\geq8$, equipped with its canonical trace $\psi$.
Let $\mathbb G=\mathbb G_{\mathrm{aut}}(B,\psi)$.
Then $(C_r(\mathbb G),h)$ is selfless, where $h$ is the Haar trace.
\end{corollary}

\begin{proof}
Let $A=C_r(\mathbb G)$. The Haar state is a faithful trace on $A$
since $\mathbb G$ is of Kac type
\cite[Section~3.2 and Definition~3.5]{Brannan2013}.
Let $U^k$, $k\geq0$, be its irreducible unitary corepresentations,
with $U^0=1$ and $U^1=(v_{ij})_{i,j=1}^{d_1}$,
where $d_1=\dim B-1$.
The fundamental corepresentation is equivalent to $1\oplus U^1$
by~\cite[Theorem~3.8]{Brannan2013}, so the coefficients of $U^1$
generate $A$.

For $\dim B\geq8$, the proof of
\cite[Theorem~5.1]{Brannan2013} bounds its commutator operator $T$
below on $L^2(\mathbb G,h)\ominus\mathbb C1$.
Let $a\in A$ and $\xi=a-h(a)1$. Since the outside tensor factors
in the definition of $T$ are expressed in orthonormal bases, we obtain,
for some $c>0$ independent of $a$,
\[
 c^2\|a-h(a)1\|_2^2\leq\|T\xi\|^2
 =\sum_{i,j=1}^{d_1}\|[\xi,v_{ij}]\|_2^2
 =\sum_{i,j=1}^{d_1}\|[a,v_{ij}]\|_2^2.
\]
This proves Theorem~\ref{thm:main}\textup{(i)} for the coefficient generators.

Let $W_k$ be the coefficient space of $U^k$, and let $V_n$
be the span of the $*$-monomials of degree at most $n$
in the coefficients of $U^1$.
Since $U^1$ is self-conjugate, $W_1$ is closed under adjoints.
By the fusion rules~\cite[Theorem~3.8]{Brannan2013},
$W_1W_k\subseteq W_{k-1}+W_k+W_{k+1}$ for $k\geq1$.
Since $V_0=W_0=\mathbb C1$ and $W_1W_0=W_1$, we obtain, as in
the proof of Corollary~\ref{cor:orthogonal},
\[
 V_n\subseteq\bigoplus_{k=0}^n W_k
 ~\Longrightarrow~
 V_{n+1}=V_n+\operatorname{span}(W_1V_n)
 \subseteq\bigoplus_{k=0}^{n+1} W_k.
\]
By~\cite[Theorem~4.10]{Brannan2013}, there is $D>0$ such that
$\|a_k\|\leq D(2k+1)\|a_k\|_2$ for $a_k\in W_k$.
Schur orthogonality and Cauchy--Schwarz give, for
$a=\sum_{k=0}^n a_k$,
\[
 \|a\|
 \leq D\left(\sum_{k=0}^n(2k+1)^2\right)^{1/2}\|a\|_2
 \leq 2D(1+n)^{3/2}\|a\|_2.
\]
This proves Theorem~\ref{thm:main}\textup{(ii)}.
The infinitely many nonzero orthogonal coefficient spaces $W_k$
show that $A$ is infinite dimensional.
Apply Theorem~\ref{thm:main}, taking real and imaginary parts
of the coefficients as above.
\end{proof}

For $B=\mathbb C^N$ equipped with its uniform trace,
$\mathbb G_{\mathrm{aut}}(B,\psi)$ is the quantum
permutation group $S_N^+$~\cite[Example~3.4]{Brannan2013}.
Its universal $C^*$-algebra is generated by the entries
of a magic unitary, that is, a matrix of projections
whose rows and columns each sum to $1$.
In particular, $(C_r(S_N^+),h)$ is selfless
for every $N\geq8$.

\subsection{Free wreath products}

\begin{definition}[Free wreath products]
Let $\Gamma$ be a discrete group. Its compact quantum dual
$\widehat\Gamma$ has $C(\widehat\Gamma)=C^*(\Gamma)$ and
comultiplication $\Delta(u_g)=u_g\otimes u_g$ on the
canonical unitaries.
Let $B$ be a finite-dimensional $C^*$-algebra equipped
with a faithful state $\psi$, and let $m$ and $\eta$
be as in the preceding subsection.
The free wreath product
$\mathbb H=\widehat\Gamma\wr_*\mathbb G_{\mathrm{aut}}(B,\psi)$
is the compact quantum group whose universal $C^*$-algebra
is generated by the coefficients of unitary matrices
$a(g)\in\mathcal B(B)\otimes C(\mathbb H)$, $g\in\Gamma$,
subject to the relations
\[
m\in\operatorname{Hom}(a(g)\otimes a(k),a(gk)),
~
\eta\in\operatorname{Hom}(1,a(e))
\]
for all $g,k\in\Gamma$.
Its comultiplication is determined by
\[
(\operatorname{id}\otimes\Delta)(a(g))
=a(g)_{12}a(g)_{13};
\]
see~\cite[Definition~2.1 and Proposition~2.4]{Pittau2016}.
\end{definition}
See \cite{FimaQiu2026} and \cite{FimaTroupel2026} for recent work on the structure of operator algebras generated by free wreath products.
\begin{corollary}\label{cor:free-wreath}
Let $B$ be a finite-dimensional $C^*$-algebra with its
canonical trace $\psi$, and let $\Gamma$ be a finitely
generated discrete group with rapid decay.
Assume that either $\dim B\geq8$, or $\dim B\geq5$ and
$\Gamma\neq\{e\}$. Then
\[
 \bigl(C_r(\widehat\Gamma\wr_*
       \mathbb G_{\mathrm{aut}}(B,\psi)),h\bigr)
\]
is selfless, where $h$ is the Haar trace.
\end{corollary}

\begin{proof}
Let $d=\dim B$,
$\mathbb H=\widehat\Gamma\wr_*\mathbb G_{\mathrm{aut}}(B,\psi)$,
$A=C_r(\mathbb H)$ and $M=L^\infty(\mathbb H)$.
If $\Gamma$ is trivial, then $d\geq8$ and the conclusion
is Corollary~\ref{cor:quantum-aut}.
Henceforth assume that $\Gamma\neq\{e\}$, so $d\geq5$.

We first choose self-adjoint generators for $A$.
Since $\psi$ is tracial, the adjoint formula
\cite[Equation~(2.1)]{Pittau2016} identifies the entrywise conjugate
of $a(s)$ with $a(s^{-1})$ through unitary changes of basis.
Thus $\mathbb H$ is of Kac type, and its reduced Haar state
is a faithful trace.
By \cite[Proposition~2.9 and Theorem~2.11]{Pittau2016},
the irreducible unitary corepresentations are indexed by
the free monoid of words over $\Gamma$.
Write $u^w$ for the corepresentation indexed by $w$,
$H_w$ for its representation space, $d_w=\dim H_w$,
and $\mathcal C_w$ for its coefficient space.
The empty word indexes the trivial representation,
and $e^k$ denotes the word consisting of $k$ identity letters.
We choose the representatives so that $a(s)=u^{(s)}$ for
$s\neq e$; moreover, $a(e)\cong1\oplus u^{(e)}$.
In particular, $d_{(s)}=d$ for $s\neq e$ and $d_{(e)}=d-1$.

Let $S\subset\Gamma\setminus\{e\}$ be a finite symmetric
generating set and fix $g\in S$.
Let $z=(z_1,\ldots,z_q)$ consist of the real and imaginary
parts of the coefficients of $a(e)$ and of $a(s)$, $s\in S$.
Since $mm^*=d\operatorname{id}_B$, the defining
intertwiner relation gives
\[
 a(st)=d^{-1}(m\otimes1)
              (a(s)\otimes a(t))(m^*\otimes1)
 ~(s,t\in\Gamma).
\]
Thus the coefficients of $a(st)$ are linear combinations
of products of coefficients of $a(s)$ and $a(t)$. Induction on word
length shows that $z$ generates $A$.

We now prove the spectral gap.
Let $P$ be the orthogonal projection onto
\(
 \mathcal E=\mathbb C1\oplus\mathcal C_{(e)}.
\)
For $t\in\{(g),e^2,e^4\}$, equip
$\mathcal K_t=\mathcal B(H_t)$ with the normalized
Hilbert--Schmidt norm and write $u^t$ with its tensor
factors interchanged, so $u^t\in M\otimes\mathcal B(H_t)$.
Define the isometry
\[
 v_t:L^2(M)\longrightarrow L^2(M)\otimes\mathcal K_t,
 ~ v_t(\xi)=u^t(\xi\otimes1)(u^t)^*.
\]
Multiplication on the right by $u^t$ preserves the
$2$-norm. Since the trace on $\mathcal B(H_t)$ is normalized,
\[
\begin{aligned}
 D_t(\xi)^2&:=\|\xi\otimes1-v_t\xi\|_2^2\\
 &=\|(\xi\otimes1)u^t-u^t(\xi\otimes1)\|_2^2\\
 &=\frac1{d_t}\sum_{i,j=1}^{d_t}\|[\xi,u^t_{ij}]\|_2^2.
\end{aligned}
\]
We shall prove that $\|\xi\|_2\leq50\max_{t\in\{(g),e^2,e^4\}}D_t(\xi)$
for every $\xi\in L^2(M)\ominus\mathbb C1$.
We first show that
\begin{equation}\label{eq:wreath-finite-defect}
 \|\xi-P\xi\|_2
 \leq14\max_{t\in\{(g),e^2,e^4\}}D_t(\xi)
 ~(\xi\in L^2(M)).
\end{equation}
We adapt the support argument of
\cite[Lemma~3.4 and Proposition~3.5]{Wahl2015},
using the fusion rules of
\cite[Theorem~2.11]{Pittau2016}.

Let $X$ consist of words starting with $e$ and containing
a nonidentity letter, and let $Y$ consist of words whose
first letter is not $e$.
Denote the corresponding closed coefficient sums by
$\mathcal H_X$ and $\mathcal H_Y$, and let
\[
 \mathcal R=
 \overline{\bigoplus_{k\geq2}\mathcal C_{e^k}}^{\|\cdot\|_2}.
\]
Schur orthogonality gives
\(
 L^2(M)=\mathcal E\oplus\mathcal H_X
                  \oplus\mathcal H_Y\oplus\mathcal R\).
The fusion rules imply
\(
 v_{(g)}(\mathcal H_X\oplus\mathcal R)
       \subseteq\mathcal H_Y\otimes\mathcal K_{(g)}
\).
Indeed, multiplying an $X$-word on the left by $(g)$
produces words beginning with $g$ and having at least
one further letter. Subsequent right multiplication
by $(g^{-1})$ cannot remove the initial $g$.
For $k\geq2$, the summands of
$u^{(g)}\otimes u^{e^k}\otimes u^{(g^{-1})}$
are indexed by
\[
 (g,e^k,g^{-1}),\quad
 (g,e^{k-1},g^{-1}),\quad
 (g,e^{k-2},g^{-1}),
\]
with the middle word occurring twice. All belong to $Y$;
in particular, $(g,g^{-1})$ is a two-letter word.
Similarly, for $m=2,4$,
\[
 v_{e^m}(\mathcal H_Y)
       \subseteq\mathcal H_{X_m}\otimes\mathcal K_{e^m},
 ~ X_m=e^{m-1}Y\cup e^mY.
\]
Here $e^rY$ denotes prefixing words in $Y$ by $r$
identity letters. Left multiplication leaves an initial
identity run of length $m-1$ or $m$, and right
multiplication cannot cancel past the first nonidentity
letter. Thus $X_2$ and $X_4$ are disjoint subsets of $X$.

Write $\xi=P\xi+x+y+r$ in the above orthogonal decomposition
and set
\[
 A_0=(\|x\|_2^2+\|r\|_2^2)^{1/2},~
 b=\|y\|_2,~
 \varepsilon=\max_{t\in\{(g),e^2,e^4\}}D_t(\xi).
\]
Since $v_{(g)}$ is an isometry and $v_{(g)}(x+r)$ belongs
to $\mathcal H_Y\otimes\mathcal K_{(g)}$, we have
\[
\begin{aligned}
 A_0^2&=\langle v_{(g)}\xi,v_{(g)}(x+r)\rangle\\
 &=\langle v_{(g)}\xi-\xi\otimes1,v_{(g)}(x+r)\rangle
   +\langle y\otimes1,v_{(g)}(x+r)\rangle\\
 &\leq \varepsilon A_0+bA_0.
\end{aligned}
\]
Thus $A_0\leq b+\varepsilon$.
Amplify $v_{e^2}$ and $v_{e^4}$ into the common space
$L^2(M)\otimes\mathcal K_{e^2}\otimes\mathcal K_{e^4}$,
inserting the identity in the unused factor.
For $m=2,4$, let $Y_m=v_{e^m}y$. Since $X_2$ and $X_4$ are disjoint
subsets of $X$, we have $Y_2\perp Y_4$ and
$\langle \xi\otimes1\otimes1,Y_m\rangle=\langle x\otimes1\otimes1,Y_m\rangle$.
Since $v_{e^m}$ is an isometry, $\|Y_m\|_2=b$ and
$\langle v_{e^m}\xi,Y_m\rangle=\langle\xi,y\rangle=b^2$. Thus
\[
\begin{aligned}
 \left|\langle x\otimes1\otimes1,Y_m\rangle-b^2\right|
 &=\left|\langle\xi\otimes1\otimes1-v_{e^m}\xi,Y_m\rangle\right|\\
 &\leq D_{e^m}(\xi)\|Y_m\|_2\leq\varepsilon b.
\end{aligned}
\]
If $b>\varepsilon$, apply Bessel's inequality to
the orthonormal vectors $Y_2/b$ and $Y_4/b$. We obtain
\[
 2(b-\varepsilon)^2
 \leq \sum_{m=2,4}|\langle x\otimes1\otimes1,Y_m/b\rangle|^2
 \leq\|x\|_2^2\leq A_0^2\leq(b+\varepsilon)^2.
\]
Thus $(\sqrt2-1)b\leq(\sqrt2+1)\varepsilon$, so
$b\leq(3+2\sqrt2)\varepsilon$. This also holds if $b\leq\varepsilon$.
Hence $A_0\leq b+\varepsilon\leq(4+2\sqrt2)\varepsilon$.
Since $\|\xi-P\xi\|_2\leq A_0+b$, this proves
Equation~\eqref{eq:wreath-finite-defect}.

It remains to estimate $\|P\xi\|_2$ for $\xi\perp1$.
Let $U=u^{(g)}$, $V=u^{(e)}$ and $W=u^{(g,e)}$.
We return to the convention $U\in\mathcal B(H_U)\otimes M$,
and similarly for $V$ and $W$, where $H_U$, $H_V$ and $H_W$ are
their representation spaces.
The fusion rules give
\[
 U\otimes V\cong W\oplus U,
 ~
 V\otimes U\cong u^{(e,g)}\oplus U,
 ~ \dim W=d(d-2)=:D.
\]
Let $J:H_W\to H_U\otimes H_V$ be an isometric intertwiner
and let $Q=JJ^*$.
We use unnormalized matrix traces and Hilbert--Schmidt norms
in the following calculation.
Since $\mathbb H$ is of Kac type, the map
\[
 R_U:\mathbb C\longrightarrow\overline{H_U}\otimes H_U,
 ~ R_U(1)=\sum_i\overline e_i\otimes e_i,
\]
defined using an orthonormal basis $(e_i)$ of $H_U$, intertwines
the trivial representation with $\overline U\otimes U$.
Consequently, the partial trace
\[
 R:=(\operatorname{Tr}_{H_U}\otimes\operatorname{id})(Q)
 =(R_U^*\otimes1)(1\otimes Q)(R_U\otimes1)
\]
belongs to $\operatorname{Hom}(V,V)$.
Irreducibility and $\operatorname{Tr}(R)=\operatorname{Tr}(Q)=D$
give $R=D(d-1)^{-1}I_{H_V}$.

Let $P_W$ be the $L^2$-projection onto $\mathcal C_{(g,e)}$.
Let $\xi\in L^2(M)\ominus\mathbb C1$. Since $P\xi\in\mathcal C_{(e)}$, we may write
$P\xi=(\operatorname{Tr}\otimes\operatorname{id})((X\otimes1)V)$
with $X\in\mathcal B(H_V)$.
Schur orthogonality gives
$\|P\xi\|_2^2=(d-1)^{-1}\|X\|_{\mathrm{HS}}^2$.
Let $E_{ij}$ be the matrix units on $H_U$. The coefficient
$U_{ij}(P\xi)$ of $U\otimes V$ corresponds to $E_{ji}\otimes X$ under
the same trace formula. Since $W$ occurs once in $U\otimes V$,
its coefficient in $U_{ij}(P\xi)$ is
\[
 P_W(U_{ij}(P\xi))=(\operatorname{Tr}\otimes\operatorname{id})
 \bigl((J^*(E_{ji}\otimes X)J\otimes1)W\bigr).
\]
Schur orthogonality, $JJ^*=Q$ and $J^*J=1$ give
\[
\begin{aligned}
 D\sum_{i,j}\|P_W(U_{ij}(P\xi))\|_2^2
 &=\sum_{i,j}\|J^*(E_{ji}\otimes X)J\|_{\mathrm{HS}}^2\\
 &=\sum_{i,j}\operatorname{Tr}\bigl((E_{ij}\otimes X^*)Q
                                  (E_{ji}\otimes X)Q\bigr)\\
 &=\operatorname{Tr}\bigl((1\otimes X^*RX)Q\bigr)
 =\operatorname{Tr}(X^*RXR).
\end{aligned}
\]
Indeed, $\sum_{i,j}(E_{ij}\otimes1)Q(E_{ji}\otimes1)=1\otimes R$
by the definition of the partial trace. Substituting
$R=D(d-1)^{-1}I_{H_V}$ gives
\[
 \sum_{i,j}\|P_W(U_{ij}(P\xi))\|_2^2
 =\frac{D}{(d-1)^2}\|X\|_{\mathrm{HS}}^2
 =\frac{D}{d-1}\|P\xi\|_2^2.
\]
On the other hand, $(P\xi)U_{ij}$ belongs to
$\mathcal C_{(e,g)}\oplus\mathcal C_{(g)}$.
Since $g\neq e$, these spaces are orthogonal to
$\mathcal C_{(g,e)}$, so $P_W((P\xi)U_{ij})=0$.
It follows that
\[
 D_{(g)}(P\xi)^2
 =\frac1d\sum_{i,j}\|[P\xi,U_{ij}]\|_2^2
 \geq\frac{d-2}{d-1}\|P\xi\|_2^2
 .
\]

By Equation~\eqref{eq:wreath-finite-defect}, we have
$\|\xi-P\xi\|_2\leq14\varepsilon$. Since $v_{(g)}$ is an isometry,
\[
 D_{(g)}(P\xi)\leq D_{(g)}(\xi)+D_{(g)}(\xi-P\xi)
 \leq\varepsilon+2\|\xi-P\xi\|_2\leq29\varepsilon.
\]
Therefore
\[
 \|\xi\|_2
 \leq\|\xi-P\xi\|_2+\|P\xi\|_2
 \leq\left(14+29\sqrt{\frac{d-1}{d-2}}\right)\varepsilon
 \leq50\varepsilon.
\]
The coefficients of $U=a(g)$ are polynomials in $z$.
The same holds for $u^{e^2}$ and $u^{e^4}$, since these
are subrepresentations of $a(e)^{\otimes2}$ and
$a(e)^{\otimes4}$, respectively.
For a monomial $z_{i_1}\cdots z_{i_k}$, we have
\[
 [\xi,z_{i_1}\cdots z_{i_k}]
 =\sum_{l=1}^k z_{i_1}\cdots z_{i_{l-1}}[\xi,z_{i_l}]
                  z_{i_{l+1}}\cdots z_{i_k}.
\]
The $2$-norm of the $l$-th summand is at most
$\|[\xi,z_{i_l}]\|_2\prod_{j\ne l}\|z_{i_j}\|$.
Thus for each of the finitely many coefficients $u^t_{ij}$,
$t\in\{(g),e^2,e^4\}$, we have
$\|[\xi,u^t_{ij}]\|_2\leq C\sum_{l=1}^q\|[\xi,z_l]\|_2$
with a common constant $C$. Substituting in the formula for $D_t$
and applying Cauchy--Schwarz gives
\[
 \|\xi\|_2^2\leq 50^2\max_tD_t(\xi)^2
 \leq 50^2 C^2q(\max_t d_t)\sum_{j=1}^q\|[\xi,z_j]\|_2^2
 ~(\xi\perp1).
\]
Applying this to $\xi=a-h(a)1$ proves
Theorem~\ref{thm:main}\textup{(i)}.
Note that the preceding spectral gap argument also works
for $d=4$ and $\Gamma\neq\{e\}$.

We now prove rapid decay.
Let $|\cdot|_\Gamma$ be the word length associated with $S$.
For an irreducible word $w=(g_1,\ldots,g_k)$, let
\[
 \ell(w)=\sum_{j=1}^k(1+|g_j|_\Gamma),
 ~ \ell(\varnothing)=0,
\]
and let $W_n$ be the span of coefficients of length
at most $n$.
The fusion rules give $W_n^*=W_n$ and
$W_nW_m\subseteq W_{n+m}$: cancellation decreases length,
and joining adjacent letters uses
$|st|_\Gamma\leq|s|_\Gamma+|t|_\Gamma$.
Since $mm^*=d\operatorname{id}_B$, the parameter in Weeks'
convention is $\delta=\sqrt d>2$.
By \cite[Theorem~1.0.2, Definition~4.4.8 and
Section~5.2]{Weeks2022}, there are constants $C>0$ and $s_0\geq0$
such that every coefficient sum $a_k$ supported on length $k$
satisfies $\|a_k\|\leq C(1+k)^{s_0}\|a_k\|_2$.
For $a=\sum_{k=0}^n a_k\in W_n$, Schur orthogonality
and Cauchy--Schwarz give
\[
 \|a\|\leq C(1+n)^{s_0}\sum_{k=0}^n\|a_k\|_2
       \leq C(1+n)^{s_0+1/2}\|a\|_2.
\]
The coefficients of $a(e)\cong1\oplus u^{(e)}$ lie in $W_1$,
and those of $a(s)$, $s\in S$, lie in $W_2$.
Thus $z_j\in W_2$ for all $j$, and its polynomial degree
filtration satisfies $V_n\subseteq W_{2n}$.
This proves Theorem~\ref{thm:main}\textup{(ii)}.
Finally, the infinitely many nonzero coefficient spaces
$\mathcal C_{e^k}$ show that $A$ is infinite dimensional.
Apply Theorem~\ref{thm:main}.
\end{proof}

For $B=\mathbb C^N$ equipped with its uniform trace,
the above construction recovers
$\widehat\Gamma\wr_*S_N^+$.
The free quantum reflection groups satisfy
\[
 H_N^{s+}\cong\widehat{\mathbb Z_s}\wr_*S_N^+,
 ~
 H_N^{\infty+}\cong\widehat{\mathbb Z}\wr_*S_N^+;
\]
see~\cite[Example~1.6]{Lemeux2014}.
Since cyclic groups have rapid decay,
Corollary~\ref{cor:free-wreath} gives selflessness of
$(C_r(H_N^{s+}),h)$ for $2\leq s<\infty$ and $N\geq5$,
and of $(C_r(H_N^{\infty+}),h)$ for $N\geq5$.
The case $s=2$ is the free hyperoctahedral quantum group $H_N^+$.
For $s=1$, the quantum group is $S_N^+$, whose reduced
$C^*$-algebra is selfless for $N\geq8$ by
Corollary~\ref{cor:quantum-aut}.

\begin{remark*}
    Lemeux~\cite[Theorem~3.5]{Lemeux2014} proved simplicity
of $C_r(\widehat\Gamma\wr_*S_N^+)$ for $N\geq8$ and
any nontrivial discrete group $\Gamma$.
Corollary~\ref{cor:free-wreath} also gives simplicity
for $N=5,6,7$ when $\Gamma$ is nontrivial, finitely
generated and has rapid decay.
\end{remark*}

\subsection{Reduced group \texorpdfstring{$C^*$}{C*}-algebras}\label{sec:groups}
We finish this section with some further examples of $C^*$-simple
groups with rapid decay.
Throughout this subsection, $\Gamma$ is an infinite finitely generated
icc group. Recall that $\Gamma$ is \emph{inner amenable} if there is a
conjugation-invariant mean on $\ell^\infty(\Gamma\setminus\{e\})$, and
\emph{non-inner amenable} otherwise.

We first show that non-inner amenability gives the spectral gap in
Theorem~\ref{thm:main}\textup{(i)}. Thus, in the presence of rapid
decay, selflessness follows directly from Theorem~\ref{thm:main}.
\begin{corollary}\label{cor:groups}
Let $\Gamma$ be an infinite finitely generated icc group. If $\Gamma$
is non-inner amenable and has rapid decay, then
$(C_r^*(\Gamma),\tau_\Gamma)$ is selfless.
\end{corollary}
\begin{proof}
By~\cite[Proposition~3.2.5]{Olesen16}, the average of conjugations by
some $\lambda_{g_1},\ldots,\lambda_{g_k}$ contracts the $2$-norm on the
trace-zero subspace of $C_r^*(\Gamma)$ by a factor $c<1$.
For $a\in C_r^*(\Gamma)$, the scalar terms cancel, so
\[
\begin{aligned}
 (1-c)\|a-\tau_\Gamma(a)1\|_2
 &\leq\Bigl\|a-\frac1k\sum_{i=1}^k\lambda_{g_i}a\lambda_{g_i}^*\Bigr\|_2\\
 &=\Bigl\|\frac1k\sum_{i=1}^k[a,\lambda_{g_i}]\lambda_{g_i}^*\Bigr\|_2
 \leq\frac1k\sum_{i=1}^k\|[a,\lambda_{g_i}]\|_2.
\end{aligned}
\]
Take a finite symmetric generating set $S$ containing the $g_i$.
Squaring and applying Cauchy--Schwarz gives
\[
(1-c)^2\|a-\tau_\Gamma(a)1\|_2^2
\leq\frac1k\sum_{i=1}^k\|[a,\lambda_{g_i}]\|_2^2
\leq\sum_{s\in S}\|[a,\lambda_s]\|_2^2.
\]
For $s\in S$, let
$x_s=(\lambda_s+\lambda_s^*)/2$ and
$y_s=(\lambda_s-\lambda_s^*)/(2i)$. Since
$[a,\lambda_s^*]=-\lambda_s^*[a,\lambda_s]\lambda_s^*$, the
parallelogram identity gives
$\|[a,x_s]\|_2^2+\|[a,y_s]\|_2^2
=\frac12\bigl(\|[a,\lambda_s]\|_2^2+\|[a,\lambda_s^*]\|_2^2\bigr)
=\|[a,\lambda_s]\|_2^2$.
Thus the self-adjoint tuple $(x_s,y_s)_{s\in S}$, which generates the
infinite-dimensional $C^*$-algebra $C_r^*(\Gamma)$, satisfies
Theorem~\ref{thm:main}\textup{(i)}. For the word length of $S$, the
linear span of the monomials of degree at most $n$ in
$(x_s,y_s)_{s\in S}$ is $\operatorname{span}\{\lambda_g:g\in B_n\}$,
so rapid decay gives
Theorem~\ref{thm:main}\textup{(ii)}. Apply Theorem~\ref{thm:main}.
\end{proof}
The next corollary follows directly from Theorem~\ref{thm:group-collision}.
Vigdorovich~\cite[Theorem~1.2]{Vig26} proved it without assuming rapid decay.
We give an independent proof using the fact that, for linear groups,
$C^*$-simplicity excludes inner amenability.
\begin{corollary}\label{cor:linear-groups}
Let $\Gamma$ be an infinite finitely generated icc group. If $\Gamma$
is linear, $C^*$-simple and has rapid decay, then
$(C_r^*(\Gamma),\tau_\Gamma)$ is selfless.
\end{corollary}
\begin{proof}
Since $\Gamma$ is $C^*$-simple, $\operatorname{Rad}(\Gamma)=\{e\}$~\cite[Theorem~1.3]{BKKO17}.
Suppose that $\Gamma$ is inner amenable. Extend a
conjugation-invariant mean on $\Gamma\setminus\{e\}$ by giving
$\{e\}$ mass zero. Since $\Gamma$ is icc, every $g\ne e$ has infinitely
many conjugates, all of the same mass. Hence each singleton has mass
zero. By~\cite[Theorems~13\textup{(i)} and~14]{TuckerDrob20},
$\Gamma$ has an infinite amenable normal subgroup, a contradiction.
Thus $\Gamma$ is non-inner amenable. Apply
Corollary~\ref{cor:groups}.
\end{proof}
For several of the groups in the next corollary, selflessness was
already known, as we recall below. We give independent proofs using Corollary~\ref{cor:groups}
and Theorem~\ref{thm:group-collision}.
\begin{corollary}\label{cor:group-classes}
Let $\Gamma$ be an infinite finitely generated icc group, and assume
that one of the following holds.
\begin{enumerate}
\item $\Gamma$ is acylindrically hyperbolic and has rapid decay.
\item $\Gamma$ has Kazhdan's property \textup{(T)} and rapid decay.
\item $\Gamma$ acts properly and cellularly, with uniformly bounded
stabilizers, on a finite-dimensional $\operatorname{CAT}(0)$ cube complex.
\item $\Gamma$ is a finite direct product of infinite finitely generated
icc groups, each of which satisfies one of \textup{(i)}--\textup{(iii)}
or is non-inner amenable with rapid decay.
\end{enumerate}
Then $(C_r^*(\Gamma),\tau_\Gamma)$ is selfless.
\end{corollary}
\begin{proof}
For \textup{(i)}, since $\Gamma$ is icc, it is non-inner
amenable by~\cite[Theorem~8.4]{Osin16}. For
\textup{(ii)}, since $\Gamma$ is icc, the conjugation representation on
$\ell^2(\Gamma\setminus\{e\})$ has no nonzero invariant vector.
By property \textup{(T)}, it has no almost invariant unit vectors.
Hence $\Gamma$ is non-inner amenable by~\cite[Theorem~3.1.6\textup{(iii)}, \textup{(v)}]{Olesen16}.
In both cases, apply Corollary~\ref{cor:groups}.

For \textup{(iii)}, $\Gamma$ has rapid decay by~\cite[Theorem~0.4]{CR05},
since the length induced by the action is bounded above by a constant
times any word length. Every finite subgroup stabilizes a cube, so the
uniform bound on stabilizers and finite dimensionality give a uniform
bound on the orders of finite subgroups. By the Tits alternative of
Sageev and Wise~\cite{SW05}, $N=\operatorname{Rad}(\Gamma)$ is finitely
generated and virtually abelian. Suppose $N\neq\{e\}$. Since $\Gamma$
is icc, $N$ is infinite. Choose a free abelian subgroup $B$ of finite index in $N$.
Since $N$ is finitely generated, it has only finitely many
subgroups of index $[N:B]$. Thus
$A=\bigcap_{g\in\Gamma}gBg^{-1}$ has finite index in $N$
and is free abelian and normal in $\Gamma$. The action is faithful since its
kernel is finite and $\Gamma$ is icc. It is semisimple since there are
only finitely many shapes of cubes (see~\cite{SW05}).
By the Flat Torus Theorem~\cite[Theorem~II.7.1(5)]{BH99}, a finite-index
subgroup of $\Gamma$ centralizes $A$, contradicting the icc assumption.
Hence $N=\{e\}$, and Theorem~\ref{thm:group-collision} applies.

For \textup{(iv)}, each factor has rapid decay and is selfless by
Corollary~\ref{cor:groups} or the preceding cases. Thus each factor
has trivial amenable radical by Theorem~\ref{thm:group-collision}.
The amenable radical of $\Gamma$ is trivial, since it projects
to an amenable normal subgroup of each factor. Rapid decay passes to
finite direct products by~\cite[Lemma~3.1]{CPS07}. Apply
Theorem~\ref{thm:group-collision}.
\end{proof}
The acylindrically hyperbolic examples are already selfless
by~\cite[Theorem~B]{AGKP25}, and~\cite[Theorem~14 and
Proposition~15]{Oza} removes rapid decay in that case. Selflessness of the finitely
presented simple Burger--Mozes groups and the Amir--Lazarovich examples
is proved in~\cite[Corollary~G and Example~3.42]{Rybak26}. Ma, Wang
and Yang obtained further examples from actions on Bass--Serre
trees~\cite[Remark~F]{MWY25a}.

We conclude with an inner amenable group to which
Theorem~\ref{thm:group-collision} applies even though the conjugation
representation on $\ell^2(\Gamma\setminus\{e\})$ has no spectral gap.
\begin{example}\label{ex:leary-minasyan}
Let $G_P$ be the Leary--Minasyan group of~\cite[p.~1820]{LM21}.
It is an HNN extension of $\mathbb Z^2=\langle a,b\rangle$ in which the
stable letter $t$ conjugates one index-five subgroup to another by a
rotation $P$ of infinite order. In the action on $\mathbb R^2$ of
\cite[p.~1820]{LM21}, $a,b$ translate by orthogonal unit vectors and
$t$ fixes the origin. A word of length $n$ representing $(u,v)$ in
the base group therefore satisfies $|u|+|v|\leq
\sqrt{2}\sqrt{u^2+v^2}\leq\sqrt{2}n$. This verifies the distortion condition in~\cite[Definition~2.6]{CG26}.
The base has polynomial growth, so $G_P$ has rapid decay by~\cite[Proposition~1.3]{CG26}. It is $C^*$-simple
by~\cite[Remark~6.12]{MWY25a}. Theorem~\ref{thm:group-collision}
gives selflessness, which also follows from~\cite[Remark~F]{MWY25a}. Moreover, $G_P$ is stable by~\cite[Corollary~19]{TuckerDrob20}
and hence inner amenable.

 We show that the lower bound in
Theorem~\ref{thm:group-estimates}\textup{(ii)} is sharp.
Let $L\leq\mathbb Z^2$ be the index-five subgroup such that
$tvt^{-1}=Pv$ for all $v\in L$, and let $S=\{a^{\pm1},b^{\pm1},t^{\pm1}\}$.
For $n\geq2$, let
\(
g_j=t^ja^{5^n}t^{-j}\), \(0\leq j\leq n
\).
Since $5\mathbb Z^2\subseteq L$ and $PL\subseteq\mathbb Z^2$, we have
$P(5\mathbb Z^2)\subseteq\mathbb Z^2$. Identifying $a^ub^v$ with $(u,v)\in\mathbb Z^2$, we obtain
by induction
\(
g_j=5^nP^je_1\in 5^{n-j}\mathbb Z^2\), \(0\leq j\leq n
\),
where $e_1=(1,0)$. These elements are distinct since $P$ is a rotation
of infinite order, and $|g_j|\leq5^n+2n$.

Let $\pi_1$ be the representation of $G_P$ on $\ell^2(G_P)$ by conjugation
and let
\[
v_j=\sin(\pi j/n)\quad(0\leq j\leq n),\qquad
\xi_n=\sum_{j=1}^{n-1}v_j\delta_{g_j}.
\]
Conjugation by $a$ and $b$ fixes each $g_j$, while $tg_jt^{-1}=g_{j+1}$
for $0\leq j<n$. Since $v_0=v_n=0$ and
$v_{j-1}+v_{j+1}=2\cos(\pi/n)v_j$ for $1\leq j<n$, we obtain
\[
\begin{aligned}
\sum_{s\in S}\|\pi_1(s)\xi_n-\xi_n\|_2^2
&=2\sum_{j=0}^{n-1}|v_{j+1}-v_j|^2\\
&=4(1-\cos(\pi/n))\|\xi_n\|_2^2\\
&\leq\frac{2\pi^2}{n^2}\|\xi_n\|_2^2.
\end{aligned}
\]
For every sufficiently large $R$, choose $n$ maximal such that
$5^n+2n\leq R$. Then $n\asymp\log R$ and
$\operatorname{supp}(\xi_n)\subseteq B_R\setminus\{e\}$.
Together with Theorem~\ref{thm:group-estimates}\textup{(ii)}, this gives
\[
\inf_{\substack{\|\xi\|_2=1\\
\operatorname{supp}(\xi)\subseteq B_R\setminus\{e\}}}
\sum_{s\in S}\|\pi_1(s)\xi-\xi\|_2^2
\asymp\frac1{(\log R)^2}\qquad(R\to\infty).
\]

Let $\omega_0$ be as in Theorem~\ref{thm:group-estimates} and let
$T=\sum_{h\in G_P}\omega_0(h)\pi_1(h)$. For $h,k$ chosen independently
according to $\omega_0^{*r}$, Equation~\eqref{eq:lazy-collision-calculation}
gives
\[
M_r:=\max_{0<|g|\leq r^2}\mathbb P(hgh^{-1}=kgk^{-1})
=\max_{0<|g|\leq r^2}\|T^r\delta_g\|_2^2.
\]
Take $R=r^2$ above and put $\eta_n=\xi_n/\|\xi_n\|_2$.
By Equation~\eqref{eq:walk-displacement} and the preceding computation,
$\langle T\eta_n,\eta_n\rangle=1-(1-\cos(\pi/n))/|S|$.
Since $\|\eta_n\|_1\leq\sqrt n$, the triangle inequality and Jensen's
inequality for the spectral measure of $T$ at $\eta_n$ give
\[
nM_r\geq\|T^r\eta_n\|_2^2
=\langle T^{2r}\eta_n,\eta_n\rangle
\geq\langle T\eta_n,\eta_n\rangle^{2r}
\geq e^{-Cr/n^2}
\]
for some $C>0$. Since $n\asymp\log r$ and $\log n=o(r/n^2)$,
this and Equation~\eqref{eq:lazy-collision-bound} yield
\[
-\log M_r\asymp\frac{r}{(\log r)^2}\qquad(r\to\infty).
\]

\end{example}

\bibliographystyle{amsplain}
\bibliography{references}

\end{document}